\documentclass[12pt]{article}

\usepackage{graphicx}
\usepackage{amsxtra}
\usepackage{latexsym}
\usepackage{amsmath,amsthm,amsfonts,amssymb,amscd,amsbsy}
\IfFileExists{ulem.sty}{\usepackage[normalem]{ulem}}{}
\usepackage{palatino}
\usepackage[margin=3cm]{geometry}

\usepackage[T1]{fontenc} 
\usepackage[utf8]{inputenc}

\usepackage{eucal}
\usepackage{float}
\usepackage{xcolor}
\usepackage{multirow}
\usepackage{booktabs}
\usepackage{eurosym}
\usepackage[utf8]{inputenc}

\usepackage{xr-hyper}
\RequirePackage[colorlinks=true,citecolor=blue,urlcolor=blue]{hyperref}

\newtheorem{thm}{Theorem}
\newtheorem{assumption}{Assumption}
\newtheorem{lem}{Lemma}
\newtheorem{ex}{Example}
\newtheorem{cor}{Corollary}

\newtheorem{prop}{Proposition}
\newtheorem{rk}{Remark}

\numberwithin{equation}{section}

\newcommand{\vip}{\vskip.2cm}

\allowdisplaybreaks
\begin{document}

\title{Common shock multivariate Hawkes processes and multiscale statistical calibration\footnote{{\bf Declaration of AI Usage}:
We used LLMs to assist us with the final writing of the paper. The core scientific ideas, technical content, and scientific claims are ours and our responsibility. Some computations were AI-assisted and systematically reviewed, carefully verified, to ensure strict academic and scientific accuracy. }}

\author{Thomas Deschatre$^{1}$, Pierre Gruet$^{1}$ and Marc Hoffmann$^{2}$}

\date{}

\maketitle

\begin{center}
\small
$^{1}$EDF Lab Paris-Saclay, FiME (Laboratoire de Finance des Marchés de l’Énergie)\\[0.2em]
$^{2}$Université Paris Dauphine-PSL, FiME, and Institut Universitaire de France
\end{center}

\begin{abstract}
We introduce a multivariate point process model with random jump sizes that combines two sources of dependence: an exogenous one, generated by Poisson-like common shocks whose effects reach the different components with random delays, and an endogenous one, generated by Hawkes excitation. In a locally stationary regime with time-varying baseline, we establish a law of large numbers and the convergence of the empirical covariation matrix computed at any sampling scale and lag that are small compared with the observation horizon. The limit is explicit and separates the contributions of individual jumps and of delayed common shocks. This yields a method-of-moments estimator that fits simultaneously signature plots and the Epps effect across time scales. As an application, we consider German intraday electricity prices of consecutive delivery hours. We establish that their dependence is primarily driven by delayed common shocks rather than cross-excitation.
\end{abstract}



\tableofcontents

\section{Introduction}

\subsection{Motivation} \label{sec:intro_motivation}

\paragraph{Endogenous versus exogenous dependence.} Multivariate Hawkes processes have become a standard tool for modelling event data where each occurrence increases the probability of future occurrences, both in its own component (self-excitation) and in the others (cross-excitation). 
The mathematical counterpart is a set of limit theorems for the empirical covariation of a multivariate Hawkes process computed at an arbitrary sampling scale $\Delta$ over a long time horizon $T$~\cite{bacry2013}.

\medskip
Yet, in a multivariate Hawkes setting, the dependence between components is endogenous: it is entirely encoded in the off-diagonal part of the matrix of kernels $\varphi$, which describes how an event in one component triggers events in another. In many applications, however, a significant part of the dependence is exogenous: several components react to a common external event. The classical way to model this is the common shock Poisson model, where the counting processes are linear combinations $N = QN^0$ of independent Poisson processes $N^0$, with a loading matrix $Q$ with entries in $\{0,1\}$, a tool widely used in operational, insurance and credit risk~\cite{powojowski2002, lindskog2003}. Common shocks produce simultaneous jumps. This is unrealistic at high frequency, where a common piece of information is incorporated into different components at different, random times. The natural remedy is to introduce delays: a source event at time $\tau$ produces a jump in component $k$ at time $\tau + L^k$, for a random vector of delays $L=(L^1,\ldots,L^d)$. Delayed Poisson processes date back to Cox and Lewis~\cite[Chapter~4]{cox1972}, see also~\cite[Example~7.3(a)]{daley2003}. When two components are empirically correlated, is it because one reacts to the other, or because both react, with some delay, to the same cause? Since both mechanisms produce an Epps effect, {\it i.e.} a collapse of cross correlation at small scales, a meaningful answer can only be obtained by looking at the data across all sampling scales simultaneously.

\paragraph{Electricity intraday markets.} Our primary motivation comes from electricity intraday markets. In Western Europe, electricity is traded continuously on the intraday market through contracts with delivery periods of 15 minutes to one hour, until a few minutes before delivery. Hawkes processes have been used to model order arrivals~\cite{graf2021, deschatre2025b} and prices~\cite{deschatre2022, chatziandreou2026, jhabli2026} on these markets, the jump sizes possibly having an impact on the intensity~\cite{deschatre2022}, while common shock models have been introduced in~\cite{deschatre2024} to capture the dependence between prices of different delivery hours. Products with consecutive delivery hours are traded simultaneously and are strongly correlated at low frequency, yet their prices rarely move at the same time. Two explanations compete: traders may react to a price movement of one product by taking positions on another (endogenous dependence), or a common event, such as a weather forecast update or an unplanned outage of a power plant, may affect several delivery hours, the information being incorporated into each price with some delay (exogenous dependence). Disentangling the two effects matters for trading and hedging strategies, see also ~\cite{bacry2026} contributed by two authors of the present paper, where we tackle this question in a slightly different setting.

\paragraph{Related literature.} Marked Hawkes processes, where each event carries a mark that may affect the intensity, and their limit theorems have been studied in~\cite{karabash2015, yao2018, horst2021, xu2024, bielecki2026}; in~\cite{horst2021, xu2024}, the immigrants are generated by an exogenous Poisson random measure $N^0$ and the offspring by a Hawkes random measure $N^H$, a setting that our model extends by allowing common shocks and delays in the exogenous part. All these contribution establish laws of large numbers and central limit theorems, but they do not address the empirical covariation at an arbitrary sampling scale, the relevant object for comprehending both signature plot and Epps . Hawkes processes with delayed effects are considered in~\cite{baars2023}; generalised multivariate Hawkes processes~\cite{bielecki2020} allow for common events across components, generated endogenously; common shocks are incorporated in a Hawkes framework in~\cite{zhang2025}. Time-varying baselines are handled within the locally stationary framework of~\cite{roueff2016, roueff2019, deschatre2025}, which we adopt here. To the best of our knowledge, no existing framework accommodates simultaneously delayed common shocks, Hawkes interactions, random jump sizes acting on the intensity and a time-varying baseline, together with limit theorems for the empirical covariation across scales. This is the topic of the paper.

\medskip
Our objectives are threefold: 1) construct a model that combines both sources of dependence and study its basic structural properties; 2) establish limit theorems for its first-order moments and for its empirical covariation, simultaneously for all sampling scales $\Delta = \Delta_T$ and lags $\tau = \tau_T$ that are small compared with the observation horizon $T$; 3) construct estimators based on the results of 2) that statistically discriminate between endogenous and exogenous dependence, and apply them to electricity intraday prices.

\subsection{Main results} \label{sec:intro_results}

\paragraph{The model.} We observe a $d$-dimensional process $X = (X^1,\ldots,X^d)$ that cumulates, for each component, the sizes of its jumps. It is the sum
\begin{equation} \label{eq:intro_model}
X = X^{CS} + X^H
\end{equation}
of an exogenous and an endogenous part. The exogenous part $X^{CS}$ is driven by $p$ independent Poisson sources with baseline $\mu^0 = (\mu^{0,1},\ldots,\mu^{0,p})$: a source event of type $j$ at time $\tau$ comes with a random vector of jump sizes $Y=(Y^1,\ldots,Y^d) \sim \mu_Y$ and a random vector of delays $L = (L^1,\ldots,L^d)\sim\mu_L$, and produces a jump of size $Y^k$ at time $\tau+L^k$ in every component $k$ such that $Q^{kj}=1$. The endogenous part $X^H$ is a marked Hawkes process with jump sizes drawn from $\mu_Y$, whose intensity reacts to all past jumps of $X$, exogenous or endogenous:
\begin{equation} \label{eq:intro_intensity}
\lambda^H_t = \int_{(0,t)}\int_{\mathbf{R}^d}\varphi(t-s,y)\,N^X(ds,dy),
\end{equation}
where $N^{X,i}$ is the point measure of all the jumps of $X^i$ and $\varphi^{ik}(t,y^k)$ is the increase of the intensity of component $i$ at time $t$ after a jump of size $y^k$ in component $k$. From a population point of view, $X$ is a Hawkes process whose migrants are generated by a delayed common shock model rather than by a Poisson process. Without delays, with unit jumps, without common shocks and with a constant baseline, we recover the multivariate Hawkes process of~\cite{bacry2013}.

\medskip
Delays have two opposite effects. On the one hand, they leave the marginal laws essentially unchanged: each component of the delayed common shock process is an inhomogeneous Poisson process with intensity $\sum_j Q^{kj}\mu^{0,j}\star\mu_{L^k}$, in the spirit of~\cite{cox1972}. On the other hand, they break the martingale structure: the arrival time $\tau + L^k$ of an exogenous jump is known as soon as the source event occurs at time $\tau$, so that the compensated exogenous part is not a martingale in the natural filtration of the sources, and the martingale methods of~\cite{bacry2013} cannot be applied directly to $X^{CS}$. This is the main technical difficulty of the paper.

\paragraph{Limit theorems.} We take asymptotics as $T \to \infty$, in a locally stationary regime where the baseline is rescaled as $\mu^{0,T}(t) = \mu^0(t/T)$ for a Lipschitz function $\mu^0$ on $[0,1]$. Let $K = \int_0^\infty\int_{\mathbf{R}^d}\varphi(t,y)\,\mu_Y(dy)\,dt$ be the matrix of mean branching ratios, assumed to have spectral radius smaller than $1$. Our first result is a law of large numbers: for suitable test functions $f:\mathbf{R}^d\to\mathcal{M}_d(\mathbf{R})$, with $X_t(f) = \int_{(0,t)} \int_{\mathbf{R}^d} f(y)N^X(ds,dy)$ and $\bar f = \int f\,d\mu_Y$, we prove
\begin{equation} \label{eq:intro_lln}
\sup_{v\in[0,1]}\Big\Vert T^{-1}X_{Tv}(f) - \bar f\,(I_d-K)^{-1}Q\int_0^v\mu^0(t)\,dt\Big\Vert \to 0 \quad \text{in } L^2(\mathbf{P}).
\end{equation}
As in~\cite{bacry2013}, the average number of migrants is inflated by $(I_d-K)^{-1}$ through the Hawkes interactions; the delays do not appear in the limit.

\medskip
Our main result concerns the empirical covariation at scale $\Delta$ and lag $\tau$,
\[
V_{\Delta,T}(X,X_{\tau+\cdot}) = \frac{1}{T}\sum_{i=1}^{\lfloor T/\Delta\rfloor}\big(X_{i\Delta}-X_{(i-1)\Delta}\big)\big(X_{\tau+i\Delta}-X_{\tau+(i-1)\Delta}\big)^{\top},
\]
computed on the centred process. We prove that, for every $\Delta_T$ and $\tau_T$ such that $\Delta_T/T\to 0$ and $\tau_T/T\to 0$, the scale $\Delta_T$ being possibly fixed or going to infinity,
\begin{equation} \label{eq:intro_cov}
V_{\Delta_T,T}(X,X_{\tau_T+\cdot}) - \big(v^{H}_{\Delta_T,\tau_T} + v^{CS}_{\Delta_T,\tau_T}\big) \to 0 \quad \text{in } L^2(\mathbf{P}),
\end{equation}
for two explicit deterministic matrices, and more generally for the covariation between $X(f)$ and $X(g)$. Both terms are integrals of the triangular weight $(1-|t-s-\tau|/\Delta)^+$, which encodes the sampling scale, against the response functions of the system. The first term $v^H_{\Delta,\tau}$ propagates through the Hawkes interactions the variance of individual jumps; it extends the limit of~\cite{bacry2013} to random jump sizes and does not depend on the delays. The second term $v^{CS}_{\Delta,\tau}$ propagates through the Hawkes interactions the covariance created by the common shocks; it involves the bivariate marginals of the jump sizes $\mu_Y$ and of the delays $\mu_L$, and vanishes in the absence of common shocks. Without Hawkes interactions ($\varphi = 0$), with unit jumps and delays with a density, the limit covariance between two distinct components $k \neq l$ at lag $\tau = 0$ is
\begin{equation} \label{eq:intro_epps}
\Big(\sum_{j=1}^p Q^{kj}Q^{lj}\int_0^1\mu^{0,j}(r)\,dr\Big)\int_{\mathbf{R}}\Big(1-\frac{|s|}{\Delta}\Big)^+\mu_{L^k-L^l}(s)\,ds,
\end{equation}
where $\mu_{L^k-L^l}$ is the density of $L^k-L^l$. It vanishes as $\Delta\to 0$ and increases to the covariance of the undelayed common shock model as $\Delta\to\infty$: the delays alone generate an Epps effect, whose shape is dictated by the law of the delays. In general, both the endogenous and the exogenous mechanisms contribute to the Epps effect, but with different signatures across scales, and~\eqref{eq:intro_cov} quantifies them exactly. As a by-product, when the Hawkes interactions are purely self-exciting, each component of $X$ behaves asymptotically like a univariate Hawkes process from signature plots, while the components remain correlated through the common shocks. This is in contrast with multivariate Hawkes processes, whose marginals are not Hawkes processes in general.

\paragraph{Application to electricity intraday prices.} The limits in~\eqref{eq:intro_lln} and~\eqref{eq:intro_cov} depend on the parameters of the model through explicit formulas when the kernels are exponential and act linearly on the jump sizes. This suggests a statistical method-of-moments by minimising a least-squares contrast between the empirical covariation matrices and their theoretical counterparts over a range of sampling scales. This amounts to fitting simultaneously the signature plots and the Epps effect. Only integrals of the baseline enter the limits, so that the time-varying baseline is handled as a nuisance parameter. We model the prices of two consecutive delivery hours $P^1$ and $P^2$ by a four-dimensional process, separating upward and downward jumps for each price, and compare three specifications: endogenous dependence only, exogenous dependence only, and both. On German intraday transaction data, the exogenous model reproduces the Epps effect and yields fitting errors about three times smaller than the endogenous one, which cannot reach the empirical level of covariance at scales larger than a few minutes; in the full model, the endogenous cross-maturity component is estimated to be numerically zero. The dependence between delivery hours is therefore primarily driven by delayed common shocks. This is consistent with the structure of the market and supports our modelling approach. 

\subsection{Organisation of the paper} \label{sec:intro_organisation}

The model is constructed in Section~\ref{sec:model}. The exogenous part $X^{CS}$ is introduced in Section~\ref{sec:exogenous}, where we prove in Proposition~\ref{prop:marginal} that the delays leave the marginal laws of the common shock model unchanged, and the endogenous part $X^H$ with intensity~\eqref{eq:intro_intensity} in Section~\ref{sec:endogenous}. The full model~\eqref{eq:intro_model} and the functionals $X(f)$ are defined in Section~\ref{sec:full_model} and studied at length in Section~\ref{sec:existence}.

\medskip
Section~\ref{sec:limit} is devoted to the limit theorems. 
The law of large numbers~\eqref{eq:intro_lln} is Theorem~\ref{theorem:order_1_moment} of Section~\ref{sec:lln}. The convergence~\eqref{eq:intro_cov} of the empirical covariation across scales is Theorem~\ref{theorem:order_2_moment} of Section~\ref{sec:covariation}, the exact form of $v^H_{\Delta,\tau}$ and $v^{CS}_{\Delta,\tau}$ being given in~\eqref{eq:vdelta}; Corollary~\ref{cor:order2} shows that the expectation of the process can be replaced by its first-order approximation~\eqref{eq:intro_lln} for centring. The interpretation of the limit, including formula~\eqref{eq:intro_epps} and the behaviour of the marginals in the purely self-exciting case, is discussed in Remark~\ref{rk:interpretation}. Kernels acting linearly on the jump sizes, as used in the application, are detailed in Section~\ref{sec:linear}. Section~\ref{sec:application} is devoted to electricity intraday prices. The appendix contains the construction of the model (Appendix~\ref{sec:construction}), an example on the common shock component (Appendix~\ref{sec:complements}), the proofs of the results of the main paper (Appendix~\ref{sec:proofs}), and explicit computations for the exponential model used in the application to electricity intraday prices (Appendix~\ref{sec:explicit}). 
\section{The model} \label{sec:model}

On a rich enough filtered probability space,
we consider a random process 
$$X=(X_t^1,\ldots,X_t^d)_{0 \leq t \leq T}$$ 
that records the cumulated sizes of its jumps for each of its $d$ components. It is the sum
\[
X = X^{CS} + X^{H}
\]
of an exogenous part $X^{CS}$, driven by $p$ independent Poisson sources whose events are spread with random delays over several components (common shocks), and of an endogenous part $X^H$, generated by Hawkes self- and cross-excitation.

\medskip
The model is specified by:
\begin{itemize}
\item[(i)] a baseline $t \mapsto \mu^0(t) = (\mu^{0,1}(t),\ldots,\mu^{0,p}(t))$, locally integrable with values in $\mathbf{R}^p_+$, and a loading matrix $Q \in \mathcal{M}_{d,p}(\mathbf{R})$ with entries in $\{0,1\}$: source $j$ acts on component $k$ if and only if $Q^{kj}=1$;
\item[(ii)] a jump-size distribution $\mu_Y(dy)$ on $\mathbf{R}^d$, with $k$\textsuperscript{th} marginal $\mu_{Y^k}$;
\item[(iii)] a delay distribution $\mu_L(dl)$ on $\mathbf{R}^d_+$, with $k$\textsuperscript{th} marginal $\mu_{L^k}$ and $(k,l)$ bivariate marginal $\mu_{L^k,L^l}$;
\item[(iv)] a matrix of kernels $\varphi^{ik}:\mathbf{R}_+\times \mathbf{R} \to \mathbf{R}_+$, $i,k=1,\ldots,d$, gathered in
\[
\varphi(t,y) = \big(\varphi^{ik}(t,y^k)\big)_{1 \leq i,k \leq d},\qquad t \geq 0,\; y=(y^1,\ldots,y^d) \in \mathbf{R}^d.
\]
The quantity $\varphi^{ik}(t,y^k)$ is the increase of the jump intensity of component $i$ at time $t$ after a jump of size $y^k$ of component $k$.

\end{itemize}

\subsection{Exogenous part: delayed compound common shocks} \label{sec:exogenous}

Let $N^0$ be a Poisson random measure on $(0,\infty) \times \{1,\ldots,p\} \times \mathbf{R}^{d} \times \mathbf{R}^{d}_+$,
\begin{equation}
\label{eq:N0_measure}
N^0(dt,dz,dy,dl) = \sum_{n \geq 1} {\bf 1}_{\{\tau_n^0 < \infty\}}\delta_{(\tau_n^0,Z_n^0,Y_n^0,L_n^0)}(dt,dz,dy,dl),
\end{equation}
with intensity measure
\begin{equation}
\label{eq:nu0_measure}
\nu^0(dt,dz,dy,dl) = \sum_{j=1}^p \mu^{0,j}(t)dt \otimes \delta_j(dz) \otimes \mu_Y(dy) \otimes \mu_L(dl).
\end{equation}
In words, the source events $(\tau^0_n)$ are the jump times of a $p$-dimensional Poisson process with independent components of intensities $\mu^{0,j}$; $Z^0_n=j$ means that the event occurs in source $j$; the jump sizes $(Y^0_n)$ and the delays $(L^0_n)$ are i.i.d. with laws $\mu_Y$ and $\mu_L$, independent of $(\tau^0_n,Z^0_n)$.

\medskip
A source event $(\tau,j,y,l)$ produces, in every component $k$ such that $Q^{kj}=1$, a jump of size $y^k$ at the delayed time $\tau+l^k$. The delays prevent simultaneous jumps across components. Formally, for $k=1,\ldots,d$ and $t \geq 0$,
\begin{equation}
\label{eq:XCS}
    X^{CS,k}_{t} = \sum_{j=1}^p Q^{kj}\int_0^{\infty} \int_{\mathbf{R}^{d}} \int_{\mathbf{R}^{d}_+}y^k{\bf 1}_{\{0< s+l^{k} \leq t\}}N^0(ds,\{j\},dy,dl),
\end{equation}
which is the compound version of the point process
\begin{equation}
    \tilde{N}^{CS,k}_{t} = \sum_{j=1}^p Q^{kj}\int_0^{\infty} \int_{\mathbf{R}^{d}} \int_{\mathbf{R}^{d}_+}{\bf 1}_{\{0 < s+l^{k} \leq t\}}N^0(ds,\{j\},dy,dl).
\end{equation}
Equivalently, let $\tilde{N}^{CS}$ be the point measure on $(0,\infty)\times\{1,\ldots,d\}\times\mathbf{R}^d$ of the delayed exogenous arrivals,
\begin{equation}
\tilde{N}^{CS}(A\times\{k\}\times B) = \sum_{j=1}^p Q^{kj}\int_0^{\infty} \int_{\mathbf{R}^{d}} \int_{\mathbf{R}^{d}_+} {\bf 1}_{\{s+l^k \in A,\; y \in B\}}\,N^0(ds,\{j\},dy,dl);
\end{equation}
then $X^{CS,k}_t = \int_{(0,t]\times\mathbf{R}^d} y^k\,\tilde{N}^{CS}(ds,\{k\},dy)$ and $\tilde{N}^{CS,k}_t = \tilde{N}^{CS}((0,t]\times\{k\}\times\mathbf{R}^d)$.

\medskip
\noindent Without delays and with unit jumps, $\tilde N^{CS}$ reduces to the common shock Poisson model $N^{CS} = QN^0$ of~\cite{powojowski2002, lindskog2003}: each $N^{CS,k}$ is an inhomogeneous Poisson process with intensity $(Q\mu^0)^k=\sum_{j=1}^p Q^{kj}\mu^{0,j}$, two components may jump simultaneously, and
\begin{equation}
\mathrm{Cov}(N^{CS}_t)
= Q\, \mathrm{diag}\Big(\int_0^t \mu^0(s)\,ds\Big)  Q^{\top}.
\end{equation}
For instance, one common shock acting on all components corresponds to $p=d+1$ and $Q=(I_d \,|\, \mathbf{1})$, \textit{i.e.} $N^{CS,k}=N^{0,k}+N^{0,d+1}$; with a constant baseline $\bar\mu \in \mathbf{R}^{d+1}_+$, $\mathrm{Cov}(N^{CS,k}_t,N^{CS,l}_t) = t(\bar\mu^k\delta_{kl}+\bar\mu^{d+1})$. The time-dependent common shock model of~\cite{deschatre2024} is recalled in Appendix~\ref{sec:complements}.

\medskip
Delays leave the marginal laws essentially unchanged: the next result extends~\cite[Chapter 4]{cox1972}. We extend $\mu^{0}$ by $0$ on $(-\infty,0)$.

\begin{prop}
 \label{prop:marginal}
For $k \in \{1,\ldots,d\}$ and $j \in \{1,\ldots,p\}$, the process
\[\tilde{N}^{0,j,k}_t = \int_{0}^{\infty} \int_{\mathbf{R}^d} \int_{\mathbf{R}^d_+}{\bf 1}_{\{0 < s+l^k \leq t \}}N^{0}(ds,\{j\},dy,dl)\]
is an inhomogeneous Poisson process with intensity
\[
(\mu^{0,j} \star \mu_{L^k})(t) = \int_{[0,t]} \mu^{0,j}(t-l)\,\mu_{L^k}(dl).
\]
Consequently, $\tilde N^{CS,k}$ is an inhomogeneous Poisson process with intensity $\sum_{j=1}^p Q^{kj}\,\mu^{0,j} \star \mu_{L^k}$.
\end{prop}

The proof is given in Appendix~\ref{sec:proof_of_prop_marginal}.

\medskip
Delays do however break the martingale structure. Let $(\mathcal{F}^0_t)_{t \geq 0}$ be the filtration generated by $N^0$,
\[
\mathcal{F}^0_t = \sigma\big(N^0((0,s] \times \{j\} \times B): s \leq t,\,j\in\{1,\ldots,p\},\, B \in \mathcal{B}(\mathbf{R}^d)\otimes \mathcal{B}(\mathbf{R}^d_+)\big),
\]
let $M^{0,j}(dt,dy,dl) = N^0(dt,\{j\},dy,dl) - \nu^0(dt, \{j\}, dy, dl)$, $j=1,\ldots,p$, and $M^0=(M^{0,1},\ldots,M^{0,p})$. The compensated version of $X^{CS}$,
\[
M^{CS}_t = \int_{0}^{\infty} \int_{\mathbf{R}^{d}} \int_{\mathbf{R}^{d}_+} \mathrm{diag}\big(y {\bf 1}_{\{0<s+l \leq t\}}\big)\,Q\, M^0(ds,dy,dl),
\]
with $\mathrm{diag}(y {\bf 1}_{\{0 < s+l \leq t\}})^{kl} = \delta_{kl}\, y^k {\bf 1}_{\{0 < s+l^k \leq t\}}$, has components that are martingales in their own filtrations by Proposition~\ref{prop:marginal}; but $M^{CS}$ is not an $(\mathcal{F}^0_t)$-martingale, since the arrival time $s+l^k$ of a jump is known as soon as the source event occurs at time $s$. For exponential delays and a constant baseline, $(N^0,\tilde N^{CS})$ is a non-linear Hawkes process, as is emphasized in Remark~\ref{rk:exp_delays}.

\begin{rk} \label{rk:exp_delays}
When the delays follow independent exponential distributions with parameter $a > 0$, that is \[\mu_L(dl) = \bigotimes_{k=1}^d a e^{-a l^k}{\bf 1}_{\{l^k > 0\}}dl^k,\]
and the intensity function $\mu^0$ is constant, the $(\mathcal{F}^0_t)$-intensity of the point process $(N^0, \tilde{N}^{CS})$ can be written explicitly (but not that of $\tilde N^{CS}$ alone). To simplify, consider the case $p=1$, $d=2$, and $Q= \begin{pmatrix}
    1 \\
    1
\end{pmatrix}$. The $(\mathcal{F}_t^0)$-intensity of $(N^{0,1},\tilde{N}^{CS,1},\tilde{N}^{CS,2})$ at time $t \geq 0$ is
\[h\Bigg(\begin{pmatrix} \mu^0 \\ 0 \\ 0\end{pmatrix} + \int_{(0,t)} \begin{pmatrix}0 & 0 & 0 \\
a &  -a & 0 \\
a & 0 & -a
\end{pmatrix}d\begin{pmatrix}
    N^{0,1}_s \\ \tilde{N}^{CS,1}_{s} \\ \tilde{N}^{CS,2}_{s}
\end{pmatrix}\Bigg),\]
where $h(x) = \max(x,0)$, see \cite{bacry2026}. Hence $(N^0,\tilde{N}^{CS,1},\tilde{N}^{CS,2})$ is a three-dimensional non-linear Hawkes process. This construction of the intensity is also studied in \cite[Example 7.3(a) p.~250]{daley2003}.
\end{rk}

\subsection{Endogenous part: Hawkes interactions} \label{sec:endogenous}

Let
\begin{equation} \label{eq:NH_measure}
N^H(dt, dz, dy) = \sum_{n \geq 1} {\bf 1}_{\{\tau_n^H < \infty\}}\delta_{(\tau_n^H,Z_n^H, Y_n^H)}(dt,dz,dy)
\end{equation}
be an integer-valued random measure on $(0,\infty) \times \{1,\ldots,d\} \times \mathbf{R}^d$, where $(\tau^H_n)$ is non-decreasing with $\tau^H_n < \tau_{n+1}^H$ on $\{\tau_n^H < \infty\}$, and where the jump sizes $(Y_n^H)$ are i.i.d. with law $\mu_Y$, independent of $(\tau^H_n, Z^H_n)$. We endow $\Omega$ with the filtration
\begin{equation} \label{eq:filtration}
\mathcal{F}_t = \mathcal{F}^0_t \vee \sigma\big(N^H((0,s] \times \{i\} \times B): s \leq t,\,i\in\{1,\ldots,d\}, B \in \mathcal{B}(\mathbf{R}^d)\big)
\end{equation}
and require that $N^H$ has $(\mathcal{F}_t)$- predictable compensator
\begin{equation}
\label{eq:nuH_measure}
\nu^H(dt,dz,dy) = \sum_{i=1}^d \lambda^{H,i}_{t}\,dt \otimes \delta_i(dz) \otimes\mu_Y(dy),
\end{equation}
with intensity
\begin{equation} \label{eq:intensity}
\begin{split}
\lambda^{H,i}_{t} &= \sum_{k=1}^d \sum_{j=1}^p Q^{kj}\int_{0}^{\infty} \int_{\mathbf{R}^{d}} \int_{\mathbf{R}^{d}_+} \varphi^{ik}(t-s-l^{k}, y^{k}){\bf 1}_{\{0 < s + l^k \leq t\}}N^0(ds,\{j\},dy,dl) \\
&+ \sum_{k=1}^d \int_{(0,t)} \int_{\mathbf{R}^{d}} \varphi^{ik}(t-s, y^{k})N^H(ds,\{k\},dy).
\end{split}
\end{equation}
Every jump of size $y^k$ of component $k$, exogenous or endogenous, instantaneously raises the intensity of component $i$ by $\varphi^{ik}(0,y^k)$, the effect then evolving according to $t\mapsto\varphi^{ik}(t,y^k)$. The point process $N^{H,i}_t = N^H((0,t]\times\{i\}\times\mathbf{R}^d)$ has $(\mathcal{F}_t)$-intensity $\lambda^{H,i}_t$, and we set
\begin{equation}\label{eq:XH}
X^{H,i}_{t} = \int_{(0,t]} \int_{\mathbf{R}^d} y^i\, N^H(ds,\{i\},dy),\qquad i=1,\ldots,d.
\end{equation}
With $M^{H,i}(dt,dy) = N^H(dt,\{i\},dy) - \nu^H(dt, \{i\}, dy)$ and $M^H = (M^{H,1},\ldots,M^{H,d})$, the process $\int_{(0,t]} \int_{\mathbf{R}^d} y^i M^{H}(ds,\{i\},dy)$ is an $(\mathcal{F}_t)$-martingale.

\subsection{The model and its functionals} \label{sec:full_model}

The model studied in the remainder of the paper is
\begin{equation} \label{eq:X}
X_{t}^i = X^{CS,i}_{t} + X^{H,i}_{t},\qquad i=1,\ldots,d,\; t \geq 0.
\end{equation}
In terms of the point measure of all jumps $N^X = \tilde N^{CS} + N^H$, we have $X^i_t = \int_{(0,t]\times\mathbf{R}^d} y^i N^X(ds,\{i\},dy)$ and, in vector form,
\begin{equation} \label{eq:intensity_compact}
\lambda^H_t = \int_{(0,t)}\int_{\mathbf{R}^d} \varphi(t-s,y)\,N^X(ds,dy),
\end{equation}
where $N^X(ds,dy)$ is the vector with components $N^X(ds,\{k\},dy)$; \eqref{eq:intensity_compact} coincides with~\eqref{eq:intensity} outside the countable set of exogenous arrival times, hence defines the same compensator. More generally, for a measurable $f: \mathbf{R}^d \to \mathcal{M}_d(\mathbf{R})$, we set $X_t(f) = X^{CS}_t(f) + X^H_t(f)$ with
\begin{equation}
\begin{split}
X^{CS}_t(f) &= \int_0^{\infty} \int_{\mathbf{R}^{d}} \int_{\mathbf{R}^{d}_+} f(y)\,\mathrm{diag}\big({\bf 1}_{\{0 < s+l \leq t\}}\big)\,Q\, N^0(ds,dy,dl),\\
X^{H}_t(f) &= \int_{(0,t]} \int_{\mathbf{R}^d} f(y)\,N^H(ds,dy),
\end{split}
\end{equation}
where $N^0(ds,dy,dl)$ and $N^H(ds,dy)$ are the vectors of random measures with components $N^{0}(ds,\{j\},dy,dl)$, $j=1,\ldots,p$, and $N^{H}(ds,\{i\},dy)$, $i=1,\ldots,d$. Thus $(X_t(f))^i = \sum_{k=1}^d \int_{(0,t]\times\mathbf{R}^d} f^{ik}(y)\,N^X(ds,\{k\},dy)$, and $X_t = X_t(f)$ for $f(y)=\mathrm{diag}(y)$.

\medskip
The multivariate Hawkes process of~\cite{bacry2013} is the particular case with no delays ($\mu_L = \bigotimes_{k=1}^d \delta_0$), unit jumps ($\mu_Y= \bigotimes_{k=1}^d \delta_1$), no common shocks ($p=d$, $Q = I_d$) and a constant baseline. From a population point of view, $\tilde{N}^{CS} + N^{H}$ is built as a Hawkes process whose migrants are generated by the delayed common shock model instead of a Poisson process, the offspring being generated in exactly the same way. Whereas dependence in the multivariate Hawkes process only arises from the endogenous interactions encoded in $\varphi$, our model also features exogenous dependence generated by the common shocks. 

\subsection{Well-posedness} \label{sec:existence}
The existence of the model is not obvious: the intensity of $N^H$ depends on $N^H$ itself and on $N^0$, so that $N^0$ and $N^H$ must be constructed simultaneously with the prescribed compensators. Following the construction of Hawkes processes in~\cite{bacry2013}, we build both from a single marked point process with marks in $\{1,\ldots,p+d\}\times\mathbf{R}^d\times\mathbf{R}^d_+$ and apply~\cite{jacod1975}.

\begin{prop} \label{prop:existence}
On a rich enough probability space, there exist $N^0$ and $N^H$ as in Sections~\ref{sec:exogenous}-\ref{sec:endogenous}: $N^0$ has intensity measure~\eqref{eq:nu0_measure} and $N^H$ has $(\mathcal{F}_t)$-compensator~\eqref{eq:nuH_measure}-\eqref{eq:intensity}. The probability measure on $\mathcal{F}_\infty$ is unique, and $N^0$ and $N^H$ have no common jump times.
\end{prop}

The construction is detailed in Appendix~\ref{sec:construction}.

\begin{prop} \label{prop:finite}
Assume that
\[
\int_0^t\int_{\mathbf{R}^d} \varphi^{ij}(s,y^j)\,\mu_Y(dy)\,ds < \infty \text{ for all } t \geq 0,\;i,j=1,\ldots,d.
\]
Then a.s. for every $t\geq0$, we have $X_t^i < \infty$ for  $i=1,\ldots,d$.
\end{prop}

The proof is given in Appendix~\ref{sec:proof_of_prop_finite}.

\section{Limit theorems} \label{sec:limit}

\subsection{Asymptotic framework} \label{sec:framework}

\begin{assumption} \label{ass:stability}
The matrix $K$ defined by
\[K^{ij} = \int_{0}^{\infty} \int_{\mathbf{R}^d} \varphi^{ij}(t,y^j)\, \mu_Y(dy)\,dt < \infty, \qquad i,j=1,\ldots,d,\]
has spectral radius strictly less than $1$.
\end{assumption}

Under Assumption~\ref{ass:stability}, with
\[
 \varphi(t) = \int_{\mathbf{R}^d} \varphi(t,y)\,\mu_Y(dy),
\]
the resolvent $\Psi(t) = \sum_{n\geq 1} \varphi^{(\star n)}(t)$ is well defined, $\varphi^{(\star n)}$ denoting the $n$-fold convolution of $\varphi$, and we set
\begin{equation}
    \label{eq:def_tildepsi}
\tilde{\Psi}(t,y) = \varphi(t,y) +  \Psi \star \varphi(t,y),
\end{equation}
which describes the total (direct and indirect) effect on $\lambda^H$ of a jump of size $y$.

\medskip
We study the model~\eqref{eq:XCS}-\eqref{eq:XH}-\eqref{eq:X} as time $T \to \infty$. To keep the process stable, the baseline depends on $T$ through the rescaling
\[\mu^{0,T}(\cdot) = \mu^0(\cdot / T),\]
where $\mu^0:[0,1] \to \mathbf{R}^p_+$ now satisfies Assumption~\ref{ass:mu0}. This is the setting of locally stationary Hawkes processes~\cite{roueff2016, roueff2019, deschatre2025}.

\begin{assumption} \label{ass:mu0}
    The function $t \mapsto \mu^0(t)$ is Lipschitz continuous on $[0,1]$.
\end{assumption}

\begin{assumption}[Moments of order $q$] \label{ass:moments}
For $q \in \{2,4\}$,
\[
\int_{\mathbf{R}_+}
    \Big( \int_{\mathbf{R}^d}
        \varphi^{ij}(s, y^j)^q\, \mu_Y(dy)
    \Big)^{1/q} ds < \infty\quad \text{for all } i,j \in \{1,\ldots,d\}.
\]
\end{assumption}

For $f: \mathbf{R}^d \to \mathcal{M}_d(\mathbf{R})$, we write $\bar f = \int_{\mathbf{R}^d} f(y)\mu_Y(dy)$ and $f \in L^q(\mu_Y)$ when $\int_{\mathbf{R}^d} f^{ij}(y)^{q}\, \mu_Y(dy) < \infty$ for all $i,j$. For $A, B \in \mathcal{M}_d(\mathbf{R})$, $A \otimes B = (A^{ij}B^{ij})_{1 \leq i,j \leq d}$ denotes the entrywise product.

\subsection{Law of large numbers} \label{sec:lln}

\begin{thm} \label{theorem:order_1_moment}
Work under Assumptions~\ref{ass:stability}, \ref{ass:mu0} and~\ref{ass:moments} with $q=2$. For every measurable $f \in L^2(\mu_Y)$,
\[\underset{v \in [0,1]}{\sup} \Big\Vert T^{-1}X_{Tv}(f)- \bar f\,\big(I_d - K\big)^{-1}Q\int_0^v \mu^0(t)\,dt\Big\Vert \to 0 \quad \text{as } T \to \infty \text{ in } L^2(\mathbf{P}).\]
\end{thm}

The proof is given in Appendix~\ref{sec:proof_of_theorem_order_1_moment}. As in~\cite{bacry2013}, the limit is the average number of migrants, here $Q \int_0^v \mu^0(t)\, dt$, inflated by $(I_d - K)^{-1}$ through the Hawkes interactions, and multiplied by the mean jump size $\bar f$. In particular, Theorem~\ref{theorem:order_1_moment} provides an estimator of the expectation of the process.

\begin{rk} \label{rem:delays}
The delay distribution does not appear in the limit. This is in line with Cox and Lewis~\cite{cox1972}: two independent Poisson processes with intensities $\mu_1,\mu_2>0$ and delayed jumps have, in a stationary regime, the marginal laws of Poisson processes with intensities $\mu_1$ and $\mu_2$. Only the marginal laws of $\tilde N^{CS}$ contribute to the first-order asymptotics.
\end{rk}

\subsection{Covariation across time scales} \label{sec:covariation}

For two square-integrable processes $X$ and $X'$ with values in $\mathbf{R}^d$, the empirical covariation matrix between $0$ and $T$ at sampling step $\Delta>0$ is
\[
V_{\Delta, T}(X,X')
    = \frac{1}{T} \sum_{i=1}^{\lfloor T / \Delta \rfloor}
    (X_{i\Delta} - X_{(i-1)\Delta})(X'_{i\Delta} - X'_{(i-1)\Delta})^{\top}.
\]
We need the following $d\times d$ matrices:
\begin{equation}
\Sigma = \mathrm{diag}\Big((I_d - K)^{-1} Q \int_0^1 \mu^0(t)\, dt\Big),
\qquad
\Sigma^{CS} = Q\, \mathrm{diag}\Big(\int_0^1 \mu^0(r)\,dr\Big)Q^{\top},
\end{equation}
the matrix of measures
\begin{equation}\label{eq:D}
D^{ij}(ds,dt) = \mu_{L^i,L^j}(ds,dt) \text{ if } i \neq j,\qquad D^{ii}(ds,dt)=0,
\end{equation}
and, for $u \geq 0$, $y \in \mathbf{R}^d$ and $f:\mathbf{R}^d \to \mathcal{M}_d(\mathbf{R})$,
\[
R_u(ds,y,f)
    = f(y)\,\delta_u(ds)
    +  \bar f\,\tilde{\Psi}(s-u,y)\, ds .
\]

\begin{thm} \label{theorem:order_2_moment}
Work under Assumptions~\ref{ass:stability}, \ref{ass:mu0} and~\ref{ass:moments} with $q=4$. Let $f,g \in L^4(\mu_Y)$ and let $\Delta_T>0$ and $\tau_T \in \mathbf{R}$ be such that $\Delta_T / T \to 0$ and $\tau_T / T \to 0$ as $T \to \infty$. Then
\[
V_{\Delta_T, T}\big(
    X(f)- \mathbf{E}[X(f)],\;
    X_{\tau_T + \cdot}(g) - \mathbf{E}[X_{\tau_T + \cdot}(g)]
\big)
-
v_{\Delta_T, \tau_T}(f,g)
\;\longrightarrow\; 0
\quad \text{in } L^2(\mathbf{P}),
\]
where
\begin{equation} \label{eq:vdelta}
    \begin{split}
v_{\Delta, \tau}(f,g)=&
\int_{\mathbf{R}_+^2} \int_{\mathbf{R}^d}
\Bigl(1 - \frac{|t-s-\tau|}{\Delta}\Bigr)^+\,
R_0(ds,y,f)\,
\Sigma \,
R_0(dt,y,g)^{\top}\mu_Y(dy)
\\[0.4em]
& +
\int_{\mathbf{R}_+^4} \int_{\mathbf{R}^d}
\Bigl(1 - \frac{|t-s-\tau|}{\Delta}\Bigr)^+\,
 R_u(ds,y,f)
\big(D(du,dv) \otimes \Sigma^{CS}\big)\\
&\hspace{6cm} \times R_v(dt,y,g)^{\top}\mu_Y(dy).
\end{split}
\end{equation}
\end{thm}

\begin{cor} \label{cor:order2}
Work under the assumptions of Theorem~\ref{theorem:order_2_moment} and assume moreover that
\[
\int_{\mathbf{R}_+} \int_{\mathbf{R}^d} \sqrt{t}\,\varphi^{ij}(t, y^j)\, \mu_Y(dy)\, dt < \infty \;\; \text{for all } i,j,
\qquad
\int_0^{\infty} \sqrt{l}\, \mu_{L^k}(dl) < \infty\;\;\text{for all } k.
\]
Then Theorem~\ref{theorem:order_2_moment} remains valid when $\mathbf{E}[X_{t}(f)]$ is replaced by
\[
\bar f\,(I_d - K)^{-1} Q \int_0^{\,t \vee 0} \mu^0(r/T)\, dr,
\]
and likewise for $g$.
\end{cor}

The proofs are given in Appendices~\ref{sec:proof_of_theorem_order_2_moment} and~\ref{sec:proof_of_cor_order2}.

\begin{rk}[Interpretation of the limit] \label{rk:interpretation}
\begin{itemize}
\item[(a)] \emph{Individual jumps.} The first term in~\eqref{eq:vdelta} coincides with the limit obtained in~\cite{bacry2013}, with an additional contribution of the jump-size distribution: it propagates through the Hawkes interactions the variance of the individual jumps. It does not involve the delays, for the same reason as in Theorem~\ref{theorem:order_1_moment} (Remark~\ref{rem:delays}), and it only involves the univariate marginals of $\mu_Y$, since $\Sigma$ is diagonal. If $\varphi=0$, it reduces to a diagonal matrix whose entries are the asymptotic variances of $X^{CS}$.
\item[(b)] \emph{Common shocks.} The second term propagates through the Hawkes interactions the covariance of $X^{CS}$ created by the common shocks. It involves the bivariate marginals of $\mu_Y$ through $\Sigma^{CS}$, coming from the jump sizes drawn simultaneously for several components, and the bivariate marginals of $\mu_L$ through $D$. It vanishes without common shocks ($p=d$ and $Q$ diagonal). If $\varphi = 0$, its diagonal is zero and, since $Q^{ij} \in \{0,1\}$, its off-diagonal entries are the asymptotic covariations of $X^{CS}$.
\item[(c)] \emph{I.i.d. delays.} If $\mu_L = \bigotimes_{k=1}^d \mu_{L^1}$, the second term rewrites
\[
\int_{\mathbf{R}_+^2} \int_{\mathbf{R}^d}
\Bigl(1 - \frac{|t-s-\tau|}{\Delta}\Bigr)^+\,
 R_0(\cdot,y,f) \star \mu_{L^1}(ds)\,\bar{\Sigma}^{CS}\,R_0(\cdot,y,g)^{\top} \star \mu_{L^1}(dt)\,\mu_Y(dy),
\]
where
\begin{equation} \label{eq:sigmabar}
\bar{\Sigma}^{CS} = \Sigma^{CS} - \mathrm{diag}\Big(Q \int_0^1 \mu^0(r)\,dr\Big)
\end{equation}
is $\Sigma^{CS}$ with zero diagonal.
\item[(d)] \emph{Unit jumps and $\varphi=0$.} If $\mu_{L^k,L^l}$ has a density, the limit covariance between components $k\neq l$ of $\tilde{N}^{CS}$ is
\[
\Sigma^{CS,kl} \int_{\mathbf{R}} \Big(1-\frac{|s+\tau|}{\Delta}\Big)^+ \mu_{L^k-L^l}(s)\,ds = \frac{\Sigma^{CS,kl}}{\Delta}\int_0^\Delta \int_{\tau}^{\tau+\Delta} \mu_{L^k-L^l}(u-v)\,dv\,du,
\]
where $\mu_{L^k-L^l}$ is the density of $L^k_1-L^l_1$. This is the covariance between $\tilde{N}^{CS,k}_{\Delta}$ and $\tilde{N}^{CS,l}_{\tau+\Delta}-\tilde{N}^{CS,l}_{\tau}$ in the stationary regime of~\cite[Chapter 4]{cox1972}, see Equations (3.17) and (4.8) therein, normalised by $\Delta$.
\item[(e)] \emph{Diagonal interactions.} If $\varphi$ is diagonal (self-excitation only), the first term is diagonal and the second one has zero diagonal. The empirical quadratic variation of each component $k$ of $X$ then coincides asymptotically with that of a univariate Hawkes process with baseline $(Q \mu^{0,T})^k$ and kernel $\varphi^{kk}$, because each component of the common shock model is an inhomogeneous Poisson process with intensity $(Q\mu^{0,T})^k$ and the delays do not affect the marginal laws as $T\to\infty$. Thus $X$ has marginals that behave like univariate Hawkes processes while its components remain correlated through the common shocks, in contrast with multivariate Hawkes processes, whose marginals are in general not Hawkes processes.
\end{itemize}
\end{rk}

\subsection{Linear impact of the jump sizes} \label{sec:linear}

Assume that
\[
\varphi^{ij}(t,y^j) = \bar{\varphi}^{ij}(t)\, y^j,\qquad \bar{\varphi}^{ij}:\mathbf{R}_+ \to \mathbf{R}_+,
\]
and that the delays are i.i.d., $\mu_L = \bigotimes_{k=1}^d \mu_{L^1}$. Assumption~\ref{ass:moments} with $q=4$ holds as soon as $\int_{\mathbf{R}^d} (y^j)^4\, \mu_Y(dy) < \infty$ for all $j$. Let
\begin{gather*}
M_1 = \int_{\mathbf{R}^d} \mathrm{diag}(y)\,\mu_Y(dy),\qquad
\Sigma_0 = \int_{\mathbf{R}^d} \mathrm{diag}(y)^2 \mu_Y(dy)\, \Sigma, \\
\Sigma_1 = \int_{\mathbf{R}^d} \mathrm{diag}(y)\, \bar{\Sigma}^{CS} \mathrm{diag}(y)\, \mu_Y(dy).
\end{gather*}
Then $\tilde{\Psi}(t,y) = \Psi(t)\, M_1^{-1}\mathrm{diag}(y)$, and the limit autocovariance of $X$, that is $v_{\Delta,\tau}(f,f)$ with $f(y)=\mathrm{diag}(y)$, is
\begin{equation}
\label{eq:variance_linear}
\begin{split}
&M_1\int_{\mathbf{R}_+^2}
\Bigl(1 - \frac{|t-s-\tau|}{\Delta}\Bigr)^+\,
\big(\delta_0(ds)I_d + \Psi(s)ds\big)M_1^{-1}\Sigma_0 M_1^{-1}\big(\delta_0(dt)I_d + \Psi(t)^{\top}dt\big)M_1 \\
&+M_1\int_{\mathbf{R}_+^2}
\Bigl(1 - \frac{|t-s-\tau|}{\Delta}\Bigr)^+\,
 \big(\delta_0 I_d + \Psi\big) \star \mu_{L^1}(ds)\,M_1^{-1}\Sigma_1 M_1^{-1}\\
&\hspace{6cm}\times\big(\delta_0 I_d + \Psi\big)^{\top} \star \mu_{L^1}(dt)\,M_1 .
\end{split}
\end{equation}
The second term involves the cross moments $\int y^iy^j\,\mu_Y(dy)$ through $\Sigma_1$. They are hard to estimate without further assumptions, even when $X$ is fully observed, since common jumps do not occur simultaneously. One way around this difficulty is to assume that the jump sizes generated by a common shock are increasing functions of a single random size $W$, \textit{i.e.} $Y^i = h^i(W)$, $i=1,\ldots,d$. Then $Y^1,\ldots,Y^d$ are comonotonic and
\begin{equation} \label{eq:comonotonic}
\int_{\mathbf{R}^d} y^i y^j\, \mu_Y(dy)
    = \int_0^1 F_{Y^i}^{-1}(u)\, F_{Y^j}^{-1}(u)\, du,
\end{equation}
where $F_{Y^i}^{-1}$ is the (left-continuous) generalised inverse of the distribution function of $\mu_{Y^i}$.

\section{Application to electricity intraday prices} \label{sec:application}

\subsection{Market and objective} \label{sec:market}

The electricity intraday market allows market participants to refine their hedging positions and to meet their balancing needs when they undergo short-term variations in production or demand. In Western Europe, electricity is traded on this market through futures contracts with delivery periods ranging from 15 minutes to one hour. The market opens at 3~p.m. on the day before delivery and closes a few minutes before delivery. This means several products, characterized by a delivery period, are available for trading simultaneously. Each product allows their owner to get a delivery of electricity on a given time interval. Market actors are incentivized to use this market as any imbalance in their positions at the time of delivery results in financial penalties. We refer to \cite{deschatre2022} for a detailed description as well as empirical stylized facts about these markets.

\medskip
Market participants seek to understand how an event affecting a given delivery hour also affects the prices of nearby delivery hours. Although the delivery periods are disjoint, events such as a sudden change in weather conditions or an unplanned outage of a power plant may have effects lasting more than one hour, and trading and imbalance-reduction strategies benefit from a precise understanding of the relationships between prices. We consider two consecutive delivery times $T_1<T_2$ with prices $P^1$ and $P^2$. Our target is the signature plot $\Delta\mapsto V_{\Delta,T_1}(P^1,P^1)$ (and likewise for $P^2$) and the Epps effect, \textit{i.e.} the dependence of the empirical covariance $V_{\Delta,T_1}(P^1,P^2)$ on the scale $\Delta$: at small scales, $P^1$ and $P^2$ rarely move simultaneously and the empirical covariance is close to zero; it then increases with $\Delta$.

\subsection{A four-dimensional model for two delivery hours} \label{sec:model_elec}

We model the prices as
\[ P_t^1 = X_t^1 - X_t^2, \qquad P_t^2 = X_t^3 - X_t^4, \]
where $X^1$ (resp. $X^3$) cumulates the positive price jumps of $P^1$ (resp. $P^2$) and $X^2$ (resp. $X^4$) the absolute sizes of the negative jumps of $P^1$ (resp. $P^2$). On $[0,T_1]$, $X$ follows the model of Section~\ref{sec:linear} with
\begin{equation} \label{eq:cs_4d}
\mu^0(t) = \begin{pmatrix} \mu^1(t) \\ \mu^1(t) \\ \mu^2(t) \\ \mu^2(t) \\ \mu^c(t) \\ \mu^c(t)\end{pmatrix}, \qquad
Q = \begin{pmatrix} 1 & 0 & 0 & 0 & 1 & 0 \\ 0 & 1 & 0 & 0 & 0 & 1 \\ 0 & 0 & 1 & 0 & 1 & 0 \\ 0 & 0 & 0 & 1 & 0 & 1 \end{pmatrix},
\end{equation}
and kernels $\varphi^{ij}(t,y^j)=\bar{\varphi}^{ij}(t)y^j$, where
\begin{equation} \label{eq:kernel_4d}
\bar{\varphi}(t) = \begin{pmatrix} 0 & \bar{\alpha}_1 e^{-\beta_1 t} & 0 & 0 \\ \bar{\alpha}_1 e^{-\beta_1 t} & 0 & 0 & 0 \\ \bar{\alpha}_c e^{-\beta_c t} & 0 & 0 & \bar{\alpha}_2 e^{-\beta_2 t} \\ 0 & \bar{\alpha}_c e^{-\beta_c t} & \bar{\alpha}_2 e^{-\beta_2 t} & 0 \end{pmatrix},
\qquad \bar{\alpha}_1,\bar{\alpha}_2,\bar{\alpha}_c \geq 0, \quad \beta_1,\beta_2,\beta_c > 0.
\end{equation}
Because of the term structure of the market, with the trading window of a given product closing a few minutes before its actual delivery, the product with price $P^2$ is still traded after $T_1$, whereas the one which price $P^1$ is not. Hence, on $(T_1,T_2]$, the model is defined by the same equations with $\mu^1$, $\mu^c$ and $\bar\alpha_1$ set to zero, so that $X^1$ and $X^2$ no longer jump.

The jump sizes of $X^1$ and $X^2$ have law $\mu_{P^1}$, those of $X^3$ and $X^4$ have law $\mu_{P^2}$, both supported on $\mathbf{R}_+$, and the delays are i.i.d. exponential with parameter $a_c>0$, $\mu_{L^1}(dl) = h_{a_c}(l)\,dl$ with $h_{a_c}(l) = a_c e^{-a_c l} \mathbf{1}_{\{l \geq 0\}}$. We write, for $i \in\{1,2\}$,
\[
m_i = \int_{\mathbf{R}_+} y\,\mu_{P^i}(dy),\qquad s_i = \int_{\mathbf{R}_+} y^2\,\mu_{P^i}(dy),\qquad
n_i = \frac{\bar\alpha_i m_i}{\beta_i},\qquad n_c = \frac{\bar\alpha_c m_1}{\beta_c}.
\]
The stability condition of Assumption~\ref{ass:stability} reads
\begin{equation}\label{eq:exp_stab}
n_i = \frac{\bar{\alpha}_i}{\beta_i}\int_{\mathbf{R}_+} y\,\mu_{P^i}(dy) < 1, \qquad i \in \{1,2\}.
\end{equation}

\begin{rk}
On the interval $[T_1, T_2]$, we will apply the limit theorems as if $(X^3,X^4)$ were a new bivariate price process. We do not take into account the impact of past events, neglecting their impact on the processes in the interval $[T_1, T_2]$. Nevertheless, the asymtotic results should remain the same as we use short-memory (exponential) kernels. 
\end{rk}

There are three sources of dependence across prices, which we describe below.
\begin{itemize}
\item[(i)] Within a maturity, the cross-excitation $\bar\alpha_i$ lets a positive jump of $P^i$ trigger a negative one and vice versa. This captures local mean reversion and reproduces the empirical signature plot. Restricted to one maturity ($P^1$ alone, $\mu^c=0$), the model is the bivariate marked Hawkes model with exponential kernel, time-dependent baseline and linear dependence on the jump sizes of~\cite{deschatre2022}. This extends the microstructure model of~\cite{bacry2013b} and has been used for optimal execution in~\cite{chatziandreou2026}.
\item[(ii)] Endogenous dependence between maturities is created by the lower-left block $\bar{\alpha}_c e^{-\beta_c t}$ of~\eqref{eq:kernel_4d}: a positive (resp. negative) jump of $P^1$ may trigger a positive (resp. negative) jump of $P^2$. This describes a directional propagation of information from the market of $P^1$ to that of $P^2$, arising solely from participants reacting to price movements of $P^1$ by taking positions on $P^2$.
\item[(iii)] Exogenous dependence is created, following~\cite{deschatre2024}, by the common shocks $\mu^c$, which affect the positive-jump processes $X^1$ and $X^3$, or the negative-jump processes $X^2$ and $X^4$, with a delay. They may represent, for example, an outage at a power plant or a weather event whose effects persist over several hours.
\end{itemize}

\medskip
\noindent In terms of models, we compare three specifications:
\begin{itemize}
\item Endo + Exo: the full model~\eqref{eq:cs_4d}-\eqref{eq:kernel_4d};
\item Endo (endogenous correlation only): no common shocks,
\begin{equation} \label{eq:constraint_endo} \bar{\mu}^c = 0, \quad a_c = 0; \end{equation}
\item Exo (exogenous correlation only): no cross-excitation between maturities,
\begin{equation} \label{eq:constraint_exo} \bar{\alpha}_c = 0,\quad \beta_c = 0. \end{equation}
\end{itemize}
Note that the Endo model and the Exo model have the same number of parameters. 
\subsection{Estimation} \label{sec:estimation}

We consider the asymptotic regime
\[ T_2=T\longrightarrow\infty, \qquad T_1=\gamma T, \qquad \gamma\in(0,1), \]
and omit the dependence of $T_1$ and $T_2$ on $T$ in the notation. Let $\bar{\varphi}_1=\bar{\varphi}$ be the kernel matrix on $[0,T_1]$ and $\bar{\varphi}_2$ the one on $(T_1,T_2]$, with resolvents $\Psi_1$ and $\Psi_2$; they are explicit, see Lemma~\ref{lemma:psi} in Appendix~\ref{sec:explicit}. The corresponding matrices of Assumption~\ref{ass:stability} are
\[
K_1 = \begin{pmatrix}
0 & n_1 & 0 & 0 \\
n_1 & 0 & 0 & 0 \\
n_c & 0 & 0 & n_2 \\
0 & n_c & n_2 & 0
\end{pmatrix},
\qquad
K_2 = \begin{pmatrix}
0 & 0 & 0 & 0 \\
0 & 0 & 0 & 0 \\
n_c & 0 & 0 & n_2 \\
0 & n_c & n_2 & 0
\end{pmatrix}.
\]
For $i \in \{1,c\}$, let $\bar{\mu}^i = \gamma^{-1} \int_0^\gamma \mu^i(s)\,ds$, and let $\bar{\mu}_1^2 = \gamma^{-1} \int_0^\gamma \mu^2(s)\,ds$ and $\bar{\mu}_2^2 = (1-\gamma)^{-1} \int_\gamma^1 \mu^2(s)\,ds$ be the average baselines of $P^2$ on each interval. The estimation proceeds in three steps.

\subsubsection*{Step 1: first-order moments}
By Theorem~\ref{theorem:order_1_moment}, in probability as $T \to \infty$,
\begin{equation}\label{eq:conv_lam1}
\widehat{\Lambda}_{1} = \frac{1}{2T_1} \begin{pmatrix} N^1_{T_1}+N^2_{T_1} \\ N^1_{T_1}+N^2_{T_1} \\ N^3_{T_1}+N^4_{T_1} \\ N^3_{T_1}+N^4_{T_1} \end{pmatrix} \longrightarrow \Lambda_1 = (I_4-K_1)^{-1} \begin{pmatrix} \bar{\mu}^1+\bar{\mu}^c \\ \bar{\mu}^1+\bar{\mu}^c \\ \bar{\mu}_1^2+\bar{\mu}^c \\ \bar{\mu}_1^2+\bar{\mu}^c \end{pmatrix},
\end{equation}
\begin{equation}\label{eq:conv_lam2}\widehat{\Lambda}_{2} = \frac{1}{2(T_2-T_1)} \begin{pmatrix} 0 \\ 0 \\ \bigl(N^3_{T_2}-N^3_{T_1}\bigr) + \bigl(N^4_{T_2}-N^4_{T_1}\bigr) \\ \bigl(N^3_{T_2}-N^3_{T_1}\bigr) + \bigl(N^4_{T_2}-N^4_{T_1}\bigr) \end{pmatrix} \longrightarrow \Lambda_2 = (I_4-K_2)^{-1} \begin{pmatrix} 0 \\ 0 \\ \bar{\mu}_2^2 \\ \bar{\mu}_2^2 \end{pmatrix}.
\end{equation}
By symmetry, $\Lambda_1 = (\ell_1,\ell_1,\ell_2,\ell_2)^\top$ and $\Lambda_2=(0,0,\ell'_2,\ell'_2)^\top$, and inverting~\eqref{eq:conv_lam1}-\eqref{eq:conv_lam2} gives
\begin{equation} \label{eq:baselines}
\bar\mu^1 = (1-n_1)\ell_1 - \bar\mu^c,\qquad
\bar\mu^2_1 = (1-n_2)\ell_2 - n_c\ell_1 - \bar\mu^c,\qquad
\bar\mu^2_2 = (1-n_2)\ell'_2 .
\end{equation}

\subsubsection*{Step 2: moments of the jump sizes}
Let $\widehat m^{(q)}_1 = \big(X^1_{T_1}(f_q)+X^2_{T_1}(f_q)\big)/\big(N^1_{T_1}+N^2_{T_1}\big)$ and $\widehat m^{(q)}_2 = \big(X^3_{T_2}(f_q)+X^4_{T_2}(f_q)\big)/\big(N^3_{T_2}+N^4_{T_2}\big)$ be the empirical moments of order $q\in\{1,2\}$ of the jump sizes, with $f_q(y)= \mathrm{diag}\big(|y^1|^q,\ldots, |y^4|^q\big)$, and set
\[
\widehat{M}_q = \mathrm{diag}\big(\widehat m^{(q)}_1,\widehat m^{(q)}_1,\widehat m^{(q)}_2,\widehat m^{(q)}_2\big).
\]
If the jump-size distributions have finite fourth moments, Theorem~\ref{theorem:order_1_moment} yields $\widehat{M}_1 \to M_1 = \mathrm{diag}(m_1,m_1,m_2,m_2)$ and $\widehat{M}_2 \to M_2 = \mathrm{diag}(s_1,s_1,s_2,s_2)$ in probability. For the cross moment we assume, as in Section~\ref{sec:linear}, that $\mu_{P^1}$ and $\mu_{P^2}$ are comonotonically coupled: a common random variable $Z$ generates the jump sizes $h_1(Z)$ and $h_2(Z)$ of $P^1$ and $P^2$, with $h_1,h_2$ nondecreasing. By~\eqref{eq:comonotonic},
\[ C = \int_{\mathbf{R}_+^2} y^1 y^2\, \mu_{P^1,P^2}(dy^1,dy^2) = \int_0^1 F_{P^1}^{-1}(u)F_{P^2}^{-1}(u)\,du, \]
which is consistently estimated by $\widehat{C} = \int_0^1 \widehat{F}_{P^1}^{-1}(u)\, \widehat{F}_{P^2}^{-1}(u)\,du$, where $\widehat{F}_{P^1}^{-1}$ (resp. $\widehat{F}_{P^2}^{-1}$) is the empirical quantile function of the jump sizes of $X^1$ and $X^2$ (resp. $X^3$ and $X^4$).

\subsubsection*{Step 3: kernels and common shock parameters}
Let
\[
R = \begin{pmatrix}
1 & -1 & 0 & 0 \\ 0 & 0 & 1 & -1
\end{pmatrix},
\qquad
J = \begin{pmatrix}
0 & 0 & 1 & 0 \\
0 & 0 & 0 & 1 \\
1 & 0 & 0 & 0 \\
0 & 1 & 0 &0
\end{pmatrix},
\]
where $R$ maps $X$ to the price process $P=(P^1,P^2)$, and $\bar\Sigma^{CS} = \bar\mu^c J$ in~\eqref{eq:sigmabar}. Plugging the empirical moments of the jump sizes in~\eqref{eq:variance_linear}, we define the $2\times 2$ matrix
\[
\begin{split}
&\hat v_{\Delta,\tau}(\Lambda, \Psi, \bar \mu^c, a_c) \\
&= R\hat M_1\int_{\mathbf{R}_+^2}
\Bigl(1 - \frac{|t-s-\tau|}{\Delta}\Bigr)^+\,
\big(\delta_0(ds)I_4 + \Psi(s)ds\big)\hat M_1^{-1}\hat M_2\, \mathrm{diag}(\Lambda)\, \hat M_1^{-1}\\
&\hspace{7cm}\times\big(\delta_0(dt)I_4 + \Psi(t)^{\top}dt\big)\hat M_1R^{\top} \\
&\quad+\bar \mu^c \hat{C}\, R\hat M_1\int_{\mathbf{R}_+^2}
\Bigl(1 - \frac{|t-s-\tau|}{\Delta}\Bigr)^+\,
 \big(\delta_0 I_4 + \Psi\big) \star h_{a_c}(ds)\,\hat M_1^{-1} J \hat M_1^{-1}\\
&\hspace{7cm}\times\big(\delta_0 I_4+ \Psi\big)^{\top} \star h_{a_c}(dt)\,\hat M_1 R^{\top}.
\end{split}
\]
The parameter of interest is
\[\theta = ( n_1, n_2, n_c, \beta_1, \beta_2, \beta_c, \bar \mu^c, a_c),\]
equivalently $( \bar \alpha_1 / \beta_1,\bar \alpha_2 / \beta_2,\bar \alpha_c / \beta_c, \beta_1, \beta_2, \beta_c, \bar \mu^c, a_c)$ given the jump-size moments. Splitting the contributions of $[0,T_1]$ and $(T_1,T_2]$, with $\hat v^{(1)}_{\Delta,\tau}(\theta) = \hat v_{\Delta,\tau}(\hat \Lambda_1, \Psi_1(\theta), \bar \mu^c, a_c)$ and $\hat v^{(2)}_{\Delta,\tau}(\theta) = \hat v_{\Delta,\tau}(\hat \Lambda_2, \Psi_2(\theta), 0, 0)$, we define the theoretical multiscale covariance matrix
\[v_{\Delta,\tau}(\theta) =
\begin{pmatrix}
  \hat v^{(1),11}_{\Delta,\tau}(\theta) & \hat v^{(1),12}_{\Delta,\tau}(\theta) \\[0.3em]
  \hat v^{(1),21}_{\Delta,\tau}(\theta) & \gamma\, \hat v^{(1),22}_{\Delta,\tau}(\theta) + (1-\gamma)\,\hat v^{(2),22}_{\Delta,\tau}(\theta)
    \end{pmatrix}
\]
and its empirical counterpart
\[
V_{\Delta,\tau} = \begin{pmatrix}
    V_{\Delta, T_1}(P^1,P^1_{\tau+\cdot}) &     V_{\Delta, T_1}(P^1,P^2_{\tau+\cdot}) \\
        V_{\Delta, T_1}(P^2,P^1_{\tau+\cdot}) &     V_{\Delta, T_2}(P^2,P^2_{\tau+\cdot})
    \end{pmatrix}.
\]
By Theorems~\ref{theorem:order_1_moment} and~\ref{theorem:order_2_moment}, $V_{\Delta_T,\tau_T}-v_{\Delta_T,\tau_T}(\theta^{\star})\to 0$ in probability as $T \to \infty$, where $\theta^{\star}$ is the true parameter, for all $\Delta_T>0$ and $\tau_T\in\mathbf{R}$ with $\Delta_T/T\to 0$ and $\tau_T/T\to 0$. The method-of-moments estimator is
\begin{equation}
\label{eq:optim}
\hat{\theta} \in \underset{\theta}{\mathrm{argmin}}
    \sum_{(\Delta, \tau)\in\mathcal{D}}\big\Vert v_{\Delta,\tau}(\theta)- V_{\Delta,\tau}\big\Vert^2 ,
\end{equation}
where $\Vert\cdot\Vert$ is the Euclidean norm and $\mathcal D$ a prescribed set of time scales and lags, subject to the stability constraints~\eqref{eq:exp_stab} and to the nonnegativity of the baselines recovered through~\eqref{eq:baselines}, that is, with $\widehat\Lambda_1 = (\hat\ell_1,\hat\ell_1,\hat\ell_2,\hat\ell_2)^\top$,
\begin{equation} \label{eq:constraint_optim}
(1-n_1)\,\hat\ell_1 \geq \bar{\mu}^c, \qquad
(1-n_2)\,\hat\ell_2 - n_c\,\hat\ell_1 \geq \bar{\mu}^c .
\end{equation}
The baselines $\bar{\mu}^1$, $\bar{\mu}^2_1$ and $\bar{\mu}^2_2$ do not enter the criterion, since $\Lambda_1$ and $\Lambda_2$ are replaced by their empirical counterparts; they are recovered afterwards from~\eqref{eq:baselines}. The integrals in $v_{\Delta,\tau}(\theta)$ are explicit for exponential kernels.

\begin{rk}
The estimator is insensitive to the shape of the baseline $\mu^0$, since only its integrals enter the limit theorems: the nuisance parameter $\mu^0$ is handled semiparametrically.\par \medskip
\end{rk}

\begin{rk}
Let $\gamma_i = \beta_i + \bar{\alpha}_i m_i$ and $\kappa_i = (1+n_i)^{-1}$, $i\in\{1,2\}$. When $\tau = 0$, $\bar \alpha_c = 0$ and $\gamma_i \neq a_c$ for $i \in \{1,2\}$, the diagonal entries of $v_{\Delta, 0}(\theta)$ are
\[v^{ii}_{\Delta,0}(\theta) = 2\, \frac{\bar{\mu}^i+\bar{\mu}^c} { 1- n_i }\, s_i \left( \kappa_i^2 + \left(1-\kappa_i^2\right) \frac{1-e^{-\gamma_i\Delta}}{\gamma_i\Delta} \right), \qquad i\in\{1,2\},\]
whereas the off-diagonal entry is
\[
\begin{split}
v^{12}_{\Delta,0}(\theta) =\;&
2\bar \mu^c  \int_{\mathbf{R}_+^2} y^1 y^2\, \mu_{P^1,P^2}(dy) \\
&\times\Big(\kappa_1 \kappa_2 - \mathcal{K}_{12}\frac{1-e^{-\gamma_1 \Delta}}{\gamma_1 \Delta} - \mathcal{K}_{21}\frac{1-e^{-\gamma_2 \Delta}}{\gamma_2 \Delta} - \big(\kappa_1\kappa_2 - \mathcal{K}_{12} - \mathcal{K}_{21}\big)\frac{1-e^{-a_c \Delta}}{a_c \Delta}\Big),
\end{split}
\]
where, for $i,j\in\{1,2\}$ with $i\neq j$,
\[\mathcal{K}_{ij} = \frac{-a_c^{2}\,\bar \alpha_i m_i\big(\gamma_i + \beta_j\big)}{\gamma_i\big(a_c + \gamma_i\big)\big(\gamma_i + \gamma_j\big)\big(a_c -\gamma_i\big)}\]
(and $\bar \mu^2 = \int_0^1 \mu^2(s)ds$). The signature plots have the same functional form as those obtained for the univariate price model in~\cite{bacry2013b}. They coincide with the signature plots of that model when the jump sizes are equal to one, consistently with Remark~\ref{rk:interpretation}(e).
\end{rk}

Generalised methods of moments have been used for Hawkes processes before: \cite{da2014} estimate a univariate Hawkes process with exponential kernel from analytic formulas for the moments and the autocorrelation function of the number of jumps on a given time interval; \cite{da2015,da2017} extend these formulas to multivariate Hawkes processes, but estimate the parameters by maximum likelihood and use the formulas to describe price movements. In contrast, our results give explicit formulas for the autocovariance function of a multivariate Hawkes process with delayed common shocks that are directly usable for statistical estimation.

\subsection{Empirical results} \label{subsection:numerical}

We use German transaction prices from EPEX from December~1 to December~20, 2022,
for the contracts with delivery at 6~p.m. and 7~p.m. For each trading day, the estimation window starts eight hours before 6~p.m., and each price is observed until one hour before its delivery time, see~\cite{deschatre2022} for a justification. As in~\cite{deschatre2024}, for each delivery period we remove, as outliers, the returns greater than 5 times the standard deviation of all returns\footnote{This corresponds to returns greater than 16\EUR{} per MWh, \textit{i.e.} 1600 times the tick size. The proportion of removed returns is less than 0.25\% for each period.}. The three models of Section~\ref{sec:model_elec} are estimated by solving~\eqref{eq:optim} under the constraints~\eqref{eq:exp_stab} and~\eqref{eq:constraint_optim}, together with~\eqref{eq:constraint_endo} or~\eqref{eq:constraint_exo} for the restricted models, with $\mathcal{D} = \{(\Delta, 0): \Delta =1,\ldots,300 \text{ seconds}\}$: we use no lags and focus on the signature plots and the Epps effect.

\begin{figure}[H]
    \centering
    \begin{tabular}{cc}
        \includegraphics[width=0.48\textwidth]{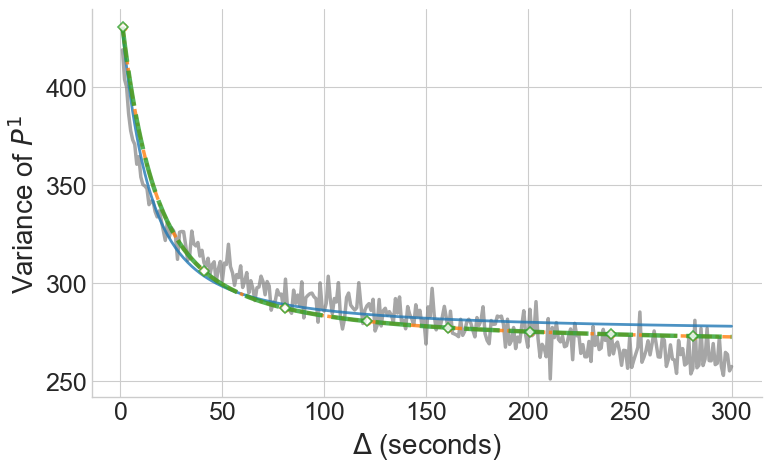} &
        \includegraphics[width=0.48\textwidth]{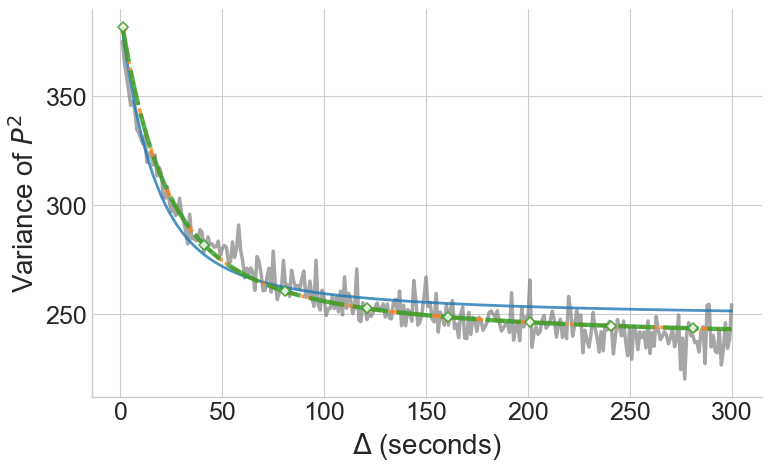}
    \end{tabular}
    \begin{tabular}{c}
        \includegraphics[width=0.48\textwidth]{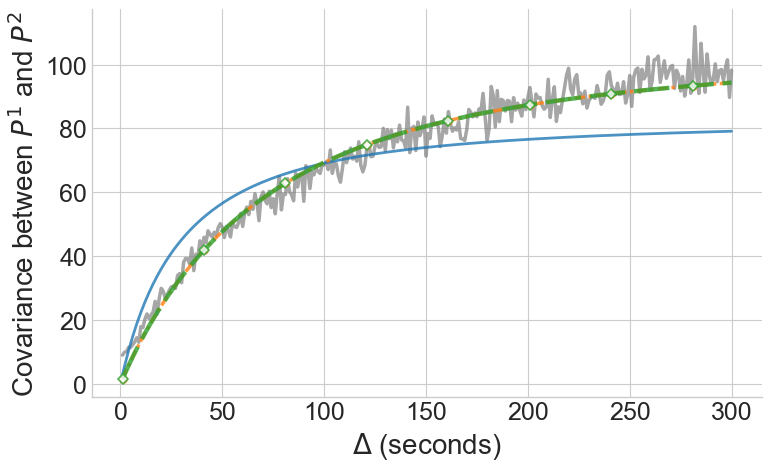}
    \end{tabular}
    \caption{Empirical covariance functions (grey solid lines) as functions of the scale $\Delta$, and theoretical covariance functions of the models Endo + Exo (green line, diamonds), Endo (blue solid line) and Exo (orange line, circles). Top left: variance of the price with delivery at 18h; top right: variance of the price with delivery at 19h; bottom: covariance between the two prices. }
    \label{fig:covPlot}
\end{figure}

\begin{table}[H]
\centering
\begin{tabular}{lccc}
\toprule
 & Endo + Exo & Endo & Exo \\
\midrule
\multicolumn{4}{l}{\textit{(a) Estimated parameters}} \\[0.2em]
$n_1=\frac{\bar{\alpha}_1}{\beta_1}\int_{\mathbf{R}_+} y\,\mu_{P^1}(dy)$ & $2.82 \times 10^{-1}$ & $2.66 \times 10^{-1}$ & $2.82 \times 10^{-1}$ \\[0.2em]
$n_2=\frac{\bar{\alpha}_2}{\beta_2}\int_{\mathbf{R}_+} y\,\mu_{P^2}(dy)$ & $2.79 \times 10^{-1}$ & $3.13 \times 10^{-1}$ & $2.79 \times 10^{-1}$ \\[0.2em]
$n_c=\frac{\bar{\alpha}_c}{\beta_c}\int_{\mathbf{R}_+} y\,\mu_{P^1}(dy)$ & $1.88 \times 10^{-11}$ & $3.95 \times 10^{-1}$ & $0$ \\
\hline
$\beta_1$ & $2.99 \times 10^{2}$ & $3.86 \times 10^{2}$ & $2.99 \times 10^{2}$ \\
$\beta_2$ & $2.20 \times 10^{2}$ & $2.75 \times 10^{2}$ & $2.20 \times 10^{2}$ \\
$\beta_c$ & $1.00 \times 10^{3}$ & $1.60 \times 10^{2}$ & $0$ \\
\hline
$\bar \mu^1$ & $2.15 \times 10^{1}$ & $5.20 \times 10^{1}$ & $2.15 \times 10^{1}$ \\
$\bar \mu^2_1$ & $0$ & $1.95 \times 10^{-14}$ & $0$ \\
$\bar \mu^2_2$ & $1.49 \times 10^{2}$ & $1.42 \times 10^{2}$ & $1.49 \times 10^{2}$ \\
\hline
$\bar{\mu}^{c}$ & $2.94 \times 10^{1}$ & $0$ & $2.94 \times 10^{1}$ \\
$a_c$ & $8.73 \times 10^{1}$ & $0$ & $8.73 \times 10^{1}$ \\
\midrule
\multicolumn{4}{l}{\textit{(b) Mean squared errors}} \\[0.2em]
Variance $P^1$ & $\mathbf{8.6 \times 10^{1}}$ & $1.1 \times 10^{2}$ & $\mathbf{8.6 \times 10^{1}}$ \\
Variance $P^2$ & $\mathbf{4.6 \times 10^{1}}$ & $9.5 \times 10^{1}$ & $\mathbf{4.6 \times 10^{1}}$ \\
Covariance $(P^1,P^2)$ & $\mathbf{1.7 \times 10^{1}}$ & $1.3 \times 10^{2}$ & $\mathbf{1.7 \times 10^{1}}$ \\
\hline
Total & $\mathbf{4.2 \times 10^{1}}$ & $1.1 \times 10^{2}$ & $\mathbf{4.2 \times 10^{1}}$ \\
\bottomrule
\end{tabular}
\caption{(a) Estimated parameters of the three models. (b) Mean squared errors between the empirical and theoretical covariance functions across time scales, for each entry and for the whole covariance matrix; bold entries indicate the lowest error in each row.}
\label{tab:results}
\end{table}

Figure~\ref{fig:covPlot} compares the empirical variances and covariance with those of the three estimated models, and Table~\ref{tab:results} reports the estimated parameters and the fitting errors. The three models reproduce the two signature plots. While the Exo model and the Endo model have the same number of parameters, the Epps effect is well reproduced by the Exo model but not by the Endo model, which cannot reach the empirical level of covariance at time scales larger than 3 minutes, being limited by the binding constraint~\eqref{eq:constraint_optim}. The Endo + Exo and Exo models produce almost identical parameters (in the full model, $n_c$ is numerically zero) and errors, about three times smaller than those of the Endo model. For all three models, $\bar \mu_1^2=0$, so that the constraint~\eqref{eq:constraint_optim} is binding. On $[0,T_1]$, the estimated baseline intensity of the product with delivery $T_2$ is zero: all of its price change events are related to price changes of the product with delivery $T_1$, either through a common shock or as a reaction to a price movement. This suggests that the three models might be too simplistic for this application, or that the estimators might be too noisy in this setting.

\medskip
The observed correlations are thus primarily driven by common shocks simultaneously affecting the prices of different delivery hours. This is consistent with market mechanisms: traders often take positions on several delivery hours simultaneously, either to optimise the value of a physical asset or in response to new information such as weather forecast updates. By contrast, endogenous correlation appears negligible. Indeed, market participants must close their positions for each delivery hour separately by the end of the trading session, in order to satisfy physical delivery constraints and avoid financial penalties.
This market structure naturally limits endogenous cross-maturity correlations. 

\begin{figure}[H]
    \centering
    \begin{tabular}{cc}
        \includegraphics[width=0.48\textwidth]{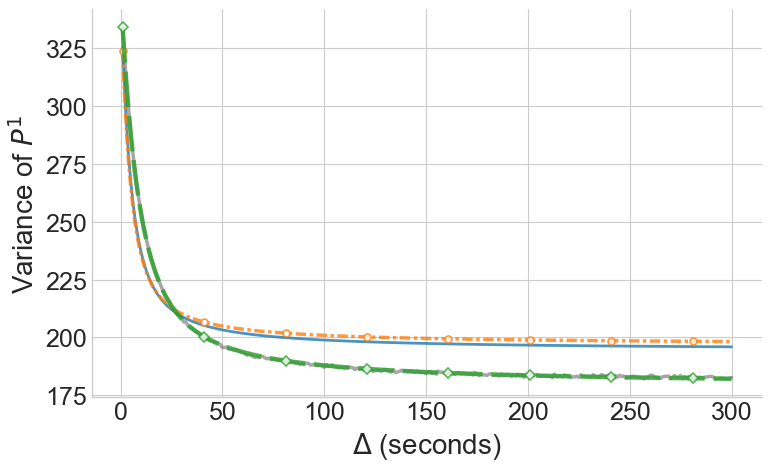} &
        \includegraphics[width=0.48\textwidth]{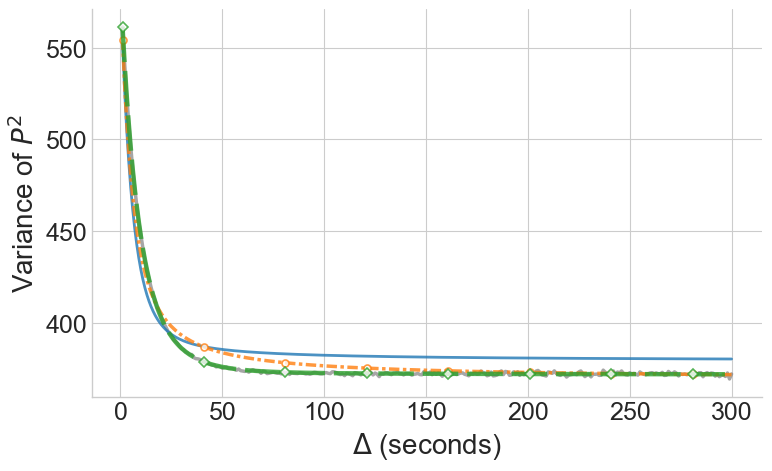}
    \end{tabular}
    \begin{tabular}{c}
        \includegraphics[width=0.48\textwidth]{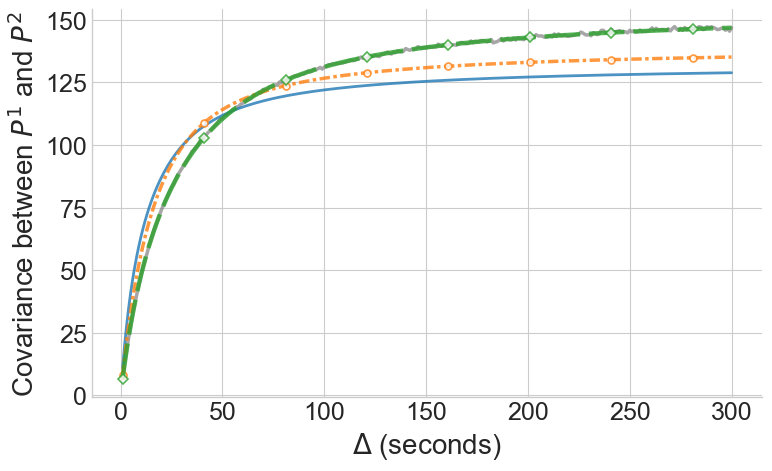}
    \end{tabular}
    \caption{Empirical covariance functions (grey solid lines) as functions of the scale $\Delta$, and theoretical covariance functions of the models Endo + Exo (green line, diamonds), Endo (blue solid line) and Exo (orange line, circles) for the synthetic dataset. Top left: variance of the price with delivery at $T_1$; top right: variance of the price with delivery at $T_2$; bottom: covariance between the two prices. }
    \label{fig:covPlotsimu}
\end{figure}

\bigskip
In this empirical study, the purely exogenous model succeeds in capturing the signature plots and the Epps effect. However, there are cases where the variances and covariance cannot be captured by a purely exogenous or a purely endogenous model. To illustrate this, we consider a synthetic dataset consisting of 100 simulations of the full model~\eqref{eq:cs_4d}--\eqref{eq:kernel_4d}, with parameters $T_1 = T_2 = 100$, $n_1 =n_2 = n_c = 0.4$, $\beta_1 = 500$, $\beta_2 = 200$, $\beta_c = 100$, $\mu_1 = \mu_2 = 10$, $\mu_c = 200$, $a_c = 200$, and jump sizes following an exponential law with parameter $0.5$. We estimate the parameters of each model using the signature plots and Epps curves averaged over the 100 simulations, and display the results in Figure~\ref{fig:covPlotsimu}, which reads like Figure~\ref{fig:covPlot} but is drawn from the synthetic dataset. Only the full model captures the long-term variances and covariance. The value of the method-of-moments objective function~\eqref{eq:optim} is equal to $0.23$ for the full model, $89.5$ for the purely exogenous model, and $148.3$ for the purely endogenous model.

\appendix

\section{Construction of the model} \label{sec:construction}

We prove Proposition~\ref{prop:existence}. The difficulty lies in the construction of the integer-valued random measure $N^H$ together with its intensity measure, which depends on $N^H$ itself. The existence can be proved from the results of~\cite{jacod1975}, similarly to the construction of the Hawkes process in \cite{bacry2013}. Another difficulty is that the intensity $\lambda^H$ also depends on the random measure $N^0$: $N^0$ and $N^H$ then need to be constructed simultaneously, with the desired intensity measures.

\medskip
We start with a non-decreasing sequence of random variables $(\tau_n)_{n \geq 1}$ on $(\Omega, \mathcal{F})$ such that $\tau_n < \tau_{n+1}$ on the event $\{\tau_n < \infty\}$. We also consider a sequence of marks $(Z_n, Y_n,L_n)_{n \geq 1}$ taking values in $\{1,\ldots,p+d\} \times \mathbf{R}^d \times \mathbf{R}^d_+$. We define the integer-valued random measure
\begin{equation} \label{eq:N_measure}
    N(dt,dz,dy,dl) = \sum_{n \geq 1} {\bf 1}_{\{\tau_n < \infty\}}\delta_{(\tau_n,Z_n,Y_n,L_n)}(dt,dz,dy,dl).
\end{equation}
Let $(\tau_n^0, Z^0_n, Y^0_n, L^0_n)_{n \geq 1}$ be the subsequence of $(\tau_n, Z_n, Y_n, L_n)_{n\geq 1}$ such that $Z_n \in \{1,\ldots,p\}$, and define the integer-valued random measure $N^0(dt,dz,dy,dl)$ as in~\eqref{eq:N0_measure}. Also, let $(\tau_n^H, Z^H_n, Y^H_n)_{n \geq 1}$ be the subsequence of $(\tau_n, Z_n-p, Y_n)_{n \geq 1}$ such that $Z_n \in \{p+1,\ldots,p+d\}$, define the integer-valued random measure $N^H(dt,dz,dy)$ as in~\eqref{eq:NH_measure}, and the processes $(\lambda^{H,k}_t)_{t \geq 0}$ as in \eqref{eq:intensity}. Consider again the filtration $(\mathcal{F}_t)_{t \geq 0}$ defined in~\eqref{eq:filtration}. At this stage, everything is defined except the probability measure, hence the law of the different quantities. From \cite{jacod1975}, there exists at most one probability measure on $(\Omega, \mathcal{F}_{\infty})$, which exists if $\Omega$ is rich enough (this is $\mathbf{P}$), such that $N$ has intensity measure
\[
\nu(ds,dz,dy,dl) = \Big(\sum_{i=1}^p \mu^{0,i}(s)ds \otimes \delta_i(dz) +  \sum_{i=1}^{d} \lambda^{H,i}_s ds\otimes \delta_{i+p}(dz)\Big) \otimes \mu_Y(dy) \otimes \mu_L(dl).
\]
Since $N^0(ds,dz,dy,dl)$ satisfies
\[
N^0(ds,B, dy, dl) = N(ds, B \cap \{1,\ldots,p\}, dy, dl)
\]
for any $B \subset \{1,\ldots,p+d\}$, its intensity measure satisfies
\[
\nu^0(ds, B, dy, dl) = \sum_{i=1}^p \mu^{0,i}(s)ds \otimes \delta_i(B) \otimes \mu_Y(dy) \otimes \mu_L(dl),
\]
which is the intensity measure~\eqref{eq:nu0_measure} of $N^0$. In the same way, since $N^H(ds,dz,dy)$ satisfies
\[
N^H(ds, B, dy) = N(ds, \{i+p:i\in B\}  \cap \{p+1,\ldots,p+d\}, dy, \mathbf{R}_+^d)
\]
for any $B \subset \{1,\ldots,p+d\}$, its intensity measure satisfies
\[
\nu^H(ds, B, dy) = \sum_{i=1}^d \lambda^{H,i}_sds \otimes \delta_i(B) \otimes \mu_Y(dy),
\]
which is the intensity measure~\eqref{eq:nuH_measure} of $N^H$. The construction is complete. Note that the point processes $N^H$ and $N^0$ never jump simultaneously, by definition of the random measure $N$.

\section{Complements on the common shock component} \label{sec:complements}

\begin{ex} \label{ex:DeschatreWarinCommonShock}
The common shock model of Deschatre and Warin~\cite{deschatre2024} is defined by $p=2d$, the intensity function
    \[
        \mu^{0,i}(s)=\begin{cases}
            \mu e^{-\kappa (T_i-s)}  & i=1,\ldots,d, \\
            \mu_c e^{-\kappa (T_{i-d}-s)}  - \mu_c e^{-\kappa (T_{i+1-d}-s)} & i=d+1,\ldots,2d-1, \\
            \mu_c e^{-\kappa (T_d-s)}& i=2d,
        \end{cases}
    \]
with $\kappa$, $\mu$, $\mu_c > 0$ and $(T_i)_{i=1,\ldots,d}$ an increasing sequence of positive real numbers, and the matrix
    \[
        Q = \begin{pmatrix}
            1 & 0 & \cdots & 0 & 1 & 1 & \cdots & 1 \\
            0 & 1 & \ddots & \vdots & 0 & 1 & \ddots & \vdots \\
            \vdots & \ddots & \ddots & 0 & \vdots & \ddots & \ddots & 1 \\
            0 & \cdots & 0 & 1 & 0 & \cdots & 0 & 1
        \end{pmatrix} \in \mathcal{M}_{d, 2d}(\mathbf{R}),
    \]
see \cite[Proposition 3.4]{deschatre2024}. Each component $N^{CS,k}$, $k=1,\ldots,d$, is a Poisson process with intensity $(\mu + \mu_c)e^{-\kappa(T_k-t)}$ at time $t \geq 0$. Moreover, since
\[
\mathrm{Cov}\bigl(N^{CS,k}_t,N^{CS,l}_t\bigr)
= (\mu \delta_{k,l} + \mu_c)
\int_0^t e^{-\kappa(\max(T_k,T_l)-s)}ds,
\]
the correlation between components $k$ and $l$ of $N^{CS}_t$ is constant in time and equal to
\[
\frac{\mu_c}{\mu + \mu_c} \, e^{-\frac{\kappa}{2} |T_k - T_l|}.
\]
\end{ex}

\section{Proofs} \label{sec:proofs}

In the following, $C$ denotes a constant that can vary from one line to another, and $C_x$ denotes a constant that depends on the quantity $x$. $\| M \| = \Big(\sum_{i=1}^d \sum_{j=1}^p (M^{ij})^2\Big)^{1/2}$ is the Euclidean norm of a matrix $M \in \mathcal{M}_{d,p}(\mathbf{R})$ and we also use the norm $\| M \|_1 = \sum_{i=1}^d \sum_{j=1}^p |M^{ij}|$. $\| f\|_{\infty}$ denotes the $L^{\infty}([0,1])$ norm of a function $f$ defined on $[0,1]$, that is, $\| f\|_{\infty} = \underset{t \in [0,1]}{\sup}|f(t)|$.

\subsection{Proof of Proposition~\ref{prop:marginal}}
\label{sec:proof_of_prop_marginal}

The process $\tilde{N}^{0,j,k}$ jumps at the random times $\tau^{0,j}_n + L^{0,k}_n$, where $(\tau^{0,j}_n)_{n \geq 1}$ is the sequence of jump times of $N^{0,j}$. Its Laplace functional is then given by
\[
\begin{split}
&\exp\Big(\int_0^{\infty} \int_{\mathbf{R}_+}(\mathrm{e}^{-g(s+l^k)}-1)\mu^{0,j}(s)ds \, \mu_{L^k}(dl^k)\Big) \\
&= \exp\Big(\int_0^{\infty}  (e^{-g(s)}-1) \int_0^s \mu^{0,j}(s-l^k)\mu_{L^k}(dl^k) ds \,  \Big)
\end{split}
\]
for a non-negative measurable function $g :\mathbf{R}_+ \to \mathbf{R}_+$, according to \cite[Theorem 3.2.2]{bremaud2020}. This is the Laplace functional of an inhomogeneous Poisson process with the desired intensity. Finally, the processes $\tilde N^{0,j,k}$, $j=1,\ldots,p$, are independent since they are built from the restrictions of the Poisson random measure $N^0$ to the disjoint sets $(0,\infty)\times\{j\}\times\mathbf{R}^d\times\mathbf{R}^d_+$, hence $\tilde N^{CS,k} = \sum_{j} Q^{kj}\tilde N^{0,j,k}$ is an inhomogeneous Poisson process with the sum of the intensities.

\subsection{Proof of Proposition~\ref{prop:finite}}
\label{sec:proof_of_prop_finite}

 We have
 \[
    \lambda_t^H =  \lambda^0_t +\int_{(0,t)} \int_{\mathbf{R}^{d}} \varphi(t-s, y)N^H(ds,dy)
\]
with
\[
\lambda^{0,i}_t = \sum_{k=1}^d \int_{0}^{\infty}\sum_{j=1}^p Q^{kj}\int_{\mathbf{R}^{d}} \int_{\mathbf{R}^{d}_+} {\bf 1}_{\{0 < s + l^k \leq t\}}\varphi^{ik}(t-s-l^{k}, y^{k})N^0(ds,\{j\},dy,dl).
\]
Since
\[
\int_{(0,s)} \int_{\mathbf{R}^{d}} \varphi(s-u, y)N^H(du,dy) =  \int_0^s \int_{\mathbf{R}^{d}} \varphi(s-u, y)N^H(du,dy)
\]
for almost every $s \geq 0$, we have, using Fubini's theorem three times,
\[
\begin{split}
\int_0^t \int_{(0,s)} \int_{\mathbf{R}^{d}} \varphi(s-u, y)N^H(du,dy)ds
&=  \int_{\mathbf{R}^d} \int_0^{t}\int_u^t \varphi(s-u, y)ds \,N^H(du,dy)\\
&=\int_{\mathbf{R}^d} \int_0^{t}\int_0^{t-u} \varphi(s, y)ds \,N^H(du,dy)\\
&= \int_{\mathbf{R}^d} \int_0^{t}\varphi(s, y) \int_0^{t-s}  \,N^H(du,dy) ds.
\end{split}
\]
In the same way,
\[
\begin{split}
&\int_0^t \int_{0}^{\infty}\int_{\mathbf{R}^{d}} \int_{\mathbf{R}^{d}_+} {\bf 1}_{\{0 < u + l^k \leq s\}}\varphi^{ik}(s-u-l^{k}, y^{k})N^0(du,\{j\},dy,dl)ds\\
&= \int_{\mathbf{R}^{d}} \int_0^{\infty} \int_{u+l^k}^{t} \int_{\mathbf{R}^{d}_+} {\bf 1}_{\{0 < u + l^k \leq s\}}\varphi^{ik}(s-u-l^{k}, y^{k})N^0(du,\{j\},dy,dl)ds\\
&=\int_{\mathbf{R}^d} \int_0^{\infty}\int_{\mathbf{R}^{d}_+}\int_0^{t-u-l^k}  {\bf 1}_{\{0 < u + l^k \leq t\}}\varphi^{ik}(s, y^k)ds \,N^0(du,\{j\},dy, dl)\\
&= \int_{\mathbf{R}^d} \int_0^{t}\varphi^{ik}(s, y) \int_0^{\infty}\int_{\mathbf{R}^d_+}{\bf 1}_{\{0 < u + l^k \leq t-s\}} \,N^0(du,\{j\},dy, dl) ds,
\end{split}
\]
which leads to
\[
\int_0^t \lambda^0_sds = \int_{\mathbf{R}^d}  \int_0^t \varphi(s,y) \int_0^{\infty}\int_{\mathbf{R}^d_+} \mathrm{diag}({\bf 1}_{\{ 0 < u+l \leq t-s\}})QN^0(du,dy,dl) ds.
\]
Hence, $\int_0^t \lambda^H_s ds$ satisfies the renewal equation
\begin{equation} \label{eq:renewal}
\begin{split}
\int_0^t \lambda^H_s ds =&  \int_{\mathbf{R}^d}  \int_0^t \varphi(s,y) \int_0^{\infty} \int_{\mathbf{R}^d_+}\mathrm{diag}({\bf 1}_{\{ 0 < u+l \leq t-s\}})QN^0(du,dy,dl) ds \\
&+ \int_{\mathbf{R}^d} \int_0^{t}\varphi(s, y) \int_0^{t-s}  \,M^H(du,dy) ds \\
&+ \int_0^{t}\int_{\mathbf{R}^d} \varphi(s, y) \mu_Y(dy)\int_0^{t-s}\lambda^H_u \,du \,ds.
\end{split}
\end{equation}
As
 \[
 \mathbf{E}[N^H_t] = \mathbf{E}\Big[\int_0^{t} \lambda^H_s ds\Big],
 \]
 we get
 \[
  \mathbf{E}[N^H_t] \leq p\sum_{k=1}^d \int_0^{t}  \int_{\mathbf{R}^{d}} \varphi^{ik}(s, y^{k})\mu_{Y}(dy)ds \;\int_0^t \mu^{0,i}(u)du  + \int_0^{t}\int_{\mathbf{R}^d} \varphi(s, y) \mu_Y(dy)\mathbf{E}[N^H_{t-s}]ds.
 \]
Since $\int_0^t \mu^0(s)ds$ and $\int_0^{t}\int_{\mathbf{R}^d} \varphi(s, y) \mu_Y(dy)ds$ are locally bounded, it follows from Lemma 23 in \cite{delattre2016} that $t \mapsto \mathbf{E}[N^H_t]$ is locally bounded, hence $N^H_t < \infty$ a.s. for all $t \geq 0$. The result of Proposition~\ref{prop:finite} follows.

\subsection{Proof of Theorem~\ref{theorem:order_1_moment}}
\label{sec:proof_of_theorem_order_1_moment}

\begin{lem}\label{lemma:sol_convol} For all $t \geq 0$ and any measurable function $f: \mathbf{R}^d  \to \mathcal{M}_{d}(\mathbf{R})$ such that  $\int_{\mathbf{R}^d}f(y) \mu_Y(dy) < \infty$,
\[
\begin{split}
X^H_t(f) &=  \bar{f}\int_0^t \Psi(t-s)  \int_0^{\infty} \int_{\mathbf{R}_+^d} \mathrm{diag}({\bf 1}_{\{0 < u+l \leq s\} }) Q\mu^0(u/T)\mu_L(dl)\,du\,ds  \\
&+\bar{f}\int_0^t\int_{\mathbf{R}^d} \tilde{\Psi}(t-s,y) \int_0^{\infty} \int_{\mathbf{R}_+^d}\mathrm{diag}({\bf 1}_{\{0 < u+l \leq s\} })QM^0(du,dy,dl) \,ds \\
&+\int_0^t\int_{\mathbf{R}^d}f(y) M^H(ds,dy) + \bar{f}\int_0^t\int_{\mathbf{R}^d}\tilde{\Psi}(t-s, y)  \int_0^s M^H(du,dy) \,ds
\end{split}
\]
with
\[
\bar{f} = \int_{\mathbf{R}^d} f(y)\mu_Y(dy).
\]
\end{lem}

\begin{proof} Under Assumption~\ref{ass:stability}, the renewal equation~\eqref{eq:renewal} has a unique solution
\[
\begin{split}
\int_0^t \lambda^H_sds &=
\int_{\mathbf{R}^d}  \int_0^t \varphi(s,y) \int_0^{\infty} \int_{\mathbf{R}^d_+}\mathrm{diag}({\bf 1}_{\{ 0 < u+l \leq t-s\}})QN^0(du,dy,dl) ds \\
&+ \int_0^t \Psi(t-s)\int_{\mathbf{R}^d}  \int_0^s \varphi(u,y) \int_0^{\infty} \int_{\mathbf{R}^d_+}\mathrm{diag}({\bf 1}_{\{ 0 < r+l \leq s-u\}})QN^0(dr,dy,dl) ds\\
&+\int_{\mathbf{R}^d} \int_0^{t}\varphi(t-s, y) \int_0^{s}  \,M^H(du,dy) ds \\
&+ \int_0^t \Psi(t-s)\int_{\mathbf{R}^d} \int_0^{s}\varphi(s-u, y) \int_0^{u}  \,M^H(dr,dy) ds,
\end{split}
\]
see Lemma 3 in \cite{bacry2013}.
From the definition of $\tilde{\Psi}$ in~\eqref{eq:def_tildepsi}, we have
\begin{equation}
\begin{split}
\int_0^t \lambda^H_s ds =&  \int_0^t \int_{\mathbf{R}^d}\tilde{\Psi}(t-s,y) \int_0^{\infty} \int_{\mathbf{R}^d_+}\mathrm{diag}({\bf 1}_{\{ 0 < u+l \leq s\}})QN^0(du,dy,dl)   ds \\
&+  \int_0^t \int_{\mathbf{R}^d} \tilde{\Psi}(t-s,y) \int_0^{s}  \,M^H(du,dy) ds.
\end{split}
\end{equation}
We conclude the proof by writing
\[
X^{H}_t(f) =  \int_{(0,t]}\int_{\mathbf{R}^d}f(y) M^H(ds,dy) + \bar{f}\int_0^t \lambda^H_sds
\]
and
\[
N^0(ds,dy,dl) = M^0(ds,dy,dl) + \mu^0(s)ds\, \mu_Y(dy)\mu_L(dl).
\]
\end{proof}

\begin{lem} \label{lemma:conv_int}
Let $p \in [0,1)$ and assume that $\int_0^{\infty} t^p \int_{\mathbf{R}^d} \varphi(t,y)\mu_Y(dy)dt < \infty$ component-wise and $\int_0^{\infty} l^p \mu_{L^k}(dl) < \infty$ for $k=1,\ldots,d$. We have
\[
T^{p-1} \int_0^T s^p\Psi(s)ds \to 0
\]
and
\[
T^{p-1} \int_0^T t^p \mu_{L^k}(dt) \to 0,\;k=1,\ldots,d,
\]
as $T \to \infty$.
\end{lem}

\begin{proof}
The first part, concerning $\Psi$, has been established in the proof of \cite[Lemma 5]{bacry2013}. For the second part, we use exactly the same arguments. With $G(t) = \int_0^t s^p\mu_{L^k}(ds)$, integrating by parts, we get
\[
\frac{1}{T^{1-p}}\int_0^T t^p \mu_{L^k}(dt) = G(T) - \frac{1-p}{T^{1-p}} \int_0^T G(t)dt.
\]
Since $G(T)$ converges as $T \to \infty$, $\frac{1}{T^{1-p}}\int_0^T t^p \mu_{L^k}(dt)$ converges to 0.
\end{proof}

\begin{lem} \label{lemma:exp_p}Let $p \in [0,1)$ and assume that $\int_0^{\infty} t^p \int_{\mathbf{R}^d} \varphi(t,y)\mu_Y(dy)dt < \infty$ component-wise and $\int_0^{\infty} l^p \mu_{L^k}(dl) < \infty$ for $k=1,\ldots,d$. For any measurable function $f: \mathbf{R}^d  \to \mathcal{M}_{d}(\mathbf{R})$ such that  $\int_{\mathbf{R}^d}f(y) \mu_Y(dy) < \infty$, we have
\[
T^p\Big(T^{-1}\mathbf{E}[X_{Tv}(f)] - \int_{\mathbf{R}^d}f(y)\mu_Y(dy)(I_d-K)^{-1}Q\int_0^v \mu^0(s)ds\Big) \to 0
\]
as $T \to \infty$ uniformly in $v \in [0,1]$.
\end{lem}

\begin{proof}
Using Lemma~\ref{lemma:sol_convol},
\[
T^p\Big(T^{-1}\mathbf{E}[X_{Tv}(f)] - \int_{\mathbf{R}^d}f(y)\mu_Y(dy)(I_d-K)^{-1}Q\int_0^v \mu^0(s)ds\Big)
\]
is equal to the sum of
\begin{equation}  \label{eq:exp_term1}
T^p\Big(\bar{f}\int_{Tv}^{\infty} \Psi(s)ds Q\int_0^v \mu^0(s)ds +  \bar{f}\int_0^{Tv} \Psi(s)  \int_{v-s/T}^{v}\mu^0(u)du\,ds\Big)
\end{equation}
and
\begin{equation} \label{eq:exp_term3}
- T^{p-1}\bar{f}\int_0^{Tv} \Psi(s)\int_0^{Tv-s}\int_{\mathbf{R}^d_+} Q\mathrm{diag}\big(\mathbf{1}_{\{u+l > Tv-s\}}\big) \mu^0(u/T)\mu_L(dl)ds.
\end{equation}
The term~\eqref{eq:exp_term1} is bounded component-wise by
\[
T^p\bar{f}\Big(v\int_{Tv}^{\infty} \Psi(s)ds   +  T^{-1}\bar{f}\int_0^{Tv} s\Psi(s)  ds\Big)Q\|\mu^0\|_{\infty},
\]
which goes to 0 as $T \to \infty$, uniformly in $v$, see the convergence of the term (15) in the proof of \cite[Lemma 5]{bacry2013}.

\medskip
The Euclidean norm of \eqref{eq:exp_term3} is bounded by
\[
C\Vert\bar{f}\Vert \Big\Vert \int_0^{\infty} \Psi(s)ds\Big\Vert  \sum_{i=1}^p \|\mu^{0,i}\|_{\infty} \sum_{i=1}^d T^{p-1}\int_0^{\infty} (l \wedge T)\mu_{L^i}(dl) \to 0\]
as $T \to \infty$ using Lemma~\ref{lemma:conv_int} and the integrability of $l^p$ against the measure $\mu_{L^i}$. The convergence of \eqref{eq:exp_term3} is uniform in $v \in [0,1]$, and the proof is complete.
\end{proof}

We consider the entrywise product of two real valued $d \times d$ matrices $f$ and $g \in \mathcal{M}_d(\mathbf{R})$ defined by $f \otimes g = (f^{ij}g^{ij})_{i,j=1,\ldots,d}$. For a measurable function $f: \mathbf{R}^d \to \mathcal{M}_d(\mathbf{R})$ such that $\int_{\mathbf{R}^d}f\otimes f(y)\mu_Y(dy) < \infty$, we define the square-integrable $(\mathcal{F}_t)$-martingale
\[
M^H_t(f) = \int_{(0,t]} \int_{\mathbf{R}^d} f(y)M^H(ds,dy),\;\;t \geq 0,
\]
with values in $\mathbf{R}^d$. Also, we define the square-integrable process
\[
M^{CS}_t(f) = \int_0^{\infty} \int_{\mathbf{R}^d} f(y)\int_{\mathbf{R}_+^d}\mathrm{diag}({\bf 1}_{\{0 < s+l \leq t\}})Q M^0(ds,dy, dl),\;\;t \geq 0.
\]

\begin{lem} \label{lemma:control_sup_order_2_0} For any measurable function $f: \mathbf{R}^d  \to \mathcal{M}_{d}(\mathbf{R})$ such that  \[\int_{\mathbf{R}^d}f \otimes f(y) \mu_Y(dy) < \infty,\]
there exists a constant $C_{\mu^0}$ such that for all $t, h \geq 0$:
    \[
    \mathbf{E}\Big[\underset{t \leq s \leq t+h}{\sup} \Big\Vert M^{CS}_s(f) - M^{CS}_t(f)\Big\Vert^2\Big] \leq \Big\Vert \int_{\mathbf{R}^d}f\otimes f(y) \mu_Y(dy)\Big\Vert_1 C_{\mu^0} h.
    \]
\end{lem}

\begin{proof} We have, using the Cauchy-Schwarz inequality,
\[
\begin{split}
 \mathbf{E}\Big[&\underset{t \leq s \leq t+h}{\sup} \Big\Vert M^{CS}_s(f) - M^{CS}_t(f)\Big\Vert^2\Big] \leq  \sum_{i=1}^d  \mathbf{E}\Big[\underset{t \leq s \leq t+h}{\sup} \Big| M^{CS,i}_s(f) - M^{CS,i}_t(f)\Big|^2\Big]\\
 &\leq d\,p\sum_{i,k=1}^d \sum_{r=1}^p \mathbf{E}\Big[\underset{t \leq s \leq t+h}{\sup} \Big| \int_{0}^{\infty}\int_{\mathbf{R}^d} \int_{\mathbf{R}^d_+} f^{ik}(y){\bf 1}_{\{t< u+l^k\leq s\}} Q^{kr} M^{0,r}(du,dy,dl)\Big|^2\Big].
 \end{split}
 \]
From Proposition~\ref{prop:marginal},
\[
\int_0^{\infty}\int_{\mathbf{R}^d} \int_{\mathbf{R}^d_+} f^{ik}(y){\bf 1}_{\{ 0< u+l^k\leq s\}} Q^{kr} M^{0,r}(du,dy,dl)
\]
is a martingale in its own filtration, with quadratic variation equal to
\[
\int_0^{\infty}\int_{\mathbf{R}^d} \int_{\mathbf{R}^d_+} (f^{ik}(y))^2{\bf 1}_{\{0<u+l^k\leq s\}} (Q^{kr})^2 N^{0,r}(du,dy,dl).
\]
Hence, the Burkholder-Davis-Gundy (BDG) inequality yields
\[
\begin{split}
 \mathbf{E}\Big[\underset{t \leq s \leq t+h}{\sup} &\Big| \int_{0}^{\infty}\int_{\mathbf{R}^d} \int_{\mathbf{R}^d_+} f^{ik}(y){\bf 1}_{\{t< u+l^k\leq s\}} Q^{kr} M^{0,r}(du,dy,dl)\Big|^2\Big] \\
 &\leq 4  \mathbf{E}\Big[\int_0^{\infty}\int_{\mathbf{R}^d} \int_{\mathbf{R}^d_+} (f^{ik}(y))^2{\bf 1}_{\{t < u+l^k\leq t+h\}} (Q^{kr})^2 N^{0,r}(du,dy,dl)\Big]\\
 & \leq 4 \int_{\mathbf{R}^d}(f^{ik}(y))^2\mu_Y(dy) \|\mu^{0,r}\|_{\infty} \int_0^{\infty} \int_0^{\infty}{\bf 1}_{\{t < u+l^k\leq t+h\}} du \,\mu_{L^k}(dl^k)\\
& \leq 4 \int_{\mathbf{R}^d}(f^{ik}(y))^2\mu_Y(dy) \|\mu^{0,r}\|_{\infty} h.
 \end{split}
\]
The result follows.
\end{proof}

\begin{lem} \label{lemma:control_sup_order_2_H} For any measurable function $f: \mathbf{R}^d \to \mathcal{M}_{d}(\mathbf{R})$ such that $\int_{\mathbf{R}^d} f \otimes f(y)\mu_Y(dy) < \infty$, there exists a constant $C_{\mu^0,\varphi}$ such that for all $t,h \geq 0$:
    \[
    \mathbf{E}\Big[\underset{t \leq s \leq t+h}{\sup} \Big\Vert M^H_s(f) - M^H_t(f)\Big\Vert^2\Big] \leq \Big\Vert \int_{\mathbf{R}^d} f \otimes f(y) \mu_Y(dy)\Big\Vert_1 C_{\mu^0,\varphi} h.
    \]
\end{lem}

\begin{proof}
The BDG inequality yields
\[
    \mathbf{E}\Big[\underset{t \leq s \leq t+h}{\sup} \Big\Vert M^H_s(f) - M^H_t(f)\Big\Vert^2\Big] \leq 4 \sum_{i=1}^d  \mathbf{E}\Big[\big[M^{H,i}(f), M^{H,i}(f)\big]_{t+h}-\big[M^{H,i}(f), M^{H,i}(f)\big]_{t}\Big]
\]
with
\[\big[M^{H,i}(f), M^{H,i}(f)\big]_{t}= \sum_{k=1}^d \int_0^t \int_{\mathbf{R}^d} f^{ik}(y)^2N^{H,k}(ds,dy).
\]
Hence
\[
\big[M^{H,i}(f), M^{H,i}(f)\big]_{t} = X_t^{H,i}(f \otimes f).
\] As $\overline{ f \otimes f} = \int_{\mathbf{R}^d} f \otimes f(y) \mu_Y(dy) < \infty$ component-wise, Lemma~\ref{lemma:sol_convol} yields that $\mathbf{E}[X^H_{t+h}(f \otimes f)-X^H_{t}(f \otimes f)]$ is equal to
\[
\begin{split}
&\overline{ f \otimes f} \Big(\int_{t}^{t+h} \Psi(s)\int_0^{\infty} \int_{\mathbf{R}_+^d} \mathrm{diag}({\bf 1}_{\{0 < u+l \leq t+h-s\} }) Q\mu^0(u/T)\mu_L(dl)\,du\,ds \\
&+  \int_{0}^{t} \Psi(s)\int_0^{\infty} \int_{\mathbf{R}_+^d} \mathrm{diag}({\bf 1}_{\{t-s < u+l \leq t+h-s\} }) Q\mu^0(u/T)\mu_L(dl)\,du\,ds \Big)\\
&\leq \overline{ f \otimes f} \Big(\int_{t}^{t+h} \Psi(s)\int_0^{\infty} \int_{\mathbf{R}_+^d} \mathrm{diag}({\bf 1}_{\{0 < u+l \leq h\} }) Q\mu^0(u/T)\mu_L(dl)\,du\,ds \\
&+  \int_{0}^{\infty} \Psi(s)ds  \|\mu^0\|_{\infty} h\Big), \\
\end{split}
\]
hence
\begin{equation}\label{eq:control_eH}
\mathbf{E}\big[X^H_{t+h}(f \otimes f)-X^H_{t}(f \otimes f)\big] \leq 2\overline{ f \otimes f} \int_{0}^{\infty} \Psi(s)ds  \|\mu^0\|_{\infty} h
\end{equation}
component-wise, which completes the proof.
\end{proof}

We are now ready to prove Theorem~\ref{theorem:order_1_moment}.  Lemma~\ref{lemma:sol_convol} yields
\[
\begin{split}
&\underset{v \in [0,1]}{\sup} \big\Vert X^H_{Tv}(f)-\mathbf{E}[X^H_{Tv}(f)]\big\Vert \\
&\leq \Vert\bar{f}\Vert \int_0^{T} \underset{0 \leq t  \leq T}{\sup} \Big\Vert\int_{\mathbf{R}^d} \tilde{\Psi}(s,y) \mathrm{diag}(\mathbf{1}_{\{u+l \leq t\}})QM^0(du,dy,dl)\Big\Vert ds  \\
&+ \underset{0 \leq t  \leq T}{\sup} \big\Vert M^H_t(f)\big\Vert +\Vert\bar{f} \Vert\int_0^{T} \underset{0 \leq t  \leq T}{\sup} \Big\Vert\int_{\mathbf{R}^d} \tilde{\Psi}(s,y) \int_0^t M^H(du,dy)\Big\Vert ds \\
&=\|\bar{f}\| \int_0^{T} \underset{0 \leq t  \leq T}{\sup} \,\big\Vert M^{CS}_t(\tilde{\Psi}(s,\cdot))\big\Vert ds \\
&+ \underset{0 \leq t  \leq T}{\sup} \big\Vert M^H_t(f)\big\Vert +\|\bar{f} \|\int_0^{T}  \underset{0 \leq t  \leq T}{\sup} \,\big\Vert M^{H}_t(\tilde{\Psi}(s,\cdot))\big\Vert ds.
\end{split}
\]
Using Lemma~\ref{lemma:control_sup_order_2_0} and the Cauchy-Schwarz inequality, we get that
\[
\mathbf{E}\Big[\Big( \int_0^{T} \underset{t  \leq T}{\sup} \,\big\|M^{CS}_t(\tilde{\Psi}(s,\cdot))\big\|ds\Big)^2\Big]\]
is less than
\[
\begin{split}
&C_{\mu^0}\int_0^T \int_0^T \Big\|\int_{\mathbf{R}^d}\tilde{\Psi}(u,y)^{\otimes 2}\mu_Y(dy)\Big\|_1^{1/2}\Big\|\int_{\mathbf{R}^d}\tilde{\Psi}(s,y)^{\otimes 2}\mu_Y(dy)\Big\|_1^{1/2}du\,ds\,T  \\
&\leq C_{\mu^0}\Big(\int_0^{\infty} \Big\|\int_{\mathbf{R}^d}\tilde{\Psi}(u,y)^{\otimes 2}\mu_Y(dy)\Big\|_1^{1/2}du\Big)^2T
\end{split}
\]
where $\int_0^{\infty} \Big\Vert\int_{\mathbf{R}^d}\tilde{\Psi}(u,y)^{\otimes 2}\mu_Y(dy)\Big\Vert_1^{1/2}du< \infty$ under Assumption~\ref{ass:moments} with $q=2$, from the definition of $\tilde{\Psi}$ in \eqref{eq:def_tildepsi}.
In the same way, Lemma~\ref{lemma:control_sup_order_2_H} yields
\[
\mathbf{E}\Big[\Big( \int_0^{T} \underset{t  \leq T}{\sup} \,\big\Vert M^{H}_t(\tilde{\Psi}(s,\cdot))\big\Vert ds\Big)^2\Big] \leq C_{\mu^0,\varphi}\Big(\int_0^{\infty} \Big\Vert \int_{\mathbf{R}^d}\tilde{\Psi}(u,y)^{\otimes 2}\mu_Y(dy)\Big\Vert_1^{1/2}du\Big)^2T.\]
We then get, using again Lemma~\ref{lemma:control_sup_order_2_H}, that
\[
\mathbf{E}\Big[\big(T^{-1}\underset{v \in [0,1]}{\sup} \big\Vert X^H_{Tv}(f)-\mathbf{E}[X^H_{Tv}(f)]\big\Vert \big)^2\Big]
\]
is less than
\[
T^{-2}\Big\Vert\int_{\mathbf{R}^d} f \otimes f(y)\mu_Y(dy) \Big\Vert_1\Big(1 + \Big(\int_0^{\infty} \Big\Vert \int_{\mathbf{R}^d} \tilde{\Psi}(s,y)^{\otimes 2} \mu_Y(dy)\Big\Vert_1^{1/2} ds\Big)^2\,\Big) C_{\mu^0,\varphi} T
\]
which goes to 0 as $T \to \infty$. Lemma~\ref{lemma:control_sup_order_2_0} yields the same result for $X^{CS}_{Tv}(f)-\mathbf{E}[X^{CS}_{Tv}(f)] = M^{CS}_{Tv}(f)$. The limit behaviour of $T^{-1}\mathbf{E}[X_{Tv}(f)]$ is provided by Lemma~\ref{lemma:exp_p} with $p=0$. The proof is complete.

\subsection{Proof of Theorem~\ref{theorem:order_2_moment}}

\label{sec:proof_of_theorem_order_2_moment}

\subsubsection*{Convergence results for $X^{CS}$}

We define, for $s,\,t,\,a,\,b \in \mathbf{R}$ with $s \leq t$ and $a \leq b$, and $f,g: \mathbf{R}^d \to \mathcal{M}_d(\mathbf{R})$  two measurable functions, the quantity
\begin{equation}\begin{split}
    \label{eq:X0barfg}
   &\bar{X}^{CS}_{s,t,a,b}(f,g) = \int_{0}^{\infty} \int_{\mathbf{R}^d} \int_{\mathbf{R}^d_+} f(y)\mathrm{diag}({\bf 1}_{\{u+l\in [s \vee 0, t \vee 0]\}})Q\mathrm{diag}(\mu^0(u/T))\\
&\times Q^{\top}\mathrm{diag}({\bf 1}_{\{u+l\in [a \vee 0, b \vee 0]\}})g^{\top}(y)\mu_Y(dy)\mu_L(dl) du.
\end{split}
\end{equation}
Define also
\begin{equation}
    \label{eq:Dbar}
\bar{D}(ds,dt) = D(ds,dt) + \delta_s(dt)\mathrm{diag}\big((\mu_{L^k}(dt))_{1\leq k \leq d}\big)
\end{equation}
with $D$ defined in \eqref{eq:D}.

\begin{lem} \label{lemma:control_D0} Let $f,g: \mathbf{R}^d \to \mathcal{M}_d(\mathbf{R})$ be two measurable functions such that $\int_{\mathbf{R}^d} f^{\otimes 2}(y)\mu_Y(dy) < \infty$ and $\int_{\mathbf{R}^d} g^{\otimes 2}(y)\mu_Y(dy) < \infty$. Define
\[\bar{Q}_{D,x}(ds,dt) = \bar{D}(ds,dt) \otimes \Big(Q  \mathrm{diag}\Big(\int_{x}^{1}\mu^0(r)dr\Big)Q^{\top}\Big),\;0\leq x \leq 1.
\]
If $T/\Delta \geq 3$, there exist a constant $C_{\mu^0}$ and a function $T \mapsto \xi_{\mu^0}(T)$ such that $\xi_{\mu^0}(T) \to 0$ as $T \to \infty$, and for all $0 \leq \epsilon_1 \leq \eta_1 \leq 1$, $0 \leq \epsilon_2 \leq \eta_2 \leq 1$, and all integers $1 \leq k_0 \leq T/\Delta$,
\[
\begin{split}
&\Big\Vert\int_{\mathbf{R}^2_+} \int_{\mathbf{R}^d}
\Big(\eta_1 \wedge (\eta_2 + \frac{s-t}{\Delta}) - \epsilon_1 \vee (\epsilon_2 + \frac{s-t}{\Delta})\Big)^+ f(y)\bar{Q}_{D,\frac{(k_0-1)\Delta}{T}}(ds,dt)g(y)^{\top}\mu_Y(dy) \\
 &- \frac{1}{T} \sum_{k=k_0}^{\lfloor T/\Delta\rfloor} \bar{X}^{CS}_{(k-1)\Delta + \epsilon_1 \Delta, (k-1)\Delta + \eta_1 \Delta,(k-1)\Delta + \epsilon_2 \Delta, (k-1)\Delta + \eta_2 \Delta}(f,g)\Big\Vert^2
\end{split}
\]
is less than
\[\left\Vert \int f\otimes f(y)\mu_Y(dy)  \right\Vert_1\left\Vert \int g\otimes g(y)\mu_Y(dy)  \right\Vert_1 \Big(\xi_{\mu^0}(T) + C_{\mu ^0}\big(\frac{\Delta}{T}\big)^2\Big).
\]
\end{lem}

\begin{proof} The quantity
\begin{equation} \label{eq:mean_Xbar}
\frac{1}{T} \sum_{k=k_0}^{\lfloor T/\Delta\rfloor} \bar{X}^{CS}_{(k-1)\Delta + \epsilon_1 \Delta, (k-1)\Delta + \eta_1 \Delta,(k-1)\Delta + \epsilon_2 \Delta, (k-1)\Delta + \eta_2 \Delta}
\end{equation}
is equal to
\begin{equation}\label{eq:mean_Xbar_part1}
    \begin{split}
T^{-1} &\sum_{i=k_0}^{\lfloor T/\Delta \rfloor} \int_{-(i-1)\Delta}^{\infty} \int_{\mathbf{R}^d} \int_{\mathbf{R}^2_+} f(y){\bf 1}_{\{u+s\in [\epsilon_1 \Delta, \eta_1\Delta]\}}\\
&\times \Big(\bar{D}(ds,dt) \otimes \big(Q \mathrm{diag}\big(\mu^0\big((u+(i-1)\Delta)/T\big)\big)Q^{\top}\big)\Big) {\bf 1}_{\{u+t\in [\epsilon_2 \Delta, \eta_2\Delta]\}} g(y)^{\top}\mu_Y(dy) du.
\end{split}
\end{equation}

A first estimate for \eqref{eq:mean_Xbar} is then given by
\begin{equation}
    \begin{split}\label{eq:mean_Xbar_part2}
T^{-1} \sum_{i=k_0}^{\lfloor T/\Delta \rfloor} &\int_{-\infty}^{\infty} \int_{\mathbf{R}^d} \int_{\mathbf{R}^2_+} f(y){\bf 1}_{\{u+s\in [\epsilon_1 \Delta, \eta_1\Delta]\}}\Big(\bar{D}(ds,dt) \otimes \big(Q \mathrm{diag}\big(\mu^0\big((i-1)\Delta/T\big)\big)Q^{\top}\big)\Big)\\
&\times {\bf 1}_{\{u+t\in [\epsilon_2 \Delta, \eta_2\Delta]\}} g(y)^{\top}\mu_Y(dy) du.
\end{split}
\end{equation}
Indeed, using Fubini's theorem, the difference between \eqref{eq:mean_Xbar_part2} and \eqref{eq:mean_Xbar_part1} is equal to the sum of
\begin{equation} \label{eq:mean_Xbar_part1_error}
    \begin{split}
T^{-1}  \int_{-\infty}^{\infty}&\sum_{i=k_0}^{\lfloor T/\Delta \rfloor}{\bf 1}_{\{u \geq -(i-1)\Delta\}} \int_{\mathbf{R}^d} \int_{\mathbf{R}^2_+} f(y){\bf 1}_{\{u+s\in [\epsilon_1 \Delta, \eta_1\Delta]\}}\\
&\times \Big(\bar{D}(ds,dt) \otimes \big(Q \mathrm{diag}\big(\mu^0\big((i-1)\Delta/T\big)-\mu^0\big((u+(i-1)\Delta)/T\big)\big)Q^{\top}\big)\Big) \\
&\times {\bf 1}_{\{u+t\in [\epsilon_2 \Delta, \eta_2\Delta]\}} g(y)^{\top}\mu_Y(dy) du
\end{split}
\end{equation}
and
\begin{equation}\label{eq:mean_Xbar_part1_error2}
\begin{split}
T^{-1}  &\int_{-\infty}^{\infty}\sum_{i=k_0}^{\lfloor T/\Delta \rfloor} {\bf 1}_{\{u < -(i-1)\Delta\}} \int_{\mathbf{R}^d} \int_{\mathbf{R}^2_+} f(y){\bf 1}_{\{u+s\in [\epsilon_1 \Delta, \eta_1\Delta]\}}\\
&\times \Big(\bar{D}(ds,dt) \otimes \big(Q \mathrm{diag}\big(\mu^0\big((i-1)\Delta/T\big)\big) Q^{\top}\big)\Big)\\
&\times {\bf 1}_{\{u+t\in [\epsilon_2 \Delta, \eta_2\Delta]\}} g(y)^{\top}\mu_Y(dy) du.
\end{split}
\end{equation}
Since $\mu^0$ is Lipschitz continuous on $[0,1]$, the Euclidean norm of \eqref{eq:mean_Xbar_part1_error} is bounded by
\[
\begin{split}
&\Big\Vert\int_{\mathbf{R}^d}f^{\otimes2}(y)\mu_Y(dy)\Big\Vert_1^{1/2}\Big\Vert\int_{\mathbf{R}^d}g^{\otimes2}(y)\mu_Y(dy)\Big\Vert_1^{1/2}\\
&\times\frac{C_{\mu^0}}{T\Delta}\sum_{k=1}^d \int_{-(\lfloor T/\Delta \rfloor-1)\Delta}^{\infty} \int_{\mathbf{R}_+} {\bf 1}_{\{u+s \in [\epsilon_1 \Delta, \eta_1 \Delta]\}} \mu_{L^k}(ds) du.
\end{split}
\]
Furthermore, using Fubini's theorem again,
\[
\begin{split}
 \frac{C_{\mu^0}}{\Delta T}\int_{-(\lfloor T/\Delta \rfloor -1)\Delta}^{\infty} \int_0^{\infty} {\bf 1}_{\{s+u\in [\epsilon_1\Delta, \eta_1 \Delta]\}}\mu_{L^k}(ds)du &\leq C_{\mu^0}T^{-1}  \int_0^{(\lfloor T/\Delta \rfloor -1)\Delta + \eta_1 \Delta} \mu_{L^k}(ds)\\
 &\leq  C_{\mu^0}T^{-1}\int_{0}^{2T}\mu_{L^k}(ds).
 \end{split}
\]
Since $\int_{0}^{\infty}\mu_{L^k}(ds)=1 < \infty$, Lemma~\ref{lemma:conv_int} yields $\xi^1_{\mu^0}(T) = C_{\mu^0}\sum_{k=1}^d T^{-1}\int_{0}^{2T}\mu_{L^k}(ds) \to 0$ as $T \to \infty$.
From the relationship
\[
\sum_{i=k_0}^{\lfloor T/\Delta \rfloor}{\bf 1}_{\{u < -(i-1)\Delta \}} \leq \Delta^{-1}(-u \wedge T) \text{ for } u \leq 0, \; \sum_{i=k_0}^{\lfloor T/\Delta \rfloor}{\bf 1}_{\{u < -(i-1)\Delta \}} = 0 \text{ otherwise,}
\]
the Euclidean norm of \eqref{eq:mean_Xbar_part1_error2} is bounded by
\[
\left\Vert \int f^{\otimes 2}(y)\mu_Y(dy)  \right\Vert_1^{1/2}\left\Vert \int g^{\otimes 2}(y)\mu_Y(dy)  \right\Vert_1^{1/2}
\frac{C_{\mu^0}}{T\Delta}\sum_{k=1}^d \int_{\mathbf{R}_+^2}(u \wedge T){\bf 1}_{\{s-u\in [\epsilon_1 \Delta, \eta_1\Delta]\}}du\,\mu_{L^k}(ds)
\]
with
\[
\begin{split}
&\frac{C_{\mu^0}}{T\Delta} \sum_{k=1}^d \int_{\mathbf{R}_+^2}(u \wedge T){\bf 1}_{\{s-u\in [\epsilon_1 \Delta, \eta_1\Delta]\}}du\,\mu_{L^k}(ds) \\
&\leq C_{\mu^0}\sum_{k=1}^d \frac{1}{T\Delta}\int_{\epsilon_1 \Delta}^{\eta_1 \Delta+T} \big((s-\epsilon_1\Delta)^2 - (s-\eta_1 \Delta)^2\big)\,\mu_{L^k}(ds) + C_{\mu^0}\int_T^{\infty}\mu_{L^k}(ds)\\
&\leq C_{\mu^0}\sum_{k=1}^d \Big(2T^{-1}\int_{0}^{2T} s\mu_{L^k}(ds) + \int_T^{\infty}\mu_{L^k}(ds)\Big) = \xi^2_{\mu^0}(T).
\end{split}
\]
Lemma~\ref{lemma:conv_int} yields $\xi^2_{\mu^0}(T) \to 0$ as $T \to \infty$.
Therefore, the Euclidean norm of the difference between \eqref{eq:mean_Xbar} and \eqref{eq:mean_Xbar_part1}, and then between \eqref{eq:mean_Xbar} and \eqref{eq:mean_Xbar_part2}, is bounded by
\[
\left\Vert \int f^{\otimes 2}(y)\mu_Y(dy)  \right\Vert_1^{1/2}\left\Vert \int g^{\otimes 2}(y)\mu_Y(dy)  \right\Vert_1^{1/2}\big(\xi^1_{\mu^0}(T) + \xi^2_{\mu^0}(T)\big).
\]

\medskip
Let us now prove that an estimate of the Riemann sum \eqref{eq:mean_Xbar_part2} is given by
\begin{equation}
    \label{eq:mean_Xbar_part3}
\Delta^{-1} \int_{-\infty}^{\infty} \int_{\mathbf{R}^d} \int_{\mathbf{R}^2_+} f(y){\bf 1}_{\{u+s\in [\epsilon_1 \Delta, \eta_1\Delta]\}}\bar{Q}_{D,\frac{(k_0-1)\Delta}{T}}(ds,dt){\bf 1}_{\{u+t \in [\epsilon_2 \Delta, \eta_2\Delta]\}}g(y)^{\top}\mu_Y(dy) du.
\end{equation}
The difference between \eqref{eq:mean_Xbar_part2} and \eqref{eq:mean_Xbar_part3} is equal to
\begin{equation}
\label{eq:mean_Xbar_part3_error}
\begin{split}
\Delta^{-1}   &\int_{- \infty}^{\infty}\int_{\mathbf{R}^d} \int_{\mathbf{R}^2_+} f(y){\bf 1}_{\{u+s\in [\epsilon_1 \Delta, \eta_1\Delta]\}} \Big(\bar{D}(ds,dt) \otimes\\
& \big(Q  \mathrm{diag}\Big( \sum_{i=k_0}^{\lfloor T/\Delta \rfloor}\int_{(i-1)\Delta/T}^{i\Delta/T}\big(\mu^0\big((i-1)\Delta/T\big)-\mu^0(r)\big)dr-\int_{\lfloor T/\Delta \rfloor \Delta /T}^1\mu^0(r)dr\Big) Q^{\top}\big)\Big)\\
&{\bf 1}_{\{u+t \in [\epsilon_2 \Delta, \eta_2\Delta]\}}g(y)^{\top}\mu_Y(dy) du.
\end{split}
\end{equation}
Since $\mu^0$ is Lipschitz continuous on $[0,1]$, the Euclidean norm of \eqref{eq:mean_Xbar_part3_error} is bounded by
\[
\frac{\Delta}{T}C_{\mu^0}\left\Vert \int f^{\otimes 2}(y)\mu_Y(dy)  \right\Vert_1^{1/2}\left\Vert \int g^{\otimes 2}(y)\mu_Y(dy)  \right\Vert_1^{1/2}.
\]

\medskip
Finally, using Fubini's theorem again and
\[
\Delta^{-1}\int_{-\infty}^{\infty}{\bf 1}_{\{u+s\in [\epsilon_1 \Delta, \eta_1\Delta]\}}{\bf 1}_{\{u+t \in [\epsilon_2 \Delta, \eta_2\Delta]\}}du = \Big(\eta_1 \wedge (\eta_2 + \frac{s-t}{\Delta}) - \epsilon_1 \vee (\epsilon_2 + \frac{s-t}{\Delta})\Big)^+,
\]
\eqref{eq:mean_Xbar_part3} is equal to
\[
\int_{\mathbf{R}^2_+} \int_{\mathbf{R}^d}
\Big(\eta_1 \wedge (\eta_2 + \frac{s-t}{\Delta}) - \epsilon_1 \vee (\epsilon_2 + \frac{s-t}{\Delta})\Big)^+ f(y)\bar{Q}_{D,\frac{(k_0-1)\Delta}{T}}(ds,dt)g(y)^{\top}\mu_Y(dy),
\]
and the proof is complete.
\end{proof}

\begin{lem} \label{lemma:control_sup_order_4_0}For any measurable function $f: \mathbf{R}^d \to \mathcal{M}_{d}(\mathbf{R})$ such that $\int_{\mathbf{R}^d} f^{\otimes 4}(y)\mu_Y(dy) < \infty$, there exists a constant $C_{\mu^0}$
such that for all $t,h \geq 0$,
\[
 \mathbf{E}\Big[\underset{t \leq s \leq t+h}{\sup} \Big\Vert M^{CS}_{s}(f) - M^{CS}_t(f)\Big\Vert^4\Big]\leq \Big\Vert \int_{\mathbf{R}^d} f^{\otimes 4}(y) \mu_Y(dy)\Big\Vert_1 C_{\mu^0} (h+h^2).
\]
\end{lem}

\begin{proof}Using the Cauchy-Schwarz inequality, then the H\"older inequality, we get
\[
\begin{split}
 \mathbf{E}\Big[&\underset{t \leq s \leq t+h}{\sup} \Big\Vert M^{CS}_s(f) - M^{CS}_t(f)\Big\Vert^4\Big] \leq  d\sum_{i=1}^d  \mathbf{E}\Big[\underset{t \leq s \leq t+h}{\sup} \Big| M^{CS,i}_s(f) - M^{CS,i}_t(f)\Big|^4\Big]\\
 &\leq C \sum_{i,k=1}^d \sum_{r=1}^p \mathbf{E}\Big[\underset{t \leq s \leq t+h}{\sup} \Big| \int_{0}^{\infty}\int_{\mathbf{R}^d} \int_{\mathbf{R}^d_+} f^{ik}(y){\bf 1}_{\{t\leq u+l^k\leq s\}} Q^{kr} M^{0,r}(du,dy,dl)\Big|^4\Big].
 \end{split}
 \]
From Proposition~\ref{prop:marginal},
\[
\int_0^{\infty}\int_{\mathbf{R}^d} \int_{\mathbf{R}^d_+} f^{ik}(y){\bf 1}_{\{ 0<u+l^k\leq s\}} Q^{kr} M^{0,r}(du,dy,dl)
\]
is a martingale in its own filtration, with quadratic variation equal to
\[
\int_0^{\infty}\int_{\mathbf{R}^d} \int_{\mathbf{R}^d_+} (f^{ik}(y))^2{\bf 1}_{\{0 < u+l^k\leq s\}} (Q^{kr})^2 N^{0,r}(du,dy,dl).
\]
Therefore, using the BDG inequality, we get
\[
\begin{split}
 \mathbf{E}\Big[\underset{t \leq s \leq t+h}{\sup} &\Big| \int_{0}^{\infty}\int_{\mathbf{R}^d} \int_{\mathbf{R}^d_+} f^{ik}(y){\bf 1}_{\{t\leq u+l^k\leq s\}} Q^{kr} M^{0,r}(du,dy,dl)\Big|^4\Big] \\
 &\leq C  \mathbf{E}\Big[\Big(\int_0^{\infty}\int_{\mathbf{R}^d} \int_{\mathbf{R}^d_+} (f^{ik}(y))^2{\bf 1}_{\{t \leq u+l^k\leq t+h\}} (Q^{kr})^2 N^{0,r}(du,dy,dl)\Big)^2\Big].
 \end{split}
 \]
 The last term is bounded by the sum of
 \begin{equation} \label{eq:sup4_term1}
      C  \mathbf{E}\Big[\Big(\int_0^{\infty}\int_{\mathbf{R}^d} \int_{\mathbf{R}^d_+} (f^{ik}(y))^2{\bf 1}_{\{t \leq u+l^k\leq t+h\}} (Q^{kr})^2 M^{0,r}(du,dy,dl)\Big)^2\Big]
 \end{equation}
 and
 \begin{equation} \label{eq:sup4_term2}
C  \mathbf{E}\Big[\int_0^{\infty}\int_{\mathbf{R}^d} \int_{\mathbf{R}^d_+} (f^{ik}(y))^2{\bf 1}_{\{t \leq u+l^k\leq t+h\}} (Q^{kr})^2 \mu^{0,r}(u)du\mu_Y(dy)\mu_L(dl)\Big]^2.
\end{equation}
\eqref{eq:sup4_term1} is less than
\[
C \int_{\mathbf{R}^d}(f^{ik}(y))^4\mu_Y(dy) \|\mu^{0,r}\|_{\infty} h
\]
and \eqref{eq:sup4_term2} is less than
\[
\Big(C \int_{\mathbf{R}^d}(f^{ik}(y))^2\mu_Y(dy) \|\mu^{0,r}\|_{\infty} h\Big)^2 \leq C \int_{\mathbf{R}^d}(f^{ik}(y))^4\mu_Y(dy) \|\mu^{0,r}\|_{\infty}^2 h^2,
\]
see the proof of Lemma~\ref{lemma:control_sup_order_2_0}.
\end{proof}

We set $X^{CS}_s(f) = 0$ and $M^{CS}_s(f) = 0$ for $s \leq 0$, for any measurable function $f$.

\begin{lem}\label{lemma:control_M0_squared}
Let $a_1$, $a_2$, $a'_1$, $a'_2$ be four real numbers such that $0 < a_2-a_1 \leq \Delta$ and $0 < a'_2 - a'_1 \leq \Delta$. Let $f,g: \mathbf{R}^d \to \mathcal{M}_d(\mathbf{R})$ be two measurable functions such that $\int_{\mathbf{R}^d} f^{\otimes 4}(y)\mu_Y(dy) < \infty$ and $\int_{\mathbf{R}^d} g^{\otimes 4}(y)\mu_Y(dy) < \infty$, and consider $\bar{X}^{CS}_{f,g}$ defined in~\eqref{eq:X0barfg}. There exists a constant $C_{\mu^0}$
such that
\begin{equation}
\begin{split}
\mathbf{E}\Big[\Big\Vert &T^{-1} \sum_{i=1}^{\lfloor T/\Delta \rfloor} \big(M^{CS}_{(i-1)\Delta + a_2}(f) - M^{CS}_{(i-1)\Delta + a_1}(f)\big) \big(M^{CS}_{(i-1)\Delta + a'_2}(g) - M^{CS}_{(i-1)\Delta + a'_1}(g)\big)^{\top} \\
&- T^{-1} \sum_{i=1}^{ \lfloor T/\Delta \rfloor}\bar{X}^{CS}_{(i-1)\Delta + a_1,(i-1)\Delta + a_2,(i-1)\Delta + a'_1,(i-1)\Delta + a'_2}(f,g)  \Big\Vert^2\Big]
\end{split}
\end{equation}
is bounded by
\[
\begin{split}
C_{\mu^0}\frac{1}{T\Delta}\Big\Vert\int_{\mathbf{R}^d} f^{\otimes 4}(y) \mu_Y(dy)\Big\Vert_1^{\frac{1}{2}}\Big\Vert\int_{\mathbf{R}^d} g^{\otimes 4}(y) \mu_Y(dy)\Big\Vert_1^{\frac{1}{2}} &\big((a_2-a_1) + (a_2-a_1)^2\big)^{1/2}\\
&\times\big((a'_2-a'_1) + (a'_2-a'_1)^2\big)^{1/2}.
\end{split}
\]
\end{lem}

\begin{proof}
Let us start with the quantity
\begin{equation}
\label{eq:M0_squared_error_common}
    \begin{split}
&T^{-2} \sum_{i=1}^{\lfloor T/\Delta \rfloor} \mathbf{E}\Big[\Big\Vert \big(M^{CS}_{(i-1)\Delta + a_2}(f) - M^{CS}_{(i-1)\Delta + a_1}(f)\big) \big(M^{CS}_{(i-1)\Delta + a'_2}(g) - M^{CS}_{(i-1)\Delta + a'_1}(g)\big)^{\top} \\
&- \bar{X}^{CS}_{(i-1)\Delta + a_1,(i-1)\Delta + a_2,(i-1)\Delta + a'_1,(i-1)\Delta + a'_2}(f,g)  \Big\Vert^2\Big].
\end{split}
\end{equation}
Since
\[
\mathbf{E}\Big[\big(M^{CS}_{t}(f) - M^{CS}_{s}(f)\big) \big(M^{CS}_{b}(g) - M^{CS}_a(g)\big)^{\top}\Big] =  \bar{X}^{CS}_{s,t,a,b}(f,g)
\]
for any $s \leq t$, $a \leq b$, $s$, $t$, $a$, $b \in \mathbf{R}$, \eqref{eq:M0_squared_error_common} is less than
\[
\begin{split}
&2T^{-2} \sum_{i=1}^{\lfloor T/\Delta \rfloor} \mathbf{E}\Big[\Big\Vert \big(M^{CS}_{(i-1)\Delta + a_2}(f) - M^{CS}_{(i-1)\Delta + a_1}(f)\big) \big(M^{CS}_{(i-1)\Delta + a'_2}(g) - M^{CS}_{(i-1)\Delta + a'_1}(g)\big)^{\top}\Big\Vert^2\Big] \\
&+2T^{-2} \sum_{i=1}^{\lfloor T/\Delta \rfloor}\Big\Vert\bar{X}^{CS}_{(i-1)\Delta + a_1,(i-1)\Delta + a_2,(i-1)\Delta + a'_1,(i-1)\Delta + a'_2}(f,g)  \Big\Vert^2 \\
&\leq 4T^{-2} \sum_{i=1}^{\lfloor T/\Delta \rfloor} \mathbf{E}\Big[\Big\Vert \big(M^{CS}_{(i-1)\Delta + a_2}(f) - M^{CS}_{(i-1)\Delta + a_1}(f)\big) \big(M^{CS}_{(i-1)\Delta + a'_2}(g) - M^{CS}_{(i-1)\Delta + a'_1}(g)\big)^{\top}\Big\Vert^2\Big].
\end{split}
\]
Therefore, using the Cauchy-Schwarz inequality, \eqref{eq:M0_squared_error_common} is less than
\[
\begin{split}
4T^{-2} \sum_{i=1}^{\lfloor T/\Delta \rfloor} &\mathbf{E}\Big[\Big\Vert M^{CS}_{(i-1)\Delta + a_2}(f) - M^{CS}_{(i-1)\Delta + a_1}(f)\Big\Vert^4\Big]^{1/2} \\
&\times\mathbf{E}\Big[\Big\Vert M^{CS}_{(i-1)\Delta + a'_2}(g) - M^{CS}_{(i-1)\Delta + a'_1}(g)\Big\Vert^4\Big]^{1/2},
\end{split}
\]
and, using Lemma~\ref{lemma:control_sup_order_4_0}, than
\[
\begin{split}
\frac{1}{T\Delta}C_{\mu^0} \Big\Vert\int_{\mathbf{R}^d} f^{\otimes 4}(y) \mu_Y(dy)\Big\Vert_1^{\frac{1}{2}}\Big\Vert\int_{\mathbf{R}^d} g^{\otimes 4}(y) \mu_Y(dy)\Big\Vert_1^{\frac{1}{2}} &\big((a_2-a_1) + (a_2-a_1)^2\big)^{1/2}\\
&\times \big((a'_2-a'_1) + (a'_2-a'_1)^2\big)^{1/2}.
\end{split}
\]
It remains to bound the term
\begin{equation} \label{eq:cross_terms}
\begin{split}
T^{-2}&\sum_{k,l=1}^d\sum_{\substack{i,j=1 \\ i \neq j}}^{\lfloor T/\Delta \rfloor} \mathbf{E}\Big[\Big(\Delta_{a_1(i)}^{a_2(i)}M^{CS,k}(f)\Delta_{a'_1(i)}^{a'_2(i)}M^{CS,l}(g)-\mathbf{E}\big[\Delta_{a_1(i)}^{a_2(i)}M^{CS,k}(f) \Delta_{a'_1(i)}^{a'_2(i)}M^{CS,l}(g) \big]\Big) \\
&\times \Big(\Delta_{a_1(j)}^{a_2(j)}M^{CS,k}(f)\Delta_{a'_1(j)}^{a'_2(j)}M^{CS,l}(g)-\mathbf{E}\big[\Delta_{a_1(j)}^{a_2(j)}M^{CS,k}(f) \Delta_{a'_1(j)}^{a'_2(j)}M^{CS,l}(g) \big]\Big)  \Big]
\end{split}
\end{equation}
since \[\bar{X}^{CS}_{a_1(i),a_2(i),a'_1(i),a'_2(i)}(f,g) = \mathbf{E}\Big[\Delta_{a_1(i)}^{a_2(i)}M^{CS}(f) \big(\Delta_{a'_1(i)}^{a'_2(i)}M^{CS}(g)\big)^{\top}\Big],
\]
where we used the notation
\[
\Delta_{a}^{b}M^{CS}(f) = M^{CS}_{b}(f) - M^{CS}_{a}(f)
\]
and
\[
a_k(i) = (i-1)\Delta + a_k,\;a'_k(i) = (i-1)\Delta + a'_k,\;k=1,2.
\]
The term \eqref{eq:cross_terms} involves terms of the form
\begin{equation}
    \label{eq:moment4}
\begin{split}
&\mathbf{E}\Big[\Big(\int f^{km_1i}dM^{0,p_1}\int g^{ln_1i}dM^{0,q_1} - \mathbf{E}\big[\int f^{km_1i}dM^{0,p_1}\int g^{ln_1i}dM^{0,q_1}\big]\Big) \\
&\times \Big(\int f'^{k m_2 j}dM^{0,p_2}\int g'^{ln_2j}dM^{0,q_2} - \mathbf{E}\big[\int f'^{k m_2 j}dM^{0,p_2}\int g'^{ln_2j}dM^{0,q_2}\big]\Big)\Big]
\end{split}
\end{equation}
for $m_1,m_2,n_1,n_2 \in\{1,\ldots,d\}$, $p_1,p_2,q_1,q_2 \in\{1,\ldots,p\}$,
where
\[
f^{kmi}(u,y,l) = f^{km}(y){\bf 1}_{\{u + l^m \in [a_1(i), a_2(i)]\}},\quad f'^{kmi}(u,y,l) = f^{km}(y){\bf 1}_{\{u + l^m \in [a'_1(i), a'_2(i)]\}},
\]
\[
g^{kmi}(u,y,l) = g^{km}(y){\bf 1}_{\{u + l^m \in [a_1(i), a_2(i)]\}}, \quad g'^{kmi}(u,y,l) = g^{km}(y){\bf 1}_{\{u + l^m \in [a'_1(i), a'_2(i)]\}}.
\]

Since $N^0$ is a Poisson random measure, its $n$\textsuperscript{th} factorial moment measure is given by $(\nu^0)^{\otimes n}$, which yields that \eqref{eq:moment4} is equal to
\[
\begin{split}
&\int f^{km_1i} f'^{km_2j}d\nu^{0,p_1}\int g^{ln_1i} g'^{ln_2j}d\nu^{0,q_1}{\bf 1}_{\{p_1=p_2,q_1=q_2\}}\\
&+ \int f^{km_1i} g'^{ln_2j}d\nu^{0,p_1}\int f'^{km_2i} g^{ln_1j}d\nu^{0,p_2}{\bf 1}_{\{p_1=q_2,p_2=q_1\}}\\
&+ \int f^{km_1i} f'^{km_2j}g^{ln_1i} g'^{ln_2j}d\nu^{0,p_1}{\bf 1}_{\{p_1=p_2=q_1=q_2\}}
\end{split}
\]
where $\nu^{0,i}(du,dy,ds) = \nu^0(du,\{i\},dy,ds)$ for $i \in \{1,\ldots,p\}$. Since
\[
\begin{split}
\int_0^{\infty} \int_{\mathbf{R}^d_+}  {\bf 1}_{\{u + l^{m_1} \in [a_1(i), a_2(i)]\}} {\bf 1}_{\{u + l^{m_2} \in [a'_1(j), a'_2(j)]\}}\mu_L(dl)du & \leq (a_2-a_1) \wedge (a'_2-a'_1)\\
&\leq  (a_2-a_1)^{1/2}(a'_2-a'_1)^{1/2},
\end{split}
\]
and
\[
\begin{split}
&\int_0^{\infty} \int_{\mathbf{R}^d_+} {\bf 1}_{\{u + l^{m_1},u+l^{n_1} \in [a_1(i), a_2(i)]\}}{\bf 1}_{\{u + l^{m_2},u+l^{n_2} \in [a'_1(j), a'_2(j)]\}}\mu_L(dl)du \\
&\leq \int_0^{\infty} \int_{\mathbf{R}^d_+} {\bf 1}_{\{u + l^{m_1} \in [a_1(i), a_2(i)]\}}{\bf 1}_{\{u + l^{m_2} \in [a'_1(j), a'_2(j)]\}}\mu_L(dl)du
\end{split}
\]
for any $m_1,m_2,n_1,n_2 \in \{1,\ldots,d\}$, it is enough, to conclude the proof, to show that
\begin{equation} \label{eq:control_inter}
    \begin{split}
T^{-2}\sum_{\substack{i,j=1 \\ i \neq j}}^{\lfloor T/\Delta \rfloor} \int_0^{\infty} \int_{\mathbf{R}^d_+} {\bf 1}_{\{u + l^{m_1} \in [a_1(i), a_2(i)]\}}&{\bf 1}_{\{u + l^{m_2} \in [a'_1(j), a'_2(j)]\}}\mu_L(dl)du \\
&\leq \frac{1}{T\Delta}(a_2-a_1)^{1/2}(a'_2-a'_1)^{1/2}
\end{split}
\end{equation}
and to use the Cauchy-Schwarz inequality to handle the product terms that depend on $f^{km}(y)$ and $g^{km}(y)$.

\medskip
For the terms where $i > j$, since $a_2-a_1 \leq \Delta$,
\[
\begin{split}
&\int_0^{\infty} \int_{\mathbf{R}^d_+} {\bf 1}_{\{u + l^{m_1} \in [a_1(i), a_2(i)]\}}{\bf 1}_{\{u + l^{m_2} \in [a'_1(j), a'_2(j)]\}} \mu_L(dl)du \\
&=\int_0^{\infty} \int_{\mathbf{R}^d_+} {\bf 1}_{\{u + l^{m_1} \in [a_1(i-j+1), a_2(i-j+1)]\}}{\bf 1}_{\{u + l^{m_2} \in [a'_1, a'_2]\}} \mu_L(dl)du \\
&\leq \int_0^{\infty} \int_{\mathbf{R}^d_+} {\bf 1}_{\{u + l^{m_1} \in [a_1(i-j+1), a_1(i-j+1) + \Delta]\}}{\bf 1}_{\{u + l^{m_2} \in [a'_1, a'_2]\}} \mu_L(dl)du \\
&= \int_0^{\infty} \int_{\mathbf{R}^d_+} {\bf 1}_{\{u + l^{m_1} \in [a_1(i-j+1), a_1(i-j+2)]\}}{\bf 1}_{\{u + l^{m_2} \in [a'_1, a'_2]\}} \mu_L(dl)du.
\end{split}
\]
Hence,
\[
\begin{split}
&T^{-2}\sum_{\substack{i,j=1 \\ i>j}}^{\lfloor T/\Delta \rfloor} \int_0^{\infty} \int_{\mathbf{R}^d_+} {\bf 1}_{\{u + l^{m_1} \in [a_1(i), a_2(i)]\}}{\bf 1}_{\{u + l^{m_2} \in [a'_1(j), a'_2(j)]\}}\mu_L(dl)du \\
&\leq \frac{1}{T\Delta}\int_0^{\infty} \int_{\mathbf{R}^d_+} {\bf 1}_{\{u + l^{m_1} \in [a_1(1), a_1(\lfloor T/\Delta \rfloor+1)]\}}{\bf 1}_{\{u + l^{m_2} \in [a'_1, a'_2]\}}\mu_L(dl)du \\
&\leq \frac{1}{T\Delta}\int_0^{\infty} \int_{\mathbf{R}^d_+} {\bf 1}_{\{u + l^{m_2} \in [a'_1, a'_2]\}}\mu_L(dl)du  \leq \frac{(a'_2-a'_1)}{T\Delta}.
\end{split}
\]
We also get, for the terms where $j > i$,
\[
\begin{split}
&T^{-2}\sum_{\substack{i,j=1 \\ j>i}}^{\lfloor T/\Delta \rfloor} \int_0^{\infty} \int_{\mathbf{R}^d_+} {\bf 1}_{\{u + l^{m_1} \in [a_1(i), a_2(i)]\}}{\bf 1}_{\{u + l^{m_2} \in [a'_1(j), a'_2(j)]\}}\mu_L(dl)du\leq \frac{(a_2-a_1)}{T\Delta}.
\end{split}
\]
Hence, \eqref{eq:control_inter} is satisfied, and the proof is complete.

\end{proof}

\begin{lem} \label{lemma:VXXS_convergence}
Let $f,g: \mathbf{R}^d \to \mathcal{M}_d(\mathbf{R})$ be two measurable functions such that $\int_{\mathbf{R}^d} f^{\otimes 4}(y)\mu_Y(dy) < \infty$ and $\int_{\mathbf{R}^d} g^{\otimes 4}(y)\mu_Y(dy) < \infty$, and
\[
\bar{Q}_D(ds,dt) = \bar{D}(ds,dt) \otimes \Big(Q \mathrm{diag}\Big(\int_0^1 \mu^0(r)dr\Big)Q^{\top}\Big)
\]
with $\bar{D}(ds,dt)$ defined in \eqref{eq:Dbar}. For all $s$, $t \geq 0$,
\[
\begin{split}
V_{\Delta_T, T}\big(X^{CS}_{\cdot-s}(f), &X_{\cdot-t+\tau_T}^{CS}(g)\big)\\
&-\int_{\mathbf{R}^2_+}\int_{\mathbf{R}^d}\Big(1 - \frac{|t-s-\tau_T + u-v|}{\Delta_T}\Big)^{+}f(y) \bar{Q}_D(du,dv)g(y)^{\top}\mu_Y(dy)
\end{split}
\]
converges to 0 as $T \to \infty$ in  $L^2(\mathbf{P})$,
and
\[
\mathbf{E}\Big[\Big\Vert V_{\Delta_T, T}\big(X_{\cdot-s}^{CS}(f), X_{\cdot-t+\tau_T}^{CS}(g)\big)\Big\Vert^2\Big] \leq C_{\mu^0} \Big\Vert\int_{\mathbf{R}^d} f^{\otimes 4}(y) \mu_Y(dy)\Big\Vert_1^{\frac{1}{2}}\Big\Vert\int_{\mathbf{R}^d} g^{\otimes 4}(y) \mu_Y(dy)\Big\Vert_1^{\frac{1}{2}}.
\]
\end{lem}

\begin{proof}
The result follows directly from Lemma~\ref{lemma:control_D0} and Lemma~\ref{lemma:control_M0_squared}.
\end{proof}

\subsubsection*{Convergence results for $X^H$}
We define, for two measurable functions $f,g: \mathbf{R}^d \to \mathcal{M}_d(\mathbf{R})$,
the process with values in $\mathcal{M}_d(\mathbf{R})$
\begin{equation}  \label{eq:XHfg}
X^H_t(f,g) = \int_0^t \int_{\mathbf{R}^d} f(y) \mathrm{diag}\big(N^H(ds,dy)\big) g(y)^{\top},\;t\geq 0.
\end{equation}
Also, for two real numbers $0 \leq \epsilon \leq \eta \leq 1$, an integer $1 \leq k_0 \leq \lfloor  T/\Delta \rfloor$, and a process $(X_t)_{t \geq 0}$, we define
\[
\mathcal{D}_{k_0, \epsilon, \eta}(X)_{T,\Delta} = \frac{1}{T} \sum_{k=k_0}^{\lfloor T/\Delta\rfloor} \left(X_{(k-1)\Delta + \eta \Delta} - X_{(k-1)\Delta + \epsilon \Delta}\right).
\]

\begin{lem} \label{lemma:control_DH_init}
Let $f:\mathbf{R}^d \to \mathcal{M}_d(\mathbf{R})$ be a measurable function such that $\int_{\mathbf{R}^d} f^{\otimes 2}(y)\mu_Y(dy) < \infty$. If $T/\Delta \geq 3$, there exist a constant $C_{\mu^0,\varphi}$ and a function $T \mapsto \xi_{\mu^0,\varphi}(T)$ such that $\xi_{\mu^0,\varphi}(T) \to 0$ as $T \to \infty$, and such that for all $0 \leq \epsilon \leq \eta \leq 1$ and all integers $1 \leq k_0 \leq \lfloor  T/\Delta \rfloor$,
\[
\begin{split}
\mathbf{E}\Big[\Big \Vert(\eta-\epsilon) \int_{\mathbf{R}^d}
 f(y)\mu_Y(dy)\int_0^{\infty} \Psi(s)ds\,Q\int_{(k_0-1) \Delta/T}^{1}\mu^0(r)dr-
 \mathcal{D}_{k_0, \epsilon, \eta}(X^H(f))_{T,\Delta}
 \Big\Vert^2\Big]
\end{split}
\]
is less than
\[\left\Vert \int f\otimes f(y)\mu_Y(dy)  \right\Vert_1 \big(\xi_{\mu^0,\varphi}(T) + C_{\mu^0,\varphi}\big(\frac{\Delta}{T}\big)^2\big).
\]
\end{lem}

\begin{proof}
The proof is similar to that of \cite[Lemma 8]{bacry2013}. Let us start by bounding the $L^2(\mathbf{P})$ norm of $\mathcal{D}_{k_0, \epsilon, \eta}(X^H(f)-\mathbf{E}[X^H(f)])_{T,\Delta}$, which is equal to, using~Lemma~\ref{lemma:sol_convol},
\[
\begin{split}
&\mathcal{D}_{k_0, \epsilon, \eta}(M^H(f))_{T,\Delta} + \int_{\mathbf{R}^d}f(y)\mu_Y(dy) \int_{0}^{\infty} \mathcal{D}_{k_0, \epsilon, \eta}(M^H_{\cdot-s}(\tilde{\Psi}(s,\cdot)))_{T,\Delta}ds\\
&+ \int_{\mathbf{R}^d}f(y)\mu_Y(dy) \int_{0}^{\infty} \mathcal{D}_{k_0, \epsilon, \eta}(M^{CS}_{\cdot-s}(\tilde{\Psi}(s,\cdot)))_{T,\Delta}ds.
\end{split}
\]
The sequence $(S_n)_{n \geq 1}$ with
\[
S_n = \sum_{k=1}^n M^H_{(k-1)\Delta + \eta\Delta-s}(f)-M^H_{(k-1)\Delta + \epsilon\Delta-s}(f)
\]
is a discrete martingale, and \[\mathcal{D}_{k_0, \epsilon, \eta}(M^H_{\cdot-s}(f))_{T,\Delta} = T^{-1}(S_{\lfloor T/\Delta \rfloor} - S_{k_0-1}).\]
Hence,
\[
\mathbf{E}[\big\Vert\mathcal{D}_{k_0, \epsilon, \eta}(M^H_{\cdot-s}(f))_{T,\Delta}\big \Vert^2] = T^{-2}\sum_{k=k_0}^{\lfloor T/\Delta \rfloor} \mathbf{E}\Big[\Big\Vert M^H_{(k-1)\Delta + \eta\Delta-s}(f)-M^H_{(k-1)\Delta + \epsilon\Delta-s}(f)\Big\Vert^2\Big].
\]
By Lemma~\ref{lemma:control_sup_order_2_H}, we get
\[
\mathbf{E}\big[\big\Vert\mathcal{D}_{k_0, \epsilon, \eta}(M^H_{\cdot-s}(f))_{T,\Delta}\big \Vert^2\big] \leq C_{\mu^0,\varphi}\Big\Vert \int_{\mathbf{R}^d} f^{\otimes 2}(y)\mu_Y(dy)\Big\Vert_1 T^{-1}.
\]
In particular,
\[
\mathbf{E}\big[\big\Vert\mathcal{D}_{k_0, \epsilon, \eta}(M^H(f))_{T,\Delta}\big \Vert^2\big] \leq C_{\mu^0,\varphi}\Big\Vert \int_{\mathbf{R}^d} f^{\otimes 2}(y)\mu_Y(dy)\Big\Vert_1 T^{-1}.
\]
This inequality being true for any measurable function $f$, we also get, using the Cauchy-Schwarz inequality,
\[
\begin{split}
&\mathbf{E}\Big[\Big\Vert\int_0^{\infty}\mathcal{D}_{k_0, \epsilon, \eta}(M^H_{\cdot-s}(\tilde{\Psi}(s,\cdot)))_{T,\Delta}ds\Big\Vert^2\Big] \\
&= \int_{\mathbf{R_+^2}}\mathbf{E}\Big[\sum_{i,j=1}^d\mathcal{D}^{ij}_{k_0, \epsilon, \eta}(M^H_{\cdot-s}(\tilde{\Psi}(s,\cdot)))_{T,\Delta}\mathcal{D}^{ij}_{k_0, \epsilon, \eta}(M^H_{\cdot-u}(\tilde{\Psi}(u,\cdot)))_{T,\Delta}\Big]du\,ds\\
& \leq C_{\mu^0,\varphi}\Big(\int_{\mathbf{R}_+}\Big\Vert \int_{\mathbf{R}^d} \tilde{\Psi}^{\otimes 2}(s,y)\mu_Y(dy)\Big\Vert_1^{1/2}ds\Big)^2 T^{-1}
\end{split}
\]
where $\int_{\mathbf{R}_+}\Big\Vert \int_{\mathbf{R}^d} \tilde{\Psi}^{\otimes 2}(s,y)\mu_Y(dy)\Big\Vert_1^{1/2}ds < \infty$ under Assumption~\ref{ass:moments} with $q=2$, from the definition of $\tilde{\Psi}$ in \eqref{eq:def_tildepsi}.
Exactly in the same way, using Lemma~\ref{lemma:control_sup_order_2_0} instead of Lemma~\ref{lemma:control_sup_order_2_H}, we prove that
\[
\begin{split}
&\mathbf{E}\Big[\Big\Vert\int_0^{\infty}\mathcal{D}_{k_0, \epsilon, \eta}(M_{\cdot-s}^{CS}(\tilde{\Psi}(s,\cdot)))_{T,\Delta}ds\Big \Vert^2\Big] \leq C_{\mu^0,\varphi}\Big(\int_{\mathbf{R}_+}\Big\Vert \int_{\mathbf{R}^d} \tilde{\Psi}^{\otimes 2}(s,y)\mu_Y(dy)\Big\Vert_1^{1/2}ds\Big)^2 T^{-1}.
\end{split}
\]
Hence,
\[
\begin{split}
&\mathbf{E}\Big[\Big\Vert\mathcal{D}_{k_0, \epsilon, \eta}(X^H(f)-\mathbf{E}[X^H(f)])_{T,\Delta}\Big \Vert^2\Big] \leq C_{\mu^0,\varphi}\Big\Vert \int_{\mathbf{R}^d} f^{\otimes 2}(y)\mu_Y(dy)\Big\Vert_1 T^{-1}.
\end{split}
\]

\medskip
It remains to prove that
\[
\begin{split}
\Big \Vert(\eta-\epsilon)\int_{\mathbf{R}^d}
 f(y)\mu_Y(dy) \int_0^{\infty} \Psi(s)dsQ\int_{(k_0-1) \Delta/T}^{1}\mu^0(r)dr-
 \mathcal{D}_{k_0, \epsilon, \eta}(\mathbf{E}[X^H(f)])_{T,\Delta}
 \Big\Vert^2
\end{split}
\]
is less than
\[\left\Vert \int f\otimes f(y)\mu_Y(dy)  \right\Vert_1 \Big(\tilde{\xi}_{\mu^0,\varphi}(T) + C_{\mu^0}\big(\frac{\Delta}{T}\big)^2\Big)
\]
where $\tilde{\xi}_{\mu^0,\varphi}(T) \to 0$ as $T \to \infty$. Consider the notation $A_k(\Delta) = ((k-1)\Delta + \epsilon\Delta,(k-1)\Delta + \eta\Delta]$. Using Lemma~\ref{lemma:sol_convol} again,
\[
(\eta-\epsilon)\bar{f}\int_0^{\infty} \Psi(s)dsQ\int_{(k_0-1) \Delta/T}^{1}\mu^0(r)dr- \mathcal{D}_{k_0, \epsilon, \eta}(\mathbf{E}[X^H(f)])_{T,\Delta}\]
is equal to the sum of
\begin{equation}    \label{eq:part1_DHexp}
\begin{split}
&(\eta-\epsilon)\bar{f} \int_0^{\infty}  \Psi(s)Q\int_{(k_0-1)\Delta/T}^1 \mu^0(r)drds   \\
&-T^{-1}\bar{f}\sum_{k=k_0}^{\lfloor T/\Delta \rfloor} \int_0^{\infty}  \Psi(s)\int_{A_k(\Delta)}Q\mu^0(r/T)drds,
\end{split}
\end{equation}
\begin{equation}    \label{eq:part1_DHexpbis}
\begin{split}
&T^{-1}\bar{f}\sum_{k=k_0}^{\lfloor T/\Delta \rfloor} \int_0^{\infty}  \Psi(s)\int_{A_k(\Delta)}Q\mu^0(r/T)drds\\
&-T^{-1}\bar{f}\sum_{k=k_0}^{\lfloor T/\Delta \rfloor} \int_0^{\infty}  \Psi(s) \int_0^T \int_{\mathbf{R}^d_+} \mathrm{diag}\big({\bf 1}_{\{r+l \in A_{k}(\Delta)\}} \big)Q\mu^0(r/T)\mu_L(dl)drds,
\end{split}
\end{equation}
\begin{equation}
    \label{eq:part2_DHexp}
    \begin{split}
&T^{-1}\bar{f}\sum_{k=k_0}^{\lfloor T/\Delta \rfloor} \int_0^{\infty}  \Psi(s)\int_0^{\infty}\int_{\mathbf{R}^d_+} \mathrm{diag}\big({\bf 1}_{\{r+l \in A_k(\Delta)\}} \big)Q\mu^0(r/T)\mu_L(dl)drds\\
&-T^{-1}\bar{f}\sum_{k=k_0}^{\lfloor T/\Delta \rfloor} \int_0^{(k-1)\Delta + \epsilon\Delta}  \Psi(s)\int_0^{\infty}\int_{\mathbf{R}^d_+} \mathrm{diag}\big({\bf 1}_{\{r+l+s \in A_k(\Delta)\}} \big)Q\mu^0(r/T)\mu_L(dl)drds,
\end{split}
\end{equation}
and
\begin{equation}
    \label{eq:part4_DHexp}
-T^{-1}\bar{f}\sum_{k=k_0}^{\lfloor T/\Delta \rfloor}  \int_{A_k(\Delta)} \Psi(s)
\int_0^{\infty}\int_{\mathbf{R}^d_+} \mathrm{diag}\big({\bf 1}_{\{r+l \in [0, (k-1)\Delta + \eta \Delta-s]\}} \big)Q\mu^0(r/T)\mu_L(dl)drds.
\end{equation}
Since the $A_k(\Delta)$ are disjoint, for any $l \in\mathbf{R}_+$,
\[
\begin{split}
&\int_0^T\Big|\sum_{k=k_0}^{\lfloor T/\Delta \rfloor}{\bf 1}_{\{r \in A_k(\Delta)\}}-\sum_{k=k_0}^{\lfloor T/\Delta \rfloor}{\bf 1}_{\{r+l \in A_k(\Delta)\}}\Big|dr \\
&= \int_0^T \big|{\bf 1}_{\{r \in \bigcup_{k=k_0}^{\lfloor T/\Delta \rfloor}A_k(\Delta)\}}-{\bf 1}_{\{r+l \in \bigcup_{k=k_0}^{\lfloor T/\Delta\rfloor }A_k(\Delta)\}}\big|dr \leq l \wedge T.
\end{split}
\]
Hence, the Euclidean norm of \eqref{eq:part1_DHexpbis} is bounded by $
\Big\Vert \int_{\mathbf{R}^d} f(y)\mu_Y(dy) \Big\Vert \xi^1_{\mu^0, \varphi}(T)$ where
\[\xi^1_{\mu^0, \varphi}(T) =C\Big\Vert\int_0^{\infty} \Psi(s)ds \Big\Vert \sum_{i=1}^p \Vert \mu^{0,i}\Vert_{\infty} \sum_{k=1}^dT^{-1}\int_0^ {\infty} (l\wedge T)\mu_{L^k}(dl)\]
goes to 0 as $T \to \infty$ by Lemma~\ref{lemma:conv_int}.

\medskip
\eqref{eq:part2_DHexp} is equal to
\[
\begin{split}
&T^{-1}\bar{f} \int_0^{\infty}  \Psi(s)\sum_{k=k_0}^{\lfloor T/\Delta \rfloor}{\bf 1}_{\{s \leq (k-1)\Delta+\epsilon \Delta\}}\\
&\hspace{2cm}\times\int_{0}^{\infty} \int_{\mathbf{R}^d_+}\mathrm{diag}\big({\bf 1}_{\{r+l \in A_k(\Delta)\}} \big)Q(\mu^0(r/T)-\mu^0(r/T-s/T))\mu_L(dl)\,dr\,ds \\
&+ T^{-1}\bar{f} \int_0^{\infty}  \Psi(s)\sum_{k=k_0}^{\lfloor T/\Delta \rfloor}{\bf 1}_{\{s > (k-1)\Delta+\epsilon \Delta\}}\int_{0}^{\infty} \int_{\mathbf{R}^d_+}\mathrm{diag}\big({\bf 1}_{\{r+l \in A_k(\Delta)\}} \big)Q\mu^0(r/T)\mu_L(dl)\,dr\,ds.
\end{split}
\]
Since $\mu^0$ is Lipschitz continuous, the Euclidean norm of \eqref{eq:part2_DHexp} is bounded by
\[
\begin{split}
&(\eta-\epsilon)\Big\Vert \int f(y)\mu_Y(dy)  \Big\Vert C_{\mu^0} \Big\Vert \frac{1}{T}\int_0^{(\lfloor T/\Delta\rfloor -1)\Delta } s \Psi(s)ds\Big\Vert \\
&+(\eta-\epsilon)\Big\Vert \int f(y)\mu_Y(dy)  \Big\Vert C_{\mu^0} \Big\Vert \frac{\Delta}{T}\sum_{k=k_0}^{\lfloor T/\Delta \rfloor} \int_{(k-1)\Delta + \epsilon\Delta}^{\infty} \Psi(s)ds\Big\Vert.
\end{split}
\]
Furthermore,
\begin{equation}
    \label{eq:control_sum_DH}
\begin{split}
\frac{\Delta}{T}\sum_{k=k_0}^{\lfloor T/\Delta \rfloor} \int_{(k-1)\Delta + \epsilon\Delta}^{\infty} \Psi(s)ds &= \frac{\Delta}{T}\int_{(k_0-1)\Delta + \epsilon\Delta}^{\infty} \Psi(s)\sum_{k=k_0}^{\lfloor T/\Delta \rfloor} {\bf 1}_{\{(k-1)\Delta + \epsilon\Delta < s\}}ds\\
&\leq \frac{1}{T} \int_0^{\infty} (s \wedge T)\Psi(s)ds.
\end{split}
\end{equation}
Hence, the Euclidean norm of \eqref{eq:part2_DHexp} is bounded by
\[
\Big\Vert \int f(y)\mu_Y(dy)  \Big\Vert (\xi^2_{\mu^0,\varphi}(T) + \xi^3_{\mu^0,\varphi}(T))
\]
where
\[
\xi^2_{\mu^0,\varphi}(T) =  C_{\mu^0}\Big\Vert \frac{1}{T} \int_0^T s \Psi(s)ds\Big\Vert
\quad\text{and}\quad
\xi^3_{\mu^0,\varphi}(T) = C_{\mu^0}\Big\Vert \frac{1}{T} \int_0^\infty (s\wedge T) \Psi(s)ds \Big\Vert\]
go to 0 as $T \to \infty$, $\Psi$ being integrable, using Lemma~\ref{lemma:conv_int}. Since
\[
\begin{split}
&\int_{(k-1)\Delta + \epsilon\Delta}^{(k-1)\Delta + \eta\Delta} \Psi(s)\int_0^{\infty} \int_{\mathbf{R}_+^d}\mathrm{diag}\big({\bf 1}_{\{ r+l \in [0, (k-1)\Delta + \eta\Delta-s] \}} \big)Q  \mu^0(r/T)\mu_L(dl)drds \\
&\leq \int_{(k-1)\Delta + \epsilon\Delta}^{(k-1)\Delta + \eta\Delta} \Psi(s)Q((k-1)\Delta + \eta\Delta-s)ds\|\mu^{0}\|_{\infty} \\
&\leq  (\eta-\epsilon)\Delta\int_{(k-1)\Delta + \epsilon\Delta}^{\infty} \Psi(s)dsQ\|\mu^{0}\|_{\infty},
\end{split}
\]
we get a similar bound for the Euclidean norm of \eqref{eq:part4_DHexp} using~\eqref{eq:control_sum_DH}.

\medskip
It remains to control the term~\eqref{eq:part1_DHexp}. We have
\[
\begin{split}
&(\eta-\epsilon)\int_{(k_0-1) \Delta/T}^{1}\mu^0(r)dr - T^{-1}\sum_{k=k_0}^{\lfloor T/\Delta \rfloor} \int_{(k-1)\Delta + \epsilon\Delta}^{(k-1)\Delta + \eta\Delta}\mu^0(r/T)dr \\
&=\int_{\epsilon}^{\eta } \sum_{k=k_0}^{\lfloor T/\Delta \rfloor}\Big(\int_{(k-1)\Delta/T}^{k\Delta/T}\Big(\mu^0(r)- \mu^0\big(\frac{\theta\Delta}{T}+\frac{(k-1)\Delta}{T}\big)\Big)dr \Big)d\theta \\
&+ (\eta-\epsilon)\int_{\lfloor T /\Delta\rfloor\Delta/T }^1 \mu^0(r)dr.
\end{split}
\]
Since $\mu^0$ is Lipschitz continuous on $[0,1]$, the Euclidean norm of~\eqref{eq:part1_DHexp} is bounded by
\[\Big\Vert \int_{\mathbf{R}^d} f(y)\mu_Y(dy)  \Big\Vert C_{\mu^0}\frac{\Delta}{T}.\]
\end{proof}

\begin{lem} \label{lemma:control_DH}
Let $f,g:\mathbf{R}^d \to \mathcal{M}_d(\mathbf{R})$ be two measurable functions such that $\int_{\mathbf{R}^d} f^{\otimes 4}(y)\mu_Y(dy) < \infty$ and $\int_{\mathbf{R}^d} g^{\otimes 4}(y)\mu_Y(dy) < \infty$. If $T/\Delta \geq 3$, there exist a constant $C_{\mu^0,\varphi}$ and a function $T \mapsto \xi_{\mu^0,\varphi}(T)$ such that $\xi_{\mu^0,\varphi}(T) \to 0$ as $T \to \infty$, and such that for all $0 \leq \epsilon \leq \eta \leq 1$ and all integers $1 \leq k_0 \leq T/\Delta$,
\[
\begin{split}
&\Big \Vert(\eta-\epsilon) \int_{\mathbf{R}^d}
 f(y)\mathrm{diag}\Big(\int_0^{\infty} \Psi(s)ds\,Q\int_{(k_0-1) \Delta/T}^{1}\mu^0(r)dr\Big)g(y)^{\top}\mu_Y(dy)\\
 &\hspace{7cm}-
 \mathcal{D}_{k_0, \epsilon, \eta}\big(X^H(f,g)\big)_{T,\Delta}
 \Big\Vert^2
\end{split}
\]
is less than
\[\Big\Vert \int_{\mathbf{R}^d} f^{\otimes 4}\mu_Y(dy)  \Big\Vert_1^{1/2}\Big\Vert \int_{\mathbf{R}^d} g^{\otimes 4}\mu_Y(dy)\Big\Vert_1^{1/2} \Big(\xi_{\mu^0,\varphi}(T) + C_{\mu^0,\varphi}\big(\frac{\Delta}{T}\big)^2\Big).
\]
\end{lem}

\begin{proof}
Let $g^j$ be the diagonal matrix whose diagonal elements are the $j$\textsuperscript{th} row of $g$. The quantity
\[
\begin{split}
&\Big\Vert(\eta-\epsilon) \int_{\mathbf{R}^d}
 f(y)\mathrm{diag}\Big(\int_0^{\infty} \Psi(s)ds\,Q\int_{(k_0-1) \Delta/T}^{1}\mu^0(r)dr\Big)g(y)^{\top}\mu_Y(dy)\\
 &\hspace{7cm}-
 \mathcal{D}_{k_0, \epsilon, \eta}\big(X^H(f,g)\big)_{T,\Delta}\Big\Vert^2
  \end{split}
 \]
is equal to
 \[
\begin{split}
 \sum_{j=1}^d \Big\Vert(\eta-\epsilon) \int_{\mathbf{R}^d}
 fg^j(y)\mu_Y(dy)\int_0^{\infty} \Psi(s)ds\,Q\int_{(k_0-1) \Delta/T}^{1}\mu^0(r)dr-
 \mathcal{D}_{k_0, \epsilon, \eta}\big(X^H(fg^j)\big)_{T,\Delta}\Big\Vert^2,
 \end{split}
 \]
the $j$\textsuperscript{th} column of $X^H(f,g)$ being $X^H(fg^j)$. By Lemma~\ref{lemma:control_DH_init},
 \[
 \Big \Vert(\eta-\epsilon) \int_{\mathbf{R}^d}
 fg^j(y)\mu_Y(dy)\int_0^{\infty} \Psi(s)ds\,Q\int_{(k_0-1) \Delta/T}^{1}\mu^0(r)dr-
 \mathcal{D}_{k_0, \epsilon, \eta}(X^H(fg^j))_{T,\Delta}
 \Big\Vert^2
 \]
 is less than
 \[\Big\Vert \int (fg^j)\otimes (fg^j)(y)\mu_Y(dy)  \Big\Vert_1 \Big(\xi_{\mu^0,\varphi}(T) + C_{\mu^0,\varphi}\big(\frac{\Delta}{T}\big)^2\Big).
\]
We conclude using the Cauchy-Schwarz inequality, which yields
\[\sum_{j=1}^d\Big\Vert \int (fg^j)\otimes (fg^j)(y)\mu_Y(dy)  \Big\Vert_1  \leq \Big\Vert \int_{\mathbf{R}^d} f^{\otimes 4}\mu_Y(dy)  \Big\Vert_1^{1/2}\Big\Vert \int_{\mathbf{R}^d} g^{\otimes 4}\mu_Y(dy)\Big\Vert_1^{1/2} .
\]
\end{proof}

\begin{lem} \label{lemma:control_sup_order_4_H}For any measurable function $f: \mathbf{R}^d \to \mathcal{M}_{d}(\mathbf{R})$ such that $\int_{\mathbf{R}^d} f^{\otimes 4}(y)\mu_Y(dy) < \infty$, there exists a constant $C_{\mu^0, \varphi}$
such that for all $t,h \geq 0$,
\[
   \mathbf{E}\Big[\underset{t \leq s \leq t+h}{\sup} \Big\Vert M^H_s(f) - M^H_t(f)\Big\Vert^4\Big]\leq \Big\Vert \int_{\mathbf{R}^d} f^{\otimes 4}(y) \mu_Y(dy)\Big\Vert_1 C_{\mu^0,\varphi} (h+h^2).
\]
\end{lem}

\begin{proof}
Using the BDG inequality, we get
\[
   \mathbf{E}\Big[\underset{t \leq s \leq t+h}{\sup} \Big\Vert M^H_s(f) - M^H_t(f)\Big\Vert^4\Big] \leq C \sum_{i=1}^d \mathbf{E}\Big[\Big(X^{H,i}_{t+h}(f \otimes f)-X^{H,i}_t(f \otimes f)\Big)^2\Big].
\]
Hence, a bound for $\mathbf{E}\Big[\underset{t \leq s \leq t+h}{\sup} \Big\Vert M^H_s(f) - M^H_t(f)\Big\Vert^4\Big]$ is given by the sum of
\begin{equation} \label{eq:control4_H_part1}
C\big\| \mathbf{E}\big[X^H_{t+h}(f\otimes f)-X^H_t(f\otimes f) \big]\big\|^2
\end{equation}
and
\begin{equation} \label{eq:control4_H_part2}
C\mathbf{E}\big[\big\|X^H_{t+h}(f\otimes f)-\mathbf{E}[X^H_{t+h}(f \otimes f)]-(X^H_t(f \otimes f)-\mathbf{E}[X^H_t(f \otimes f)]) \big\|^2\big].
\end{equation}
\eqref{eq:control_eH}, together with the Cauchy-Schwarz inequality, yields the bound
\[
C_{\mu^0,\varphi} h^2 \Big\Vert \int_{\mathbf{R}^d} f \otimes f(y) \mu_Y(dy)\Big\Vert_1^2 \leq C_{\mu^0,\varphi}\Big\Vert \int_{\mathbf{R}^d} f^{\otimes 4}(y) \mu_Y(dy)\Big\Vert_1  h^2
\]
for \eqref{eq:control4_H_part1}. It remains to bound \eqref{eq:control4_H_part2}. From Lemma~\ref{lemma:sol_convol}, it is less than the sum of
\begin{equation} \label{eq:control4_H_part2_1}
C \mathbf{E}\Big[\Big\|\int_t^{t+h}\int_{\mathbf{R}^d} f \otimes f(y)M^H(ds,dy)\Big\|^2\Big],
\end{equation}
\begin{equation} \label{eq:control4_H_part2_2}
C\| \overline{f \otimes f} \|^2 \mathbf{E}\Big[\Big\|\int_0^{\infty} \int_{\mathbf{R}^d}\tilde{\Psi}(s,y) \int_{(t-s) \vee 0}^{(t+h-s)\vee 0}M^H(du,dy)\, ds\Big\|^2\Big],
\end{equation}
and
\begin{equation} \label{eq:control4_H_part2_3}
\begin{split}
C&\| \overline{f \otimes f} \|^2 \times\\
&\mathbf{E}\Big[\Big\|\int_0^{\infty} \int_{\mathbf{R}^d} \int_{\mathbf{R}^d_+}\tilde{\Psi}(s,y) Q\int_{0}^{\infty} \mathrm{diag}({\bf 1}_{\{(t-s) \vee 0\leq u + l \leq (t-s + h) \vee 0\}})M^0(du,dy,dl)\, ds\Big\|^2\Big].
\end{split}
\end{equation}
From Lemma~\ref{lemma:control_sup_order_2_H}, \eqref{eq:control4_H_part2_1} is less than
\[
C_{\mu^0, \varphi}\Big\Vert \int_{\mathbf{R}^d} f^{\otimes 4}(y) \mu_Y(dy)\Big\Vert_1 h.
\]
\eqref{eq:control4_H_part2_2} is equal to
\[
C\| \overline{f \otimes f} \|^2 \sum_{i,j=1}^d \int_0^{t+h}\int_0^{t+h} \int_{\mathbf{R}^d} \tilde{\Psi}^{ij}(s,y)\mathbf{E}\Big[\int_{(t-u\wedge s)\vee 0}^{t+h-(u\vee s)} \lambda^{H,j}_r dr\Big] \tilde{\Psi}^{ij}(u,y) \mu_Y(dy)\,ds\, du.
\]
From \eqref{eq:control_eH} and the Cauchy-Schwarz inequality, \eqref{eq:control4_H_part2_2} is bounded by
\[
C_{\mu^0, \varphi} \Big\|\int_{\mathbf{R}_+} \Big(\int_{\mathbf{R}^d}\tilde{\Psi}(s,y)^{\otimes 2}\mu_Y(dy)\Big)^{1/2}ds \Big\|_1 \| \overline{f \otimes f} \|^2 h \leq C_{\mu^0, \varphi}  \Big\|\int_{\mathbf{R}^d}f^{\otimes 4}(y) \mu_Y(dy)\Big\|_1 h
\]
and $\Big\|\int_{\mathbf{R}_+} \Big(\int_{\mathbf{R}^d}\tilde{\Psi}(s,y)^{\otimes 2}\mu_Y(dy)\Big)^{1/2}ds \Big\|_1 < \infty$, which is a direct consequence of the definition of $\tilde{\Psi}$ in~\eqref{eq:def_tildepsi} and Assumption~\ref{ass:moments} with $q=4$. We get the same bound
\[
C_{\mu^0, \varphi}  \Big\|\int_{\mathbf{R}^d}f^{\otimes 4}(y) \mu_Y(dy)\Big\|_1 h
\]
for \eqref{eq:control4_H_part2_3} in exactly the same way, which ends the proof.
\end{proof}

Let $b_1$, $b_2$, $b'_1$, $b'_2$ be four real numbers such that $(b_1, b_2) \cap (b'_1, b'_2) = \emptyset$, $0 < b_2-b_1 \leq \Delta$ and $0 < b'_2 - b'_1 \leq \Delta$. We set $X^H_s(f) = 0$, $M^{H}_s(f) = 0$, and $X^{H}_s(f,g) = 0$, for $s \leq 0$, for any measurable functions $f,g:\mathbf{R}^d \to \mathcal{M}_d(\mathbf{R})$.

\begin{lem}\label{lemma:control_MH_squared}
Let $f,g:\mathbf{R}^d \to \mathcal{M}_d(\mathbf{R})$ be two measurable functions such that $\int_{\mathbf{R}^d} f^{\otimes 4}(y)\mu_Y(dy) < \infty$ and $\int_{\mathbf{R}^d} g^{\otimes 4}(y)\mu_Y(dy) < \infty$.
Let $(X^H_t(f,g))_{t \geq 0}$ be the process defined in \eqref{eq:XHfg}.
There exists a constant $C_{\mu^0,\varphi}$
such that
\begin{equation} \label{eq:MH_squared_error}
\begin{split}
\mathbf{E}\Big[\Big\Vert &T^{-1} \sum_{i=1}^{\lfloor T/\Delta \rfloor} \big(M^H_{(i-1)\Delta + b_2}(f) - M^H_{(i-1)\Delta + b_1}(f)\big) \big(M^H_{(i-1)\Delta + b_2}(g) - M^H_{(i-1)\Delta + b_1}(g)\big)^{\top} \\
&- T^{-1} \sum_{i=1}^{ \lfloor T/\Delta \rfloor} \big(X^H_{(i-1)\Delta + b_2}(f,g) - X^{H}_{(i-1)\Delta + b_1}(f,g)\big)\Big\Vert^2\Big]
\end{split}
\end{equation}
is bounded by
\[
C_{\mu^0, \varphi}\frac{1}{T\Delta}\Big\Vert\int_{\mathbf{R}^d} f^{\otimes 4}(y) \mu_Y(dy)\Big\Vert_1^{\frac{1}{2}}\Big\Vert\int_{\mathbf{R}^d} g^{\otimes 4}(y) \mu_Y(dy)\Big\Vert_1^{\frac{1}{2}} \big((b_2-b_1) + (b_2-b_1)^2\big).
\]
\end{lem}

\begin{proof}
Since $X^{H,j,l}(f,g)$ is the quadratic covariation between $M^{H,j}(f)$ and $M^{H,l}(g)$, for $j,l\in\{1,\ldots,d\}$, $M^H(f)M^H(g)^{\top} - X^H(f,g)$ is an $(\mathcal{F}_t)$-martingale, and \eqref{eq:MH_squared_error} is equal to
\begin{equation} \label{eq:MH_squared_error_2}
\begin{split}
\mathbf{E}\Big[ &T^{-2} \sum_{i=1}^{\lfloor T/\Delta \rfloor}\Big\Vert\big(M^H_{(i-1)\Delta + b_2}(f) - M^H_{(i-1)\Delta + b_1}(f)\big) \big(M^H_{(i-1)\Delta + b_2}(g) - M^H_{(i-1)\Delta + b_1}(g)\big)^{\top} \\
&- \big(X^H_{(i-1)\Delta + b_2}(f,g) - X^{H}_{(i-1)\Delta + b_1}(f,g)\big)\Big\Vert^2\Big].
\end{split}
\end{equation}
\eqref{eq:MH_squared_error_2} is bounded by the sum of
\begin{equation} \label{eq:MH_squared_error_2_part1}
\begin{split}
2\mathbf{E}\Big[ T^{-2} \sum_{i=1}^{\lfloor T/\Delta \rfloor}&\Big\Vert\big(M^H_{(i-1)\Delta + b_2}(f) - M^H_{(i-1)\Delta + b_1}(f)\big) \\
&\times \big(M^H_{(i-1)\Delta + b_2}(g) - M^H_{(i-1)\Delta + b_1}(g)\big)^{\top}\Big\Vert^2 \Big]
\end{split}
\end{equation}
and
\begin{equation} \label{eq:MH_squared_error_2_part2}
\begin{split}
&2\mathbf{E}\Big[ T^{-2} \sum_{i=1}^{\lfloor T/\Delta \rfloor}\Big\Vert X^H_{(i-1)\Delta + b_2}(f,g) - X^{H}_{(i-1)\Delta + b_1}(f,g)   \Big\Vert^2 \Big].
\end{split}
\end{equation}
Using successively the Cauchy-Schwarz inequality and Lemma~\ref{lemma:control_sup_order_4_H}, we get that \eqref{eq:MH_squared_error_2_part1} is less than
\[
\begin{split}
&2T^{-2} \sum_{i=1}^{\lfloor T/\Delta \rfloor}\mathbf{E}\Big[\Big\Vert M^H_{(i-1)\Delta + b_2}(f) - M^H_{(i-1)\Delta + b_1}(f)\Big\Vert^4\Big]^{1/2}\\
&\;\;\;\;\;\;\;\;\;\;\;\;\;\times \mathbf{E}\Big[\Big\Vert  M^H_{(i-1)\Delta + b_2}(g) - M^H_{(i-1)\Delta + b_1}(g)\Big\Vert^4 \Big]^{1/2}\\
&\leq C_{\mu^0, \varphi}\frac{1}{T\Delta}\Big\Vert\int_{\mathbf{R}^d} f^{\otimes 4}(y) \mu_Y(dy)\Big\Vert_1^{\frac{1}{2}}\Big\Vert\int_{\mathbf{R}^d} g^{\otimes 4}(y) \mu_Y(dy)\Big\Vert_1^{\frac{1}{2}} \big((b_2-b_1) + (b_2-b_1)^2\big).
\end{split}
\]
Using the Cauchy-Schwarz inequality three times, we get that \eqref{eq:MH_squared_error_2_part2} is less than
\[
\begin{split}
&2 T^{-2}\sum_{i=1}^{\lfloor T/\Delta \rfloor}\mathbf{E}\Big[ \Big\Vert X^H_{(i-1)\Delta + b_2}(f \otimes f) - X^{H}_{(i-1)\Delta + b_1}(f\otimes f)  \Big\Vert_1 \\
&\;\;\;\;\;\;\;\;\;\;\;\;\;\times \Big\Vert  X^H_{(i-1)\Delta + b_2}(g\otimes g) - X^{H}_{(i-1)\Delta + b_1}(g \otimes g)   \Big\Vert_1 \Big]\\
&\leq C T^{-2}\sum_{i=1}^{\lfloor T/\Delta \rfloor}\mathbf{E}\Big[ \Big\Vert X^H_{(i-1)\Delta + b_2}(f \otimes f) - X^{H}_{(i-1)\Delta + b_1}(f\otimes f)  \Big\Vert \\
&\;\;\;\;\;\;\;\;\;\;\;\;\;\times \Big\Vert  X^H_{(i-1)\Delta + b_2}(g\otimes g) - X^{H}_{(i-1)\Delta + b_1}(g \otimes g)   \Big\Vert \Big]\\
&\leq C T^{-2}\sum_{i=1}^{\lfloor T/\Delta \rfloor}\mathbf{E}\Big[ \Big\Vert X^H_{(i-1)\Delta + b_2}(f \otimes f) - X^{H}_{(i-1)\Delta + b_1}(f \otimes f)   \Big\Vert^2\Big]^{1/2} \\
&\;\;\;\;\;\;\;\;\;\;\;\;\;\times \mathbf{E}\Big[ \Big\Vert X^H_{(i-1)\Delta + b_2}(g \otimes g) - X^{H}_{(i-1)\Delta + b_1}(g \otimes g)   \Big\Vert^2\Big]^{1/2}.
\end{split}
\]
Since $X^{H,i}(f\otimes f)$ (resp. $X^{H,i}(g \otimes g)$) is the quadratic variation of $M^{H,i}(f)$ (resp. $M^{H,i}(g)$), using the BDG inequality together with Lemma~\ref{lemma:control_sup_order_4_H} for the quantities
\[
\mathbf{E}\Big[ \Big\Vert X^H_{(i-1)\Delta + b_2}(f\otimes f) - X^{H}_{(i-1)\Delta + b_1}(f \otimes f)   \Big\Vert^2\Big]
\]
and
\[
\mathbf{E}\Big[ \Big\Vert X^H_{(i-1)\Delta + b_2}(g \otimes g) - X^{H}_{(i-1)\Delta + b_1}(g \otimes g)  \Big\Vert^2\Big]\]
yields the bound
\[
 C_{\mu^0, \varphi}\frac{1}{T\Delta}\Big\Vert\int_{\mathbf{R}^d} f^{\otimes 4}(y) \mu_Y(dy)\Big\Vert_1^{\frac{1}{2}}\Big\Vert\int_{\mathbf{R}^d} g^{\otimes 4}(y) \mu_Y(dy)\Big\Vert_1^{\frac{1}{2}} \big((b_2-b_1) + (b_2-b_1)^2\big)
\]
for \eqref{eq:MH_squared_error_2_part2}, which completes the proof.
\end{proof}

\begin{lem}\label{lemma:control_MH_disjoints}
Let $f, g:\mathbf{R}^d  \to \mathcal{M}_d(\mathbf{R})$ be two measurable functions such that $\int_{\mathbf{R}^d} f^{\otimes 4}(y)\mu_Y(dy) < \infty$ and $\int_{\mathbf{R}^d} g^{\otimes 4}(y)\mu_Y(dy) < \infty$. There exists a constant $C_{\mu^0,\varphi}$
such that
\[
\mathbf{E}\Big[\Big\Vert T^{-1} \sum_{i=1}^{\lfloor T/\Delta \rfloor} \big(M^H_{(i-1)\Delta + b_2}(f) - M^H_{(i-1)\Delta + b_1}(f)\big) \big(M^H_{(i-1)\Delta + b'_2}(g) - M^H_{(i-1)\Delta + b'_1}(g)\big)^{\top}\Big\Vert^2\Big]
\]
is bounded by
\[
\begin{split}
C_{\mu^0,\varphi}\frac{1}{T\Delta} \Big\Vert\int_{\mathbf{R}^d} f^{\otimes 4}(y) \mu_Y(dy)\Big\Vert_1^{\frac{1}{2}}\Big\Vert\int_{\mathbf{R}^d} g^{\otimes 4}(y) \mu_Y(dy)\Big\Vert_1^{\frac{1}{2}} &\big((b_2-b_1) + (b_2-b_1)^2\big)^{1/2}\\
&\times\big((b'_2-b'_1) + (b'_2-b'_1)^2\big)^{1/2}.
\end{split}
\]
\end{lem}

\begin{proof}
Since $M^H$ is a martingale, and since the intervals $((i-1)\Delta+b_1,(i-1)\Delta+b_2)$ and $((i-1)\Delta+b'_1,(i-1)\Delta+b'_2)$ are disjoint,
\[
\begin{split}
&\mathbf{E}\Big[\Big\Vert T^{-1} \sum_{i=1}^{\lfloor T/\Delta \rfloor} \big(M^H_{(i-1)\Delta + b_2}(f) - M^H_{(i-1)\Delta + b_1}(f)\big) \big(M^H_{(i-1)\Delta + b'_2}(g) - M^H_{(i-1)\Delta + b'_1}(g)\big)^{\top}\Big\Vert^2\Big] \\
&= T^{-2} \sum_{i=1}^{\lfloor T/\Delta \rfloor}  \mathbf{E}\Big[\Big\Vert\big(M^H_{(i-1)\Delta + b_2}(f) - M^H_{(i-1)\Delta + b_1}(f)\big) \big(M^H_{(i-1)\Delta + b'_2}(g) - M^H_{(i-1)\Delta + b'_1}(g)\big)^{\top}\Big\Vert^2\Big] \\
&\leq T^{-2} \sum_{i=1}^{\lfloor T/\Delta \rfloor}  \mathbf{E}\Big[\Big\Vert M^H_{(i-1)\Delta + b_2}(f) - M^H_{(i-1)\Delta + b_1}(f)\Big\Vert^2 \Big\Vert M^H_{(i-1)\Delta + b'_2}(g) - M^H_{(i-1)\Delta + b'_1}(g)\Big\Vert^2\Big].
\end{split}
\]
Using the Cauchy-Schwarz inequality then Lemma~\ref{lemma:control_sup_order_4_H}, we get
\[
\begin{split}
&\mathbf{E}\Big[\Big\Vert M^H_{(i-1)\Delta + b_2}(f) - M^H_{(i-1)\Delta + b_1}(f)\Big\Vert^2 \Big\Vert M^H_{(i-1)\Delta + b'_2}(g) - M^H_{(i-1)\Delta + b'_1}(g)\Big\Vert^2\Big]\\
&\leq \mathbf{E}\Big[\Big\Vert M^H_{(i-1)\Delta + b_2}(f) - M^H_{(i-1)\Delta + b_1}(f)\Big\Vert^4 \Big]^{1/2}\mathbf{E}\Big[\Big\Vert M^H_{(i-1)\Delta + b'_2}(g) - M^H_{(i-1)\Delta + b'_1}(g)\Big\Vert^4\Big]^{1/2} \\
&\leq C_{\mu^0,\varphi} \Big\Vert\int_{\mathbf{R}^d} f^{\otimes 4}(y) \mu_Y(dy)\Big\Vert_1^{\frac{1}{2}}\Big\Vert\int_{\mathbf{R}^d} g^{\otimes 4}(y) \mu_Y(dy)\Big\Vert_1^{\frac{1}{2}} \big((b_2-b_1) + (b_2-b_1)^2\big)^{1/2}\\
&\;\;\;\;\;\;\;\;\times\big((b'_2-b'_1) + (b'_2-b'_1)^2\big)^{1/2}
\end{split}
\]
which yields the desired result.
\end{proof}

\begin{lem} \label{lemma:VXH_convergence}
Let $f,g:\mathbf{R}^d \to \mathcal{M}_d(\mathbf{R})$ be two measurable functions such that $\int_{\mathbf{R}^d} f^{\otimes 4}(y)\mu_Y(dy) < \infty$ and $\int_{\mathbf{R}^d} g^{\otimes 4}(y)\mu_Y(dy) < \infty$. For all $s$, $t \geq 0$,
\[
\begin{split}
&V_{\Delta_T, T}\big(X^{H}_{\cdot-s}(f), X_{\cdot-t+\tau_T}^H(g)\big)  \\
&-\Big(1 - \frac{|t-s-\tau_T|}{\Delta_T}\Big)^{+}\int_{\mathbf{R}^d}f(y) \mathrm{diag}\Big(\int_0^{\infty} \Psi(u)du\, Q\int_0^1 \mu^0(r)dr \Big) g(y)^{\top}\mu_Y(dy)
\end{split}
\]
converges to 0 as $T \to \infty$ in  $L^2(\mathbf{P})$,
and
\[
\mathbf{E}\Big[\Big\Vert V_{\Delta_T, T}\big(X_{\cdot-s}^{H}(f), X_{\cdot-t+\tau_T}^{H}(g)\big)\Big\Vert^2\Big] \leq C_{\mu^0,\varphi} \Big\Vert\int_{\mathbf{R}^d} f^{\otimes 4}(y) \mu_Y(dy)\Big\Vert_1^{\frac{1}{2}}\Big\Vert\int_{\mathbf{R}^d} g^{\otimes 4}(y) \mu_Y(dy)\Big\Vert_1^{\frac{1}{2}}.
\]
\end{lem}

\begin{proof}
We consider a common partition of the intervals $[-s,-s+\Delta_T]$ and $[-t+\tau_T, -t+\tau_T+\Delta_T]$, by writing
\[[-v,-v+\Delta_T] = \bigcup_{i=1}^{n(s,t-\tau_T)-1}[a_i(v),a_{i+1}(v)], \;v \in \{s,t-\tau_T\},
\]
where $a_{i+1}(v)-a_i(v) \leq \Delta_T$, and such that $[a_i(s),a_{i+1}(s)]= [a_i(t-\tau_T),a_{i+1}(t-\tau_T)]$ or $[a_i(s),a_{i+1}(s)] \cap [a_i(t-\tau_T),a_{i+1}(t-\tau_T)]=\emptyset$:
\begin{itemize}
    \item[(i)]  if $-s \leq -t+\tau_T \leq -s+\Delta_T \leq -t+\tau_T + \Delta_T$, $n(s,t-\tau_T) = 3$ and
    \[a_1(s) = -s,\; a_2(s) = -t+\tau_T,\; a_3(s) = -s+\Delta_T,\]
    \[a_1(t-\tau_T) = -t+\tau_T,\; a_2(t-\tau_T) = -s+\Delta_T,\; a_3(t-\tau_T) = -t+\tau_T+\Delta_T;\]
    \item[(ii)] if $-t +\tau_T\leq -s \leq  -t+\tau_T + \Delta_T \leq -s+\Delta_T $, $n(s,t-\tau_T) = 3$ and
    \[a_1(s) = -s,\; a_2(s) = -t+\tau_T+\Delta_T,\; a_3(s) = -s+\Delta_T,\]
    \[a_1(t-\tau_T) = -t+\tau_T,\; a_2(t-\tau_T) = -s,\; a_3(t-\tau_T) = -t+\tau_T+\Delta_T;\]
    \item[(iii)] if $-t +\tau_T \leq  -t+\tau_T + \Delta_T \leq -s \leq -s+\Delta_T$ or $ -s \leq -s+\Delta_T \leq  -t +\tau_T \leq  -t+\tau_T + \Delta_T $, $n(s,t-\tau_T) = 2$ and
    \[a_1(s) = -s,\; a_2(s)= -s+\Delta_T,\]
    \[a_1(t-\tau_T) = -t+\tau_T,\; a_2(t-\tau_T) = -t+\tau_T+\Delta_T.\]
\end{itemize}
We use the decomposition
\[
X_{i\Delta_T -s}-X_{(i-1)\Delta_T-s} = \sum_{k=1}^{n(s,t-\tau_T)-1} X_{(i-1)\Delta_T +a_{k+1}(s)}-X_{(i-1)\Delta_T+a_k(s)}
\]
and the decomposition
\[
X_{i\Delta_T -t+\tau_T}-X_{(i-1)\Delta_T-t+\tau_T} = \sum_{k=1}^{n(s,t-\tau_T)-1} X_{(i-1)\Delta_T +a_{k+1}(t-\tau_T)}-X_{(i-1)\Delta_T+a_k(t-\tau_T)}.
\]
If $\Delta_T - |t-s-\tau_T| \geq 0$, there exists one common interval (cases (i) and (ii)), and none otherwise (case (iii)): we use Lemma~\ref{lemma:control_MH_disjoints} to handle the disjoint intervals and Lemma~\ref{lemma:control_MH_squared} together with Lemma~\ref{lemma:control_DH} to handle the common interval of the two partitions.
\end{proof}

\subsubsection*{Convergence results for the cross-terms}
\begin{lem}\label{lemma:control_M0MH_squared}
Let $f,g:\mathbf{R}^d \to \mathcal{M}_d(\mathbf{R})$ be two measurable functions such that $\int_{\mathbf{R}^d} f^{\otimes 4}(y)\mu_Y(dy) < \infty$ and $\int_{\mathbf{R}^d} g^{\otimes 4}(y)\mu_Y(dy) < \infty$. There exists a constant $C_{\mu^0,\varphi}$
such that
\begin{equation} \label{eq:M0MH_squared_error}
\mathbf{E}\Big[\Big\Vert T^{-1} \sum_{i=1}^{\lfloor T/\Delta \rfloor} \big(M^{CS}_{(i-1)\Delta + b_2}(f) - M^{CS}_{(i-1)\Delta + b_1}(f)\big) \big(M^H_{(i-1)\Delta + b_2}(g) - M^H_{(i-1)\Delta + b_1}(g)\big)^{\top}\Big\Vert^2\Big]
\end{equation}
is bounded by
\[
C_{\mu^0,\varphi}\frac{1}{T\Delta}\Big\Vert\int_{\mathbf{R}^d} f^{\otimes 4}(y) \mu_Y(dy)\Big\Vert_1^{\frac{1}{2}}\Big\Vert\int_{\mathbf{R}^d} g^{\otimes 4}(y) \mu_Y(dy)\Big\Vert_1^{\frac{1}{2}} \big((b_2-b_1) + (b_2-b_1)^2\big).
\]
\end{lem}

\begin{proof} For a fixed $u > 0$, let us consider the martingale
\begin{equation} \label{eq:ytu}
    Y_t(u) =\int_0^{t} \int_{\mathbf{R}^d} f(y)\int_{\mathbf{R}_+^d}\mathrm{diag}({\bf 1}_{\{0< s+l \leq u\}})Q M^0(ds,dy, dl),\;\;t \geq 0,
\end{equation}
which satisfies $Y_u(u) = M^{CS}_u(f)$. From the construction of $N^0(ds,dz,dy,dl)$ and $N^H(ds,dz,dy)$ from $N(ds,dz,dy,dl)$ defined in \eqref{eq:N_measure}, the processes $M^H$ and $Y(u)$ never jump simultaneously. Hence, using It\^o's formula \cite[Theorem 4.57]{jacod2013} applied component-wise to
\[
Y_t(u) (M^H_{t}(g) - M^H_{s}(g))^{\top}
\]
between $s$ and $t$, with $t > s \geq 0$, we obtain
\begin{equation} \label{eq:ito_martingale}
Y_t(u) (M^H_{t}(g) - M^H_{s}(g))^{\top} =
\int_s^t Y_{r^{-}}(u)dM^H_{r}(g)^{\top} + \int_s^t dY_r(u)(M^H_{r^{-}}(g) - M^H_{s}(g))^{\top}.
\end{equation}
Considering \eqref{eq:ito_martingale} with $t = u$ yields, for $u \geq s$,
\[
\mathbf{E}\Big[M^{CS}_u(f)\big(M^H_{u}(g) - M^H_{s}(g)\big)^{\top} \Big| \mathcal{F}_s\Big] = 0
\]
and therefore
\[
\mathbf{E}\Big[\big(M^{CS}_u(f)-M^{CS}_s(f)\big)\big(M^H_{u}(g) - M^H_{s}(g)\big)^{\top} \Big| \mathcal{F}_s\Big] = 0.
\]

\medskip
Therefore, \eqref{eq:M0MH_squared_error} is equal to
\[
 T^{-2} \sum_{i=1}^{\lfloor T/\Delta \rfloor} \mathbf{E}\Big[\Big\Vert\big(M^{CS}_{(i-1)\Delta + b_2}(f) - M^{CS}_{(i-1)\Delta + b_1}(f)\big)\big(M^H_{(i-1)\Delta + b_2}(g) - M^H_{(i-1)\Delta + b_1}(g)\big)^{\top}\Big\Vert^2\Big]
\]
which is bounded by
\[
\begin{split}
 T^{-2} \sum_{i=1}^{\lfloor T/\Delta \rfloor} &\mathbf{E}\Big[\Big\Vert M^{CS}_{(i-1)\Delta + b_2}(f) - M^{CS}_{(i-1)\Delta + b_1}(f)\Big\Vert^4\Big]^{1/2}\\
 &\times \mathbf{E}\Big[\Big\Vert M^H_{(i-1)\Delta + b_2}(g) - M^H_{(i-1)\Delta + b_1}(g)\Big\Vert^4\Big]^{1/2}
 \end{split}
\]
using the Cauchy-Schwarz inequality. We obtain the result by bounding the last term using Lemma~\ref{lemma:control_sup_order_4_0} and Lemma~\ref{lemma:control_sup_order_4_H}.
\end{proof}

\begin{lem}\label{lemma:control_MH0_disjoints}
Let $f,g:\mathbf{R}^d \to \mathcal{M}_d(\mathbf{R})$ be two measurable functions such that $\int_{\mathbf{R}^d} f^{\otimes 4}(y)\mu_Y(dy) < \infty$ and $\int_{\mathbf{R}^d} g^{\otimes 4}(y)\mu_Y(dy) < \infty$. There exists a constant $C_{\mu^0,\varphi}$
such that
\[
\mathbf{E}\Big[\Big\Vert T^{-1} \sum_{i=1}^{\lfloor T/\Delta \rfloor} \big(M^{CS}_{(i-1)\Delta + b_2}(f) - M^{CS}_{(i-1)\Delta + b_1}(f)\big) \big(M^H_{(i-1)\Delta + b'_2}(g) - M^H_{(i-1)\Delta + b'_1}(g)\big)^{\top}\Big\Vert^2\Big]
\]
is bounded by
\[
\begin{split}
C_{\mu^0,\varphi}\frac{1}{T\Delta} \Big\Vert\int_{\mathbf{R}^d} f^{\otimes 4}(y) \mu_Y(dy)\Big\Vert_1^{\frac{1}{2}}\Big\Vert\int_{\mathbf{R}^d} g^{\otimes 4}(y) \mu_Y(dy)\Big\Vert_1^{\frac{1}{2}} &\big((b_2-b_1) + (b_2-b_1)^2\big)^{1/2}\\
&\times\big((b'_2-b'_1) + (b'_2-b'_1)^2\big)^{1/2}.
\end{split}
\]
\end{lem}

\begin{proof}
Let us consider four non-negative real numbers $s,t,a,b \in \mathbf{R}_+$ with $t > s$, $b > a$, and $[a,b] \cap [s,t] = \emptyset$. If $a > t$, since $M^H(g)$ is an $(\mathcal{F}_t)$-martingale,
\[\mathbf{E}\Big[\big(M^{CS}_{t}(f) - M^{CS}_{s}(f)\big) \big(M^{H}_{b}(g) - M^{H}_{a}(g)\big)^{\top} \Big| \mathcal{F}_{s}\Big]= 0.\]
Otherwise, if $s > b$,
\[
\mathbf{E}\Big[\big(M^{CS}_{t}(f) - M^{CS}_{s}(f)\big) \Big| \mathcal{F}_{b}\Big]= Y_{b}(t) - Y_{b}(s)
\]
where $Y_t(u)$ is defined in~\eqref{eq:ytu}. Therefore, since $Y_t(u)$ satisfies~\eqref{eq:ito_martingale}, we get
\[
\begin{split}
&\mathbf{E}\Big[\big(M^{CS}_{t}(f) - M^{CS}_{s}(f)\big) \big(M^{H}_{b}(g) - M^{H}_{a}(g)\big)^{\top} \Big| \mathcal{F}_{a}\Big]\\
&= \mathbf{E}\Big[Y_{b}(t)\big(M^{H}_{b}(g) - M^{H}_{a}(g)\big)^{\top}\Big| \mathcal{F}_{a}\Big] - \mathbf{E}\Big[Y_{b}(s)\big(M^{H}_{b}(g) - M^{H}_{a}(g)\big)^{\top}\Big| \mathcal{F}_{a}\Big] \\
&= 0.
\end{split}
\]
Hence,
\[
\begin{split}
&\mathbf{E}\Big[\Big\Vert T^{-1} \sum_{i=1}^{\lfloor T/\Delta \rfloor} \big(M^{CS}_{(i-1)\Delta + b_2}(f) - M^{CS}_{(i-1)\Delta + b_1}(f)\big) \big(M^H_{(i-1)\Delta + b'_2}(g) - M^H_{(i-1)\Delta + b'_1}(g)\big)^{\top}\Big\Vert^2\Big]\\
&= T^{-2} \sum_{i=1}^{\lfloor T/\Delta \rfloor} \mathbf{E}\Big[\Big\Vert\big(M^{CS}_{(i-1)\Delta + b_2}(f) - M^{CS}_{(i-1)\Delta + b_1}(f)\big) \big(M^H_{(i-1)\Delta + b'_2}(g) - M^H_{(i-1)\Delta + b'_1}(g)\big)^{\top}\Big\Vert^2\Big],
\end{split}
\]
and we conclude using the Cauchy-Schwarz inequality, Lemma~\ref{lemma:control_sup_order_4_0} and Lemma~\ref{lemma:control_sup_order_4_H}, as in the proof of Lemma~\ref{lemma:control_M0MH_squared}.
\end{proof}

\begin{lem} \label{lemma:VXcross_convergence}
Let $f,g:\mathbf{R}^d \to \mathcal{M}_d(\mathbf{R})$ be two measurable functions such that $\int_{\mathbf{R}^d} f^{\otimes 4}(y)\mu_Y(dy) < \infty$ and $\int_{\mathbf{R}^d} g^{\otimes 4}(y)\mu_Y(dy) < \infty$. For all $s, t \geq 0$,
\[V_{\Delta_T, T}\big(X^{CS}_{\cdot-s}(f), X_{\cdot-t+\tau_T}^H(g)\big)  \to 0 \text{ as } T \to \infty \text{ in } L^2(\mathbf{P})\]
and
\[
\mathbf{E}\Big[\Big\Vert V_{\Delta_T, T}\big(X_{\cdot-s}^{CS}(f), X_{\cdot-t+\tau_T}^{H}(g)\big)\Big\Vert^2\Big] \leq C_{\mu^0,\varphi} \Big\Vert\int_{\mathbf{R}^d} f^{\otimes 4}(y) \mu_Y(dy)\Big\Vert_1^{\frac{1}{2}}\Big\Vert\int_{\mathbf{R}^d} g^{\otimes 4}(y) \mu_Y(dy)\Big\Vert_1^{\frac{1}{2}}.
\]
\end{lem}

\begin{proof} This follows from arguments similar to those used in the proof of Lemma~\ref{lemma:VXH_convergence}, together with Lemma~\ref{lemma:control_M0MH_squared} and Lemma~\ref{lemma:control_MH0_disjoints}.
\end{proof}

\subsubsection*{Completion of the proof of Theorem~\ref{theorem:order_2_moment}}

Lemma~\ref{lemma:sol_convol} yields
\begin{equation} \label{eq:decom_sum_V}
    \begin{split}
V_{\Delta_T,T}\big(&X(f)-\mathbf{E}[X(f)], X(g)_{\tau_T + \cdot}-\mathbf{E}[X(g)_{\tau_T + \cdot}]\big) = V_{\Delta_T,T}\big(M^H(f), M^H(g)_{\tau_T + \cdot}\big)\\
&+ \bar{f}\int_0^{\infty} V_{\Delta_T,T}\big(M^H(\tilde{\Psi}(s,\cdot))_{\cdot-s}, M^H(g)_{\tau_T + \cdot}\big)ds\;  \\
&+\int_0^{\infty} V_{\Delta_T,T}\big(M^H(f), M^H(\tilde{\Psi}(t,\cdot))_{\cdot-t+\tau_{T}}\big)dt\;\bar{g}^{\top} \\
&+ \bar{f}\int_{\mathbf{R}^2_+} V_{\Delta_T,T}\big(M^H(\tilde{\Psi}(s,\cdot))_{\cdot-s}, M^H(\tilde{\Psi}(t,\cdot))_{\cdot-t+\tau_{T}}\big)ds\,dt\;\bar{g}^{\top}\\
&+V_{\Delta_T,T}\big(M^{CS}(f), M^{CS}(g)_{\tau_T + \cdot}\big)\\
&+\bar{f}\int_0^{\infty} V_{\Delta_T,T}\big(M^{CS}(\tilde{\Psi}(s,\cdot))_{\cdot-s}, M^{CS}(g)_{\tau_T + \cdot}\big)ds\;  \\
&+\int_0^{\infty} V_{\Delta_T,T}\big(M^{CS}(f), M^{CS}(\tilde{\Psi}(t,\cdot))_{\cdot-t+\tau_{T}}\big)dt\;\bar{g}^{\top}\\
&+ \bar{f}\int_{\mathbf{R}^2_+} V_{\Delta_T,T}\big(M^{CS}(\tilde{\Psi}(s,\cdot))_{\cdot-s}, M^{CS}(\tilde{\Psi}(t,\cdot))_{\cdot-t+\tau_{T}}\big)ds\,dt\;\bar{g}^{\top}\\
&+V_{\Delta_T,T}\big(M^{H}(f), M^{CS}(g)_{\tau_T + \cdot}\big)\\
&+\bar{f}\int_0^{\infty} V_{\Delta_T,T}\big(M^{H}(\tilde{\Psi}(s,\cdot))_{\cdot-s}, M^{CS}(g)_{\tau_T + \cdot}\big)ds \\
&+\int_0^{\infty} V_{\Delta_T,T}\big(M^{H}(f), M^{CS}(\tilde{\Psi}(t,\cdot))_{\cdot-t+\tau_{T}}\big)dt\;\bar{g}^{\top}\\
&+ \bar{f}\int_{\mathbf{R}^2_+} V_{\Delta_T,T}\big(M^{H}(\tilde{\Psi}(s,\cdot))_{\cdot-s}, M^{CS}(\tilde{\Psi}(t,\cdot))_{\cdot-t+\tau_{T}}\big)ds\,dt\;\bar{g}^{\top}\\
&+V_{\Delta_T,T}\big(M^{CS}(f), M^{H}(g)_{\tau_T + \cdot}\big)\\
&+\bar{f}\int_0^{\infty} V_{\Delta_T,T}\big(M^{CS}(\tilde{\Psi}(s,\cdot))_{\cdot-s}, M^{H}(g)_{\tau_T + \cdot}\big)ds \\
&+\int_0^{\infty} V_{\Delta_T,T}\big(M^{CS}(f), M^{H}(\tilde{\Psi}(t,\cdot))_{\cdot-t+\tau_{T}}\big)dt\;\bar{g}^{\top}\\
&+\bar{f}\int_{\mathbf{R}^2_+} V_{\Delta_T,T}\big(M^{CS}(\tilde{\Psi}(s,\cdot))_{\cdot-s}, M^{H}(\tilde{\Psi}(t,\cdot))_{\cdot-t+\tau_{T}}\big)ds\,dt\;\bar{g}^{\top}.
\end{split}
\end{equation}
The convergence of $V_{\Delta_T,T}\big(M^{CS}(f), M^{CS}(g)_{\tau_T + \cdot}\big)$, $V_{\Delta_T,T}\big(M^{H}(f), M^{H}(g)_{\tau_T + \cdot}\big)$,  $V_{\Delta_T,T}\big(M^{H}(f), M^{CS}(g)_{\tau_T + \cdot}\big)$, and $V_{\Delta_T,T}\big(M^{CS}(f), M^{H}(g)_{\tau_T + \cdot}\big)$ is a direct application of Lemma~\ref{lemma:VXXS_convergence}, Lemma~\ref{lemma:VXH_convergence}, and Lemma~\ref{lemma:VXcross_convergence}.

\medskip
From Lemma~\ref{lemma:VXH_convergence},
\[
\begin{split}
&V_{\Delta_T,T}\big(M^H(\tilde{\Psi}(s,\cdot))_{\cdot-s}, M^H(g)_{\tau_T + \cdot}\big) \\
&-
\Big(1 - \frac{|s-\tau_T|}{\Delta_T}\Big)^{+}\int_{\mathbf{R}^d}\tilde{\Psi}(s,y) \mathrm{diag}\Big(\int_0^{\infty} \Psi(u)du\, Q\int_0^1 \mu^0(r)dr \Big) g(y)^{\top}\mu_Y(dy)
\end{split}
\]
converges to 0 as $T \to \infty$ in $L^2(\mathbf{P})$, for any $s \geq 0$, and
\[
\mathbf{E}\Big[\Big\Vert V_{\Delta_T, T}\big(M^H(\tilde{\Psi}(s,\cdot))_{\cdot-s}, M^H(g)_{\tau_T + \cdot}\big)\Big\Vert^2\Big]^{1/2}\] is less than
\[C_{\mu^0,\varphi} \Big\Vert\int_{\mathbf{R}^d} \tilde{\Psi}(s,y)^{\otimes 4} \mu_Y(dy)\Big\Vert_1^{1/4}\Big\Vert\int_{\mathbf{R}^d} g^{\otimes 4}(y) \mu_Y(dy)\Big\Vert_1^{1/4}.
\]
Since
\[\int_{\mathbf{R}_+}\Big(\int_{\mathbf{R}^d}(\varphi^{ij}(s,y))^4 \mu_Y(dy)\Big)^{1/4} ds< \infty\]
by Assumption~\ref{ass:moments} with $q=4$, we have
\[\int_0^{\infty}\Big\Vert\int_{\mathbf{R}^d} \tilde{\Psi}(s,y)^{\otimes 4} \mu_Y(dy)\Big\Vert_1^{\frac{1}{4}}ds < \infty\]
and the Lebesgue dominated convergence theorem yields that
\[
\begin{split}
&\int_{0}^{\infty} V_{\Delta_T,T}\big(M^H(\tilde{\Psi}(s,\cdot))_{\cdot-s}, M^H(g)_{\tau_T + \cdot}\big)ds \\
&-
\int_0^{\infty}\int_{\mathbf{R}^d}\Big(1 - \frac{|s-\tau_T|}{\Delta_T}\Big)^{+}\tilde{\Psi}(s,y) \mathrm{diag}\Big(\int_0^{\infty} \Psi(u)du\, Q\int_0^1 \mu^0(r)dr \Big) g(y)^{\top}\mu_Y(dy)ds
\end{split}
\]
converges to 0 as $T \to \infty$ in $L^2(\mathbf{P})$. The same arguments apply to the remaining terms in \eqref{eq:decom_sum_V}, using Lemma~\ref{lemma:VXXS_convergence}, Lemma~\ref{lemma:VXH_convergence}, or Lemma~\ref{lemma:VXcross_convergence}, and we obtain, with the notation $\Lambda^H = \int_0^{\infty} \Psi(u)du\, Q\int_0^1 \mu^0(r)dr$ and $\bar{Q}_D$ defined in Lemma~\ref{lemma:VXXS_convergence}, that
\begingroup\small
\[
\begin{split}
&V_{\Delta_T,T}\big(X(f)-\mathbf{E}[X(f)], X(g)_{\tau_T + \cdot}-\mathbf{E}[X(g)_{\tau_T + \cdot}]\big) - \Big(1 - \frac{|\tau_T|}{\Delta_T}\Big)^{+}\int_{\mathbf{R}^d}f(y) \mathrm{diag}(\Lambda^H) g(y)^{\top}\mu_Y(dy)\\
&-\bar{f}\int_0^{\infty}\int_{\mathbf{R}^d}\Big(1 - \frac{|s-\tau_T|}{\Delta_T}\Big)^{+}\tilde{\Psi}(s,y) \mathrm{diag}(\Lambda^H) g(y)^{\top}\mu_Y(dy) ds \\
&-\int_0^{\infty}\int_{\mathbf{R}^d}\Big(1 - \frac{|t-\tau_T|}{\Delta_T}\Big)^{+}f(y)\mathrm{diag}(\Lambda^H) \tilde{\Psi}(t,y)^{\top} \mu_Y(dy)dt\, \bar{g}^{\top} \\
&-\bar{f}\int_{\mathbf{R}_+^2}\int_{\mathbf{R}^d}\Big(1 - \frac{|t-s-\tau_T|}{\Delta_T}\Big)^{+}\tilde{\Psi}(s,y)\mathrm{diag}(\Lambda^H) \tilde{\Psi}(t,y)^{\top} \mu_Y(dy)ds\,dt\, \bar{g}^{\top} \\
&-\int_{\mathbf{R}^2_+}\int_{\mathbf{R}^d}\Big(1 - \frac{|\tau_T + u-v|}{\Delta_T}\Big)^{+}f(y)\bar{Q}_D(du,dv)g(y)^{\top}\mu_Y(dy)\\
&-\bar{f}\int_0^{\infty}\int_{\mathbf{R}^2_+}\int_{\mathbf{R}^d}\Big(1 - \frac{|-s-\tau_T + u-v|}{\Delta_T}\Big)^{+}\tilde{\Psi}(s,y)\bar{Q}_D(du,dv)g(y)^{\top}\mu_Y(dy)ds\\
&-\int_0^{\infty} \int_{\mathbf{R}^2_+}\int_{\mathbf{R}^d}\Big(1 - \frac{|t-\tau_T + u-v|}{\Delta_T}\Big)^{+}f(y) \bar{Q}_D(du,dv)\tilde{\Psi}(t,y)^{\top}\mu_Y(dy)dt\,\bar{g}^{\top}\\
&-\bar{f}\int_{\mathbf{R}_+^4}\int_{\mathbf{R}^d}\Big(1 - \frac{|t-s-\tau_T + u-v|}{\Delta_T}\Big)^{+}\tilde{\Psi}(s,y)\bar{Q}_D(du,dv) \\
&\hspace{7cm}\times\tilde{\Psi}(t,y)^{\top} \mu_Y(dy)\,ds\,dt\, \bar{g}^{\top}
\end{split}
\]
\endgroup
converges to 0 as $T \to \infty$ in $L^2(\mathbf{P})$. Since $Q^{ij} \in \{0,1\}$, the diagonal of $Q\,\mathrm{diag}(\int_0^1 \mu^0(r)dr)Q^{\top}$ is equal to $Q\int_0^1 \mu^0(r)dr$, and we conclude the proof of Theorem~\ref{theorem:order_2_moment} by writing
\[
\bar{Q}_D(du,dv) = D(du,dv) \otimes \Sigma^{CS}  + \delta_u(dv)\,\mathrm{diag}\big((\mu_{L^k}(du))_{1\leq k\leq d}\big)\, \mathrm{diag}\Big(Q\int_0^1 \mu^0(r)dr\Big),
\]
and by noting that $\mathrm{diag}(\Lambda^H) + \mathrm{diag}(Q\int_0^1\mu^0(r)dr) = \Sigma$, since $(I_d-K)^{-1} = I_d + \int_0^\infty \Psi(u)du$; the delays disappear from the contribution of the second part of $\bar Q_D$, since $u=v$ there.

\subsection{Proof of Corollary \ref{cor:order2}}
\label{sec:proof_of_cor_order2}

The result follows from Theorem~\ref{theorem:order_2_moment} and Lemma~\ref{lemma:exp_p} with $p=1/2$, exactly as in the proof of \cite[Corollary 2]{bacry2013}.

\section{Resolvent of the four-dimensional kernel for the exponential model} \label{sec:explicit}


The resolvents $\Psi_1$ and $\Psi_2$ of Section~\ref{sec:estimation} are given by Lemma~\ref{lemma:psi}, applied with $\alpha_i = \bar\alpha_i m_i$ for $i\in\{1,2\}$ and $\alpha_c = \bar\alpha_c m_1$ (and $\alpha_1=0$ for $\Psi_2$).

\begin{lem} \label{lemma:psi}
Consider a kernel of the form
\[
\varphi(t) = \begin{pmatrix}
0 &  \alpha_1 e^{-\beta_1 t} & 0 & 0 \\
\alpha_1 e^{-\beta_1 t} & 0 & 0 & 0 \\
\alpha_c e^{-\beta_c t} & 0 & 0 &\alpha_2 e^{-\beta_2 t} \\
0 &  \alpha_c e^{-\beta_c t} & \alpha_2 e^{-\beta_2 t} & 0
\end{pmatrix} {\bf 1}_{\{t \geq 0\}},
\]
where \[ 0\leq \alpha_1<\beta_1, \qquad 0\leq \alpha_2<\beta_2, \qquad \alpha_c\geq 0, \qquad \beta_c>0. \]
For $i\in\{1,2\}$ and $\sigma\in\{-1,+1\}$, define \[ r_{i,\sigma}=\beta_i-\sigma\alpha_i, \]
and set $r_{c,\sigma} = \beta_c$.
Assume that, for each $\sigma\in\{-1,+1\}$, the three quantities $r_{1,\sigma}$, $r_{2,\sigma}$, and $\beta_c$ are pairwise distinct. Then the resolvent kernel \[ \Psi(t) = \sum_{n\geq 1}\varphi^{(\star n)}(t) \] is given by
\[
\Psi(t) = \Big(B_{1,-1}e^{-r_{1,-1}t} + B_{1,1}e^{-r_{1,1}t} + B_{2,-1}e^{-r_{2,-1}t}  + B_{2,1}e^{-r_{2,1}t} + B_c e^{-\beta_c t}\Big){\bf 1}_{\{t \geq 0\}}
\]
where, for each $\sigma \in \{+1,-1\}$,
\[ A_{1,\sigma} = \frac{ \alpha_c (\beta_1-r_{1,\sigma}) (\beta_2-r_{1,\sigma}) }{ (\beta_c-r_{1,\sigma}) (r_{2,\sigma}-r_{1,\sigma}) }, \qquad A_{2,\sigma} = \frac{ \alpha_c (\beta_1-r_{2,\sigma}) (\beta_2-r_{2,\sigma}) }{ (\beta_c-r_{2,\sigma}) (r_{1,\sigma}-r_{2,\sigma}) }, \]
\[ A_{c,\sigma} = \frac{ \alpha_c (\beta_1-\beta_c) (\beta_2-\beta_c) }{ (r_{1,\sigma}-\beta_c) (r_{2,\sigma}-\beta_c) }. \]
Furthermore, \[ B_{1,\sigma} = \begin{pmatrix} \sigma\alpha_1P_\sigma & 0_2 \\ A_{1,\sigma}P_\sigma & 0_2 \end{pmatrix}, \qquad B_{2,\sigma} = \begin{pmatrix} 0_2 & 0_2 \\ A_{2,\sigma}P_\sigma & \sigma\alpha_2P_\sigma \end{pmatrix}, \]
\[ B_c = \begin{pmatrix} 0_2 & 0_2 \\ A_{c,+1}P_{+1}+A_{c,-1}P_{-1} & 0_2 \end{pmatrix}, \]
where $0_2$ denotes the $2\times2$ zero matrix and
\[
P_{+1} = \frac{1}{2} \begin{pmatrix}
1 & 1 \\ 1 & 1
\end{pmatrix},\qquad P_{-1} =  \frac{1}{2} \begin{pmatrix}
1 & -1 \\ -1 & 1
\end{pmatrix}.
\]
\end{lem}

\begin{proof}
First, we write
\[
\varphi(t) = \begin{pmatrix}
\alpha_1 e^{-\beta_1 t} J_2 & 0_2 \\
\alpha_c e^{-\beta_c t} I_2 &  \alpha_2 e^{-\beta_2 t}J_2 \\
\end{pmatrix}
\]
with $J_2 = \begin{pmatrix}
    0 & 1 \\ 1 & 0
\end{pmatrix}$.
The measure $I_4 \delta_0(ds) + \Psi(s)ds$ has Laplace transform $z \mapsto \hat{G}(z) = I_4 + \int_0^{\infty} \Psi(s)e^{-s z}ds$, where
\[
\hat G (z) = (I_4 - \hat \varphi(z))^{-1},
\qquad
\hat \varphi(z) = \begin{pmatrix}
a_1(z) J_2 & 0_2 \\
a_c(z) I_2 & a_2(z)J_2 \\
\end{pmatrix}
\]
and $a_i(z) = \frac{\alpha_i}{\beta_i + z}$ for $i \in \{1,2,c\}$. Hence,
\[
\hat G(z) = \begin{pmatrix}
    \hat G_1(z) & 0_2 \\
    a_c(z)\hat G_2(z) \hat G_1(z) & \hat G_2(z)
\end{pmatrix}
\]
where $\hat G_i(z) = (I_2 - a_i(z)J_2)^{-1}$ for $i=1,2$. We also have
\[
\begin{split}
\hat G_i(z) &= \frac{1}{1-a_i(z)^2}(I_2 + a_i(z)J_2)\\
&= \sum_{\sigma \in \{-1,1\}} \frac{1}{1-\sigma a_i(z)} P_{\sigma}\\
&= I_2 + \sum_{\sigma \in \{-1,1\}} \frac{\sigma \alpha_i}{\beta_i - \sigma \alpha_i + z} P_{\sigma}
\end{split}
\]
where $P_{+1} = \frac{I_2 +J_2}{2}$ and $P_{-1} = \frac{I_2 -J_2}{2}$ are two orthogonal projection matrices, and
\[
\begin{split}
 a_c(z) \hat G_2(z)\hat G_1(z) &= \sum_{\sigma \in \{-1,1\}} \frac{  \alpha_c(\beta_1 + z)(\beta_2 + z)}{(\beta_c + z)(\beta_1 - \sigma \alpha_1 + z)(\beta_2 - \sigma \alpha_2 + z)} P_{\sigma} \\
 &= \sum_{\sigma \in \{-1,1\}} \sum_{i \in \{1,2,c\}} \frac{A_{i,\sigma}}{r_{i,\sigma} + z}P_{\sigma}.
\end{split}
\]
Hence, for $t \geq 0$, inverting the different Laplace transforms, we get
\[
\Psi(t) = \begin{pmatrix} \Psi_1(t) & 0_2 \\ \Psi_c(t) & \Psi_2(t)  \end{pmatrix}
\]
with
\[
\Psi_i(t) = \sum_{\sigma \in \{-1,1\}} \sigma \alpha_i e^{-r_{i,\sigma}t}P_{\sigma}{\bf 1}_{\{t \geq 0\}},\;i=1,2,
\]
\[
\Psi_c(t) =  \sum_{\sigma \in \{-1,1\}} \sum_{i \in \{1,2,c\}} A_{i,\sigma}e^{-r_{i,\sigma}t}P_{\sigma}{\bf 1}_{\{t \geq 0\}},
\]
which can be rewritten to get the desired result.
\end{proof}

\section*{Acknowledgements}

The authors acknowledge support from the FiME Lab.

\bibliographystyle{apalike}
\bibliography{biblio}

\end{document}